\documentclass[11pt,letterpaper]{amsart}
\usepackage[letterpaper,textwidth=6.25in,textheight=9.15in,centering]{geometry}
\usepackage{amsmath,amssymb,amsthm,mathtools,microtype,booktabs,xcolor}
\definecolor{ink}{rgb}{0.08,0.22,0.32}
\usepackage[bookmarksnumbered=true,colorlinks=true,linkcolor=ink,citecolor=ink,urlcolor=ink,
 pdfauthor={Xiaolong Li and Peter Petersen},
 pdftitle={Positive sectional curvature on products of spheres with Riemannian submersions onto both factors}]{hyperref}
\newcommand{\R}{\mathbb R}
\newcommand{\HH}{\mathbb H}
\newcommand{\RP}{\mathbb{R}\mathrm P}
\newcommand{\dd}{\mathrm d}
\newcommand{\ip}[2]{\langle #1,#2\rangle}
\newcommand{\Id}{\mathrm{Id}}
\newcommand{\GL}{\mathrm{GL}}
\newcommand{\SO}{\mathrm{SO}}
\newcommand{\Sp}{\mathrm{Sp}}
\newcommand{\g}{\mathfrak{so}(n+1)}
\newcommand{\Hess}{\operatorname{Hess}}
\newcommand{\ad}{\operatorname{ad}}
\newcommand{\tr}{\operatorname{tr}}
\newcommand{\cL}{\mathcal L}
\newcommand{\cF}{\mathcal F}
\newcommand{\arxiv}[1]{\href{https://arxiv.org/abs/#1}{arXiv:#1}}
\newtheorem{theorem}{Theorem}[section]
\newtheorem{proposition}[theorem]{Proposition}
\newtheorem{lemma}[theorem]{Lemma}
\newtheorem{corollary}[theorem]{Corollary}
\numberwithin{equation}{section}
\newcommand{\C}{\mathbb C}
\newcommand{\CP}{\mathbb{C}\mathrm P}
\newcommand{\su}{\mathfrak{su}(3)}
\DeclareMathOperator{\Rea}{Re}
\DeclareMathOperator{\diag}{diag}
\theoremstyle{remark}
\newtheorem{remark}[theorem]{Remark}
\allowdisplaybreaks[1]
\title[Positive curvature and the two projections]{Positive sectional curvature on products of spheres\\
with Riemannian submersions onto both factors}
\author{Xiaolong Li}
\address{Department of Mathematics and Statistics, Auburn University, Auburn, AL 36849, USA}
\email{xil0005@auburn.edu}
\author{Peter Petersen}
\address{University of California, Los Angeles, 520 Portola Plaza, Los
Angeles, CA 90095, USA}
\email{petersen@math.ucla.edu}
\thanks{Xiaolong Li's research was supported in part by NSF grant DMS-2553660 and a start-up grant from Auburn University.}
\date{December 16, 2026 (third version)}

\begin{document}

\begin{abstract}
For $2\le n\le7$ we construct metrics of positive sectional curvature
on $S^n\times S^n$ for which factor interchange is an isometry and
both projections are Riemannian submersions onto the same nearly
round sphere. The new examples $S^4\times S^4$ and $S^5\times S^5$
disprove the restricted conjecture of Liu and Xu. The latter also
disproves Hopf's Euler characteristic conjecture in dimension ten.
Our construction keeps the base metric fixed while deforming the
inverse metric quadratically. For $n=7$, composing either projection
with the quaternionic Hopf map gives a Riemannian submersion onto
a round $S^4$ with fiber $S^3\times S^7$. This contradicts the
Petersen--Wilhelm conjecture and realizes the maximal fiber dimension
for nontrivial submersions from $S^7\times S^7$. For either coordinate
projection, horizontal transport around loops realizes every
orientation-preserving first jet on each fiber. For a second family
with $n=6,7$ we compute the leading term of the least sectional
curvature and show that every minimizing plane is tangent to a fixed
totally geodesic $S^{n-4}\times S^{n-4}$.
\end{abstract}

\maketitle

\section{Introduction}

On the product of a round sphere with itself, both projections
$\pi_1,\pi_2$ are Riemannian submersions onto the same sphere and
the map $\iota$ interchanging the factors is an isometry. A plane
spanned by one vector from each factor has zero curvature. Can we
change the metric so as to get positive sectional curvature and
still retain both submersions and the isometry?

Let $b_{\mathrm{round}}$ denote the unit round metric and put
$b_0=b_{\mathrm{round}}/3$. We take $\min\sec$ over all two-planes
at all points and write $\asymp$ for two-sided bounds by positive
constant multiples.

\begin{theorem}[The two projections and factor interchange]\label{th:all}
For each $2\le n\le7$ there are real-analytic families of metrics
$\widehat g_{r,\varepsilon}$ on $S^n\times S^n$ and $\widehat b_r$
on $S^n$, defined near the origin, with the following properties.
\begin{enumerate}
\item[\textup{(i)}] Both projections
\[
 \pi_1,\pi_2\colon(S^n\times S^n,\widehat g_{r,\varepsilon})
                   \longrightarrow (S^n,\widehat b_r)
\]
are Riemannian submersions and $\iota$ is an isometry.
We have $\widehat b_0=b_0$,
and $\widehat g_{r,\varepsilon}^{-1}$ is a polynomial of degree at
most two in $\varepsilon$.
\item[\textup{(ii)}] Uniformly for $0<r\le r_0$ and $|\varepsilon|\le\varepsilon_0$
with $r_0,\varepsilon_0$ sufficiently small,
\[
               \min\sec_{\widehat g_{r,\varepsilon}}\asymp\varepsilon^2 r^4.
\]
In particular, the sectional curvature is positive for
$\varepsilon\ne0$, while for $\varepsilon=0$ there is a flat plane
at every point.
\item[\textup{(iii)}] For $n=4$ an isometric circle action fixes
precisely an $S^2\times S^2$. For $n=6,7$ an isometric $\Sp(1)$-action
fixes precisely an $S^{n-4}\times S^{n-4}$ and is free elsewhere.
The restrictions of both projections to these totally geodesic
products are again Riemannian submersions.
\end{enumerate}
\end{theorem}

Let $g$ be the metric on the product and $b$ the metric on the
sphere. Both projections are Riemannian submersions precisely when
both diagonal blocks of $g^{-1}$ are $b^{-1}$. We first choose $r>0$
small, so that $\widehat b_r$ is close to round. Keeping this
metric fixed, we make all sectional curvatures positive by a
quadratic change in the mixed block alone.

We can even vary the two base metrics independently in $C^2$-balls
of radius $cr^4$ about $\widehat b_r$ (Corollary~\ref{cor:open}).
When they agree we can retain the isometry $\iota$. Whether we
can take both metrics to be round is open (Section~\ref{sec:round}).

\smallskip
\noindent\emph{How large can the fibers be?}
The Petersen--Wilhelm conjecture \cite[Introduction]{GR} asserts
that the fibers of a nontrivial Riemannian submersion from a closed
positively curved manifold have smaller dimension than the base.
For either projection in Theorem~\ref{th:all} the two dimensions
are equal. Jiang \cite[Corollary~1.2]{Jiang} obtained a strict
reversal of the inequality for the first projection
$S^2\times S^3\to S^2$. In joint work with Cavenaghi, Georgiev
and Speran\c ca \cite[Theorem~1.1 and Corollary~1.2]{CGLPS}, we
construct positively curved metrics on $S^6\times S^7$ and its
totally geodesic submanifold $S^2\times S^3$ for which the first
projections are Riemannian submersions onto the unit round $S^6$
and $S^2$, respectively.

In both $S^2\times S^3\to S^2$ and $S^6\times S^7\to S^6$ the
fiber has one dimension more than the base. Can the fiber have
more than twice the dimension of the base?

Let $h\colon S^7\to S^4$ be the quaternionic Hopf map. The fiber
of $h\circ\pi_1$ over $q$ is $h^{-1}(q)\times S^7$. Thus we gain
three dimensions in the fiber and lose three in the base. We can
choose a single positively curved metric on $S^7\times S^7$ for
which both compositions are Riemannian submersions.

\begin{theorem}[Round quotients with maximal fiber dimension]\label{th:hopf}
For $n=7$ we can choose the metrics in Theorem~\ref{th:all} so that
for $i=1,2$ both arrows in
\[
 (S^7\times S^7,\widehat g_{r,\varepsilon})\xrightarrow{\ \pi_i\ }
 (S^7,\widehat b_r)\xrightarrow{\ h\ }(S^4,b_{\mathrm{round}}/12)
\]
are Riemannian submersions, where $h$ is the quaternionic Hopf map.
The fibers of $h\circ\pi_i$ are diffeomorphic to $S^3\times S^7$.
If we restrict either projection to the totally geodesic
$S^3\times S^3$ and compose with the complex Hopf map, we obtain
a Riemannian submersion onto
$(S^2,b_{\mathrm{round}}/12)$ with fibers $S^1\times S^3$.

In each case the fiber has the largest possible dimension among
smooth bundles with the given total space, connected fiber and
positive-dimensional closed base.
\end{theorem}

For $\widehat b_r$ we take a Berger metric. We change lengths only
along Hopf circles, which lie in the fibers of $h$. Dividing out by
these circles first, we can factor $h$ through $\CP^3$ with a
multiple of the Fubini--Study metric. Thus the same metric on
$S^7\times S^7$ gives us fibers of dimensions seven, eight and ten
over $S^7$, $\CP^3$ and $S^4$, respectively.

Could we make the base still smaller? For any smooth bundle with
total space $S^7\times S^7$, connected fiber and positive-dimensional
closed base, the homotopy sequence rules out a one-dimensional
base. The Serre spectral sequence rules out dimensions two and
three (Proposition~\ref{prop:dimensions}). Thus four is the smallest
possible dimension of the base and ten the largest possible dimension
of the fiber. Our two submersions onto a round $S^4$ attain the
largest possible ratio of fiber dimension to base dimension,
$10/4=5/2$, for this total space. Moreover, the fiber $S^3\times S^7$
is simply connected.

More generally, for $S^n\times S^n$ the largest possible dimension
of a simply connected fiber is $n$ for $2\le n\le6$ and ten for
$n=7$. Theorems~\ref{th:all} and~\ref{th:hopf} realize all six
bounds in positive curvature. If we require only that the fiber
be connected, the bound increases to four for $n=3$ and six for
$n=5$. We attain the first bound on the totally geodesic
$S^3\times S^3$. Can we attain the second in positive curvature
by composing a projection of $S^5\times S^5$ with the Hopf map
$S^5\to\CP^2$?

\smallskip
\noindent\emph{Which products of spheres admit positive sectional curvature?}
The unit imaginary quaternions and the unit quaternions form
$S^2$ and $S^3$, respectively. From these we get three products,
$S^2\times S^2$, $S^2\times S^3$ and $S^3\times S^3$. The octonions
give three more, with $S^6$ and $S^7$ in place of $S^2$ and $S^3$.
Having constructed a positively curved metric on $S^6\times S^7$,
K.~Liu and H.~Xu \cite[Theorem~1.1 and Conjecture~1.2]{LX67}
conjectured that these six products exhaust the possibilities.

For equal factors their restricted conjecture allows only
$n=2,3,6,7$. Thus $S^4\times S^4$ and $S^5\times S^5$ each give a
counterexample. Their unrestricted conjecture
\cite[Conjecture~1.3]{LX67} asks for positive curvature on every
$S^a\times S^b$ with $a,b\ge2$. Theorem~\ref{th:all} gives this
for $2\le a=b\le7$ with both projections Riemannian submersions.

\subsection{Two families of metrics}
Up to isometry both families start with the Cheeger deformation $\bar g$ of the
unit round product by the diagonal action of $\SO(n+1)$, normalized
as in Lemma~\ref{lem:initial}. Each flat plane is tangent to the
product of two great circles. The two planes in $\R^{n+1}$ which
determine these circles are either orthogonal or one and the same.

Consider first the planes with orthogonal supports. After minimizing
in the directions normal to this family of flat planes we find that
the linear term in $r$ vanishes. The quadratic term is a positive
multiple of the square of a four-form evaluated on orthonormal
bases of the two supports (Lemma~\ref{lem:orth-general}).
Where the four-form vanishes we need the cubic in \eqref{cubic}
to be positive. For $n=6,7$ we use the four-form associated to the
octonionic cross product and the Cayley form, respectively. The cases $n=2,3$ follow by restriction to the fixed point
sets in Theorem~\ref{th:all}.

For $n=4,5$ our initial choices leave pairs of great circles
for which the cubic also vanishes. On $S^4$ one of the circles then
passes through the poles of a fixed axis. We couple rotations in
planes containing the axis to the anti-self-dual rotations of
its orthogonal complement (Section~\ref{four}).
On $S^5$ one of the circles is a Hopf circle. Here we perturb
the projection onto $\mathfrak{su}(3)$ at two different orders
(Section~\ref{five}).

What becomes of a great circle paired with itself? We still
have a totally geodesic flat, but as we move along the flat the
two-plane determining the common circle can itself move. To
eliminate these flats we use the gradients of two height functions.
There is just one great circle to which both gradients are
everywhere tangent. It is the motion of this circle that gives
us the remaining positive term.

For $n=6,7$ we can use a single height function in the linear
term. We denote the resulting metrics on the product and the
sphere by $g_{r,t}$ and $b_r$, respectively. The inverse metric
is now quadratic in the two parameters jointly, and we can compare
the least sectional curvatures in different dimensions.

Let $n\in\{6,7\}$ and fix an equatorial $S^{n-4}\subset S^n$.
Fix $0<\mu\le10^{-3}$ and set $c_6=2/5$, $c_7=3/5$.

\begin{theorem}[The one-height family]\label{th:main}
There are real-analytic deformations $g_{r,t}$ of $\bar g$ on
$S^n\times S^n$ and $b_r$ of $b_0$ on $S^n$, defined near the
origin, with the following properties.
\begin{enumerate}
\item[\textup{(i)}] For some $r_0=r_0(\mu)>0$, $g_{r,t}$ has
positive sectional curvature whenever
\[
 0<r\le r_0,\quad 0<|t|\le c_n r^{3/2}.
\]
In this range every plane of least curvature is tangent to the
totally geodesic product $S^{n-4}\times S^{n-4}$.
\item[\textup{(ii)}] For all values of the parameters in the domain the two projections
\[
 \pi_1,\pi_2\colon(S^n\times S^n,g_{r,t})\longrightarrow(S^n,b_r)
\]
are Riemannian submersions. Their restrictions to the equatorial
product are Riemannian submersions onto $(S^{n-4},b_r|_{S^{n-4}})$.
\item[\textup{(iii)}] The inverse metric is a polynomial of total
degree two in $r,t$ and $\iota$ is an isometry.
\item[\textup{(iv)}] For $0<r\le r_0$ both $b_r$ and its restriction
to $S^{n-4}$ have nonconstant sectional curvature, and $g_{r,0}$
has nonnegative sectional curvature with a flat plane at every point.
\item[\textup{(v)}] A diagonal isometric $\Sp(1)$-action fixes
$S^{n-4}\times S^{n-4}$ pointwise and is free elsewhere. Both
projections are equivariant.
\end{enumerate}
\end{theorem}

\subsection{Least sectional curvature}
Where on the fixed point set is the least curvature attained?
Let $\mathcal C$ be the great circle in $S^{n-4}$ determined by
$e_2,e_3$ in the orthonormal triple of Section~\ref{subsec:formula}.
We use any fixed Riemannian metric to measure distances in the
Grassmann bundle.

\begin{theorem}[Least sectional curvature]\label{th:least}
Let $F=S^{n-4}\times S^{n-4}$ be the fixed point set in
Theorem~\ref{th:main}. After decreasing $r_0$ if necessary, we have
uniformly for $0<r\le r_0$ and $|t|\le c_n r^{3/2}$
\begin{equation}\label{eq:least}
 \min\sec_{g_{r,t}}
 =\min\sec_{g_{r,t}|_F}
 =\frac{27}{160}\mu^2 r^2t^2+O_\mu(r^3t^2).
\end{equation}
For $t\ne0$ every minimizing plane at $(p_1,p_2)$ satisfies
$|p_1+p_2|=O_\mu(|t|)$ and lies within $O_\mu(r)$ of
$T_{(p,-p)}(\mathcal C\times\mathcal C)$ for some $p\in \mathcal C$.
In particular, $\iota$ takes each minimizing plane to a different
minimizing plane.

For each such $r$ there is an $a_n(r)>0$ with
\begin{align*}
 \min\sec_{g_{r,t}} &=a_n(r)t^2+O_{\mu,r}(t^4)
                                      &&\text{as }t\to0,\\
 a_n(r)&=\frac{27}{160}\mu^2r^2+O_\mu(r^3)
                                      &&\text{as }r\downarrow0.
\end{align*}
\end{theorem}

Note that if we fix $r>0$, then in either family the least
curvature grows quadratically in the deformation parameter.
The factor $\mu^2 r^2$ in \eqref{eq:least} comes from the motion
of the common circle. To understand the coefficient we have to
allow the plane to vary as well. After minimizing in the transverse
directions we get $14/5$ and $27/160$ as the coefficients of
$\mu^2 r^2t^2$ according as the two points on $\mathcal C$ coincide
or are antipodal. The smaller value occurs only at antipodal pairs
on this circle.

It is the planes corresponding to orthogonal circles which determine
how large we can take $|t|$. In fact the scale $r^{3/2}$ in
Theorem~\ref{th:main} is optimal for the metrics in
\eqref{eq:metric} (Proposition~\ref{prop:range}).

\subsection{Horizontal transport}
Consider either projection and fix a fiber $F$ over $p$. Lifting a
loop at $p$ horizontally from each point of $F$ gives a diffeomorphism
$h$ of $F$, which we call the return map. The return maps form
the holonomy group.

It follows from Wilking's duality theorem \cite[Theorem~1]{WilDual}
that in positive curvature any two points can be joined by a
horizontal curve. If the points lie in the same fiber, the curve
projects to a loop. Thus the holonomy group acts transitively on
each fiber. Having prescribed where a point goes, one can then ask
how much freedom there is in prescribing the derivative at that point.

\begin{theorem}[Derivatives of horizontal transport]\label{th:derivative}
Consider either coordinate projection on $S^d\times S^d$ for any
of the metrics in Theorem~\ref{th:all} or Theorem~\ref{th:main},
including their restrictions to the fixed products. Put
\[
 s=4\varepsilon r^2\ \text{for }\widehat g_{r,\varepsilon},\quad
 s=t\ \text{for }g_{r,t}.
\]
For all sufficiently small parameters, given $q,q'\in F$ and a
linear isomorphism $L\colon T_q F\to T_{q'}F$, there is a return
map $h$ with
\[
                       h(q)=q',\quad \dd h_q=L
\]
if and only if $L$ preserves orientation and satisfies the
condition in the middle column below.
\[
\begin{array}{l|l|c}
 \text{Parameters}&\text{Additional condition on }L
       &\{\dd h_q\mid h(q)=q\}\\ \hline
 s\ne0 &\text{none}&\GL^+(d,\R)\\
 s=0,\ r\ne0,\ d\ge3&\text{preserves round volume}&\mathrm{SL}(d,\R)\\
 s=0,\ (r=0\ \text{or}\ d=2)&\text{preserves round lengths}&\SO(d)
\end{array}
\]
The last column uses an oriented orthonormal frame at $q$ for
the unit round metric.
\end{theorem}

To see why the return map preserves orientation, use the product
structure to identify the fibers along the loop. Transport along
initial segments then gives an isotopy from the identity to the
return map.

If we fix the loop and let the parameters tend to zero, the return
maps converge smoothly to a rotation. If we allow the loop to vary,
however, we can realize any orientation-preserving derivative for
$s\ne0$. In particular we can fix a point and prescribe any positive
value for the Jacobian there. Thus we cannot make all the fibers
minimal by changing the vertical metric while keeping the horizontal
distribution fixed (Corollary~\ref{cor:jacobian}).

One can also ask whether any one of the fibers is totally geodesic.
Since the fibers have half the dimension of the total space, it
follows from Frankel's theorem \cite[Theorem~1]{Frankel} that at
most one fiber of each projection can be totally geodesic. In our
examples no fiber is even minimal, although on each fiber the mean
curvature vanishes at two or more points
(Proposition~\ref{prop:submersion-fibers}).

For the one-height family on $S^6\times S^6$ and its fixed point
set $S^2\times S^2$ we can say more about the return map of a
single loop. This is the great circle $\mathcal C$ of
Theorem~\ref{th:least}. For all small $r,t$ with
$rt\ne0$ the return map around $\mathcal C$ has
a hyperbolic source and a hyperbolic sink. Under iteration every
other point converges to the sink in forward time and to the source
in backward time (Theorem~\ref{th:transport}). It follows that given
a proper closed subset of a fiber and a nonempty open subset of the
same fiber, we can find a return map taking the closed set into the
open set (Corollary~\ref{cor:proximal}).

\subsection{Related work}
In \cite[Theorem~1.1]{LP2} we constructed metrics of positive
sectional curvature on $S^2\times S^2$ for which one projection
is a Riemannian submersion. Cavenaghi, Georgiev and Speran\c ca
\cite[Theorem~1.2]{CGS} did this independently. In another
paper \cite[Theorem~1.1 and Corollary~6.1]{Round} we deform the
round product analytically into positive curvature, keeping both
projections Riemannian submersions onto the same sphere. The inverse
metric is cubic along this deformation. We also give quadratic
deformations of the inverse metric which keep both bases fixed.

The question of positive curvature on $S^2\times S^2$ goes back
to Hopf. According to M.~Berger \cite[p.~94]{Berger98}, Hopf
had been asking two questions since the 1930s. Does $S^2\times S^2$
admit a metric of positive sectional curvature? Does a closed
even-dimensional manifold of positive sectional curvature have
positive Euler characteristic? S.-S.~Chern listed the first
question as Problem~I in his 1970 ICM address
\cite[pp.~44--45]{Chern}. S.~Brendle and P.-K.~Hung
\cite[Theorem~1.1]{BH} answered it in the affirmative. The second
question was answered in the negative by S.~Guo, E.~X.~Fang and
J.~Lu \cite[Theorem~1.1]{GFL}, who constructed a positively curved
metric on $S^3\times S^3$.

Our two counterexamples to the restricted conjecture of Liu and
Xu also bear on Hopf's questions. The fixed point set of the
circle action on $S^4\times S^4$ in Theorem~\ref{th:all} gives
a totally geodesic, positively curved $S^2\times S^2$. Since
$\chi(S^5\times S^5)=0$, the second question also has a negative
answer in dimension ten.

For positive second intermediate Ricci curvature on the total
space, Dom\'inguez-V\'azquez, Gonz\'alez-\'Alvaro and Mouill\'e
\cite[\S1.3, (1.4)]{DGM} obtained a Riemannian submersion from
$S^3\times S^3$ onto a round $S^2$. DeVito, Dom\'inguez-V\'azquez,
Gonz\'alez-\'Alvaro and Rodr\'iguez-V\'azquez
\cite[Proposition~7.20]{DDGR} obtained one from $S^7\times S^7$
onto a round $S^4$. They also exhibited a totally geodesic
$S^3\times S^3$ in $S^7\times S^7$ \cite[Proposition~7.21]{DDGR}.
In each dimension Theorem~\ref{th:hopf} gives two such submersions,
interchanged by $\iota$, for a single metric of positive sectional
curvature. In the notation of \cite[\S1.3]{DGM}, any universal bound
$\dim F<f(1)\dim B$ in positive sectional curvature must satisfy
$f(1)>5/2$.

D.~Wulle \cite[Theorem~A and Corollary~B]{Wu} constructed positively
curved metrics for $n=2,3,6,7$. For $n=6,7$ his metrics admit an
isometric $\mathrm{SU}(2)$-action. Thus his example on the product
of two seven-spheres shows that even in the presence of a circle
action the Euler characteristic can vanish. For $n=6,7$ we show
that the identity component of the isometry group of each of
our positively curved metrics in Theorems~\ref{th:all}
and~\ref{th:main} is $\Sp(1)$ (Corollary~\ref{cor:symmetry}).

Liu and Xu \cite[Theorem~1.1]{LX} adapted the first construction in
\arxiv{2612.08416v1} to $S^6\times S^6$. The least curvature of
their metrics is attained on a totally geodesic $S^3\times S^3$
with the metric from that construction. They also show that
neither projection can be made into a Riemannian submersion by
any choice of base metric \cite[Corollary~1.7]{LX}.

In our principal example on the product of two six-spheres the
minimum is attained on $S^2\times S^2$. There is, however, some
freedom in the choice of the four-form. By varying it in the
one-height construction we get an $\RP^7$ of metrics without
changing either base metric. One of these metrics and our metric
on the product of two seven-spheres have the same least curvature.
In fact they induce the same metric on a common $S^3\times S^3$
where this curvature is attained
(Corollaries~\ref{cor:family} and~\ref{cor:compare}).

Deng, Hu and Li used the second variation to obtain positive
curvature on $S^3\times S^3$ \cite{DHL} and studied the local
moduli of positively curved metrics on $S^2\times S^2$ \cite{DHL22}.
Liu, Liu and Zhang \cite[Theorem~1.1]{LLZ} constructed positively
curved metrics on $\RP^2\times S^2$ for which both projections
are Riemannian submersions. Lifting these metrics gives another
construction on $S^2\times S^2$ with two fixed bases. Burago and Qiu
\cite{BQ} showed that an embedded minimal torus persists for
metrics close to the round product on $S^2\times S^2$. Our starting
point here is a diagonal Cheeger deformation of the round product.

\subsection*{Earlier versions}
In the first version \arxiv{2612.08416v1} we gave two constructions
on $S^7\times S^7$. In the second we introduced the one-height
family of Theorem~\ref{th:main}. This gave us both submersions for
$n=6,7$ and, by restriction, for $n=2,3$. The constant which we
now denote by $\mu$ was denoted by $\varepsilon$ there.

With the two-height family of Theorem~\ref{th:all} we can choose
the same Berger metric on both seven-spheres so as to make the
quaternionic Hopf map a Riemannian submersion. In the second
version we incorrectly asserted that a simply connected fiber
of a nontrivial smooth bundle with total space $S^7\times S^7$
could have dimension at most seven. The bundle over $S^4$ gives
the correct bound of ten (Proposition~\ref{prop:dimensions}).
The two-height construction also gives the cases $n=4,5$.

\subsection*{Organization of the paper}
In Section~\ref{sec:criterion} we reduce the construction of the
metrics in Theorem~\ref{th:all} to two algebraic conditions. We
prove that these suffice in Sections~\ref{sec:flat}--\ref{sec:moving}.
In Section~\ref{sec:hopf} we verify them for $n=2,3,6,7$ and
construct the round quotients of Theorem~\ref{th:hopf}. The
optimality of the fiber dimensions is proved in
Section~\ref{sec:fibers}. Sections~\ref{four} and~\ref{five} are
devoted to the cases $n=4,5$. In Sections~\ref{sec:metric}
and~\ref{sec:proof} we construct the one-height family and find
its least curvature.

We return in Section~\ref{sec:submersion-geometry} to the geometry
of the two submersions. There we determine the connected isometry
groups, see how the base metrics can be prescribed and study the
mean curvature of the fibers. In Sections~\ref{sec:holonomy}
and~\ref{sec:transport} we study horizontal transport, first
around arbitrary loops and then around a single great circle.
In Section~\ref{sec:round} we explain a difficulty with taking
both base metrics to be round. In Appendix~\ref{sec:appendix} we compute the curvature of the
group metric.

\medskip
\noindent\textbf{Acknowledgments.}
We thank Lee Kennard for drawing our attention to the significance
of the $\Sp(1)$-action for Hopf's conjecture on the Euler
characteristic and for pointing out that no positively curved
metric on $S^7\times S^7$ can admit an effective isometric
$T^2$-action.
Dennis Wulle has informed us that he has also obtained metrics of
positive sectional curvature on $S^4\times S^4$ and $S^5\times S^5$
by adapting his construction in~\cite{Wu}.

\medskip
\noindent\textbf{AI disclosure.}
The authors used OpenAI's ChatGPT and Codex to help develop
the arguments, check calculations and prepare the manuscript.
The authors take full responsibility for all mathematical arguments.

\section{A criterion for two submersions}\label{sec:criterion}

Let us first see how much freedom we have in choosing the
metric on the product. The projection
$\pi_i\colon(S^n\times S^n,g)\to(S^n,b)$ is a Riemannian
submersion if and only if
\[
 g^{-1}(\pi_i^*\alpha,\pi_i^*\beta)=b^{-1}(\alpha,\beta)
 \qquad(\alpha,\beta\in T^*_{p_i}S^n).
\]
Thus the two base metrics determine the diagonal blocks of
$g^{-1}$. We first choose these blocks and part of the mixed
block, then vary the mixed block alone using two height functions.

\subsection{The first deformation}
Let $V=\R^{n+1}$, $n\ge2$, and write $S^n=S(V)$. We use the
unit round metrics to identify a covector at $(p_1,p_2)$ with
$v=(v_1,v_2)$, where $v_i\perp p_i$. We give the exterior powers
of $V$ their Euclidean inner products and identify $\Lambda^2V$
with $\g$ by
\[
 (u\wedge w)z=(u\cdot z)w-(w\cdot z)u,\quad
 \ip P Q=P\cdot Q=-\frac12\tr(PQ).
\]
By the \emph{support} of a nonzero simple bivector $P$ we mean
its image as a skew-symmetric map. Since $\ip P{p_i\wedge v_i}=Pp_i\cdot v_i$,
the angular momenta for the two factors and the diagonal action are
\[
 X=p_1\wedge v_1,\quad Y=p_2\wedge v_2,\quad Z=X+Y.
\]
Put $\rho=p_1\cdot p_2$. Let $T$ be a self-adjoint operator on
$\Lambda^2 V$ and $C$ a four-form on $V$. We also write $C$ for the
self-adjoint operator with $\ip{CX}Y=C(X,Y)=C(X\wedge Y)$.
Our first deformation of $\bar g$ is given by
\begin{equation}\label{eq:firstmetric}
 \bar g_r^{-1}(v,v)=|v_1|^2+|v_2|^2+\ip{(2\Id+rT)Z}Z-2r\rho C(X,Y).
\end{equation}
At $r=0$ we get the diagonal Cheeger deformation $\bar g_0=\bar g$
of Lemma~\ref{lem:initial}, so the right-hand side is positive
definite for small $|r|$. Setting $v_2=0$ or $v_1=0$ gives the
same inverse metric on either base,
\begin{equation}\label{base}
 \widehat b_r^{-1}(x,x)=3|x|^2+r\ip{T(p\wedge x)}{p\wedge x},
 \qquad x\in T_p^*S^n.
\end{equation}
In particular, $\widehat b_0=b_0$. Notice that the quadratic form
of $T$ is evaluated only on simple bivectors. Since a simple
bivector wedges to zero with itself, adding a four-form to $T$
changes only the mixed block of $\bar g_r^{-1}$.

\subsection{Two height functions}
For $w\in V$ put
\begin{align*}
 \cL_w(X,Y)&=-(p_2\wedge X)\cdot(w\wedge Y)
              -(p_1\wedge Y)\cdot(w\wedge X)\\
 &= X\cdot\big((w-(w\cdot p_2)p_2)\wedge v_2\big)
   +Y\cdot\big((w-(w\cdot p_1)p_1)\wedge v_1\big),\\
 F_w(X,Y)&=(w\wedge X)\cdot(w\wedge Y)
           =|w|^2X\cdot Y-Xw\cdot Yw .
\end{align*}
Here $w-(w\cdot p)p$ is the gradient of the height function
$p\mapsto w\cdot p$ on the unit sphere. Choose orthonormal
$a_1,a_2\in V$. The map $J(p_1,p_2)=(p_1,-p_2)$ fixes $X,Y$
and reverses the sign of $\rho$. Suppressing the angular momenta,
we put
\begin{equation}\label{H}
 \begin{aligned}
 H&=4(\cL_{a_1}+J^*\cL_{a_2})\\
  &=-4\big((p_2\wedge X)\cdot((a_1-a_2)\wedge Y)
            +(p_1\wedge Y)\cdot((a_1+a_2)\wedge X)\big),\\
 F&=F_{a_1}+F_{a_2},\quad F_-=F_{a_1}-F_{a_2}.
 \end{aligned}
\end{equation}
With $u=\varepsilon r^2$ we define
\begin{equation}\label{metric}
 \widetilde g_{r,\varepsilon}^{-1}(v,v)
  =\bar g_r^{-1}(v,v)+uH-\frac{\varepsilon u}{64}F-16u^2\rho F_- .
\end{equation}
As each new term vanishes when either $v_i$ is zero, both
projections are still Riemannian submersions onto $(S^n,\widehat b_r)$.
For fixed $r$ the inverse metric is quadratic in $\varepsilon$.
By compactness we can invert it for small parameters to obtain
a real-analytic family of metrics.

It remains to arrange that interchange of the factors be an
isometry. Suppose an orthogonal involution $D_0$ preserves $T,C$
and satisfies $D_0a_1=a_1$, $D_0a_2=-a_2$. Then
$(p_1,p_2)\mapsto(D_0p_2,D_0p_1)$ preserves \eqref{metric}.
Conjugating by $\Id\times D_0$ gives interchange of the factors.
It follows that the metric
\begin{equation}\label{eq:pullback}
 \widehat g_{r,\varepsilon}=(\Id\times D_0)^*\widetilde g_{r,\varepsilon}
\end{equation}
is invariant under $\iota$. The two base metrics are unchanged
as $D_0$ is an isometry of $\widehat b_r$.

We shall compute the curvature before pulling back the metric.
Thus $\widetilde g_{r,0}=\bar g_r$ and $\widetilde g_{0,\varepsilon}=\bar g$.
For $\widehat g_{r,\varepsilon}$ the initial metric at $r=0$
is consequently $(\Id\times D_0)^*\bar g$.

\subsection{The algebraic conditions}
Our curvature criterion involves a cubic polynomial in the
operator on bivectors. For two bivectors $A,B$ put
\[
 D=[A,TB],\quad E=[TA,B],\quad F_1=[A,TA],\quad F_2=[B,TB],
 \quad W_0=[TA,TB].
\]
The cubic in $T$ is given by
\begin{equation}\label{cubic}
 K_T(A,B)=\ip{TD}{D+E}+\ip{TE}{E}-\ip{TF_1}{F_2}
                  -\ip{D+E}{W_0}.
\end{equation}
It is symmetric in $A,B$ and quadratic in each variable.
For a fixed commuting pair $X,Y$ we write $\Gamma(T)=K_T(X,Y)$
and use the formula in Lemma~\ref{lem:cubic}.

\begin{proposition}\label{criterion}
Suppose $\|T\|\le3$. Assume that for every pair $A,B$ of unit
simple rotations with orthogonal supports,
\begin{equation}\label{test}
               C(A,B)=0\quad\Longrightarrow\quad K_T(A,B)>0 .
\end{equation}
For $A_*=a_1\wedge a_2$ assume also
\begin{equation}\label{motion}
                       [TA_*,A_*]\ne0 .
\end{equation}
Then for all sufficiently small $r>0$ and $|\varepsilon|$ we have
\[
              \min\sec_{\widetilde g_{r,\varepsilon}}
                     \asymp\varepsilon^2r^4 .
\]
The constants may depend on the fixed data. At $\varepsilon=0$
the metric $\bar g_r$ has nonnegative sectional curvature. Its
zero planes are precisely the metric duals of the covector planes
\begin{equation}\label{eq:common}
 \operatorname{span}\{(v_1,0),(0,v_2)\},\quad X=Y,\quad |v_1|=|v_2|=1.
\end{equation}
\end{proposition}

We can choose the bounds on $r$ and $\varepsilon$ independently.
For $p_1\ne\pm p_2$ the unique plane in \eqref{eq:common} over
$(p_1,p_2)$ comes from the great circle through the two points.
When $p_1=\pm p_2$ the choice of a great circle gives a family
parametrized by $\RP^{n-1}$.

We use \eqref{test} to eliminate the flat planes coming from
great circles with orthogonal supports and \eqref{motion} to move
the one common circle that the two heights fail to detect.

We can now explain the choice of powers of $r$ in \eqref{metric}.
Near orthogonal supports the leading positive terms after
minimization are of orders $r^2 C(A,B)^2$ and $r^3$
(Lemma~\ref{lem:orth-general}). The height terms do not affect
these estimates. Near a common circle the term $uH$ and its
quadratic correction contribute a term of order $u^2$ away from
the plane spanned by $a_1,a_2$. At this plane the first variation
in the direction $-F$ is of order $r^2$ since the circle moves
with speed of order $r$. By taking $u=\varepsilon r^2$ we get
$\varepsilon u r^2=u^2$. We can therefore compare the two
contributions over the entire family of common circles. This is
done in \eqref{eq:doubleminimum}.

\section{The background metric and its flat planes}\label{sec:flat}

In proving Proposition~\ref{criterion} we work on the Grassmann
bundle of cotangent two-planes. By fixing a covector plane $\sigma$
and varying the metric $g$ we let the tangent plane $\sharp_g\sigma$
move with the metric. We write
\[
 \sec_g(\sigma)=\sec_g(\sharp_g\sigma)
     =\frac{N}{|U\wedge V|_g^2},\quad
 N=\ip{R_g(U,V)V}{U}_g ,
\]
where $U,V$ are the $g$-duals of an ordered basis of $\sigma$
and $R_g(U,V)=[\nabla_U,\nabla_V]-\nabla_{[U,V]}$.

A covector plane is \emph{split} if it has a basis
$(v_1,0),(0,v_2)$ with $|v_1|=|v_2|=1$. The supports of $X,Y$
are then the planes spanned by $p_1,v_1$ and $p_2,v_2$,
respectively. Each of these planes determines a great circle.
If the two circles coincide, we say that the split plane is
\emph{aligned} and choose signs so that $X=Y$, as in \eqref{eq:common}.

\subsection{The diagonal Cheeger deformation}
\begin{lemma}[Flat planes and normal Hessian]\label{lem:initial}
The metric $\bar g$ has nonnegative sectional curvature. Its
flat planes are the aligned planes and the split planes with
orthogonal supports. These two families are disjoint compact
submanifolds of the Grassmann bundle. The aligned family has codimension
$4(n-1)$. The orthogonal family is empty for $n=2$ and has codimension
$2n+2$ for $n\ge3$. Along each family the Hessian of sectional
curvature is positive definite in the normal directions.
\end{lemma}
\begin{proof}
Consider the submersion
\[
 S^n\times S^n\times\SO(n+1)\longrightarrow S^n\times S^n,\quad
 (p_1,p_2,Q)\longmapsto(Q^{-1}p_1,Q^{-1}p_2).
\]
We give each sphere the unit round metric and the group the
bi-invariant metric $\ip{\ }{\ }/2$. The map is the quotient
by the diagonal left action of $\SO(n+1)$. At $Q=\Id$ the
pullback of $v$ is $(v_1,v_2,-Z)$, with dual $(v_1,v_2,-2Z)$
and squared length $|v_1|^2+|v_2|^2+2|Z|^2$. This identifies
the quotient metric with $\bar g$ \cite{Cheeger}. Keeping the
covectors fixed gives precisely the usual reparametrization
of planes under a Cheeger deformation \cite{Mueter,Ziller}.

To find the flat planes, choose a basis $(U_1,V_1),(U_2,V_2)$
of a covector plane, identifying each component with a vector
by the round metric. For $i=1,2$ let $M_i=p_1\wedge U_i+p_2\wedge V_i$.
By O'Neill's formula \cite[Corollary~1]{ONeill} applied to the
horizontal lifts $(U_i,V_i,-2M_i)$, the curvature numerator
is bounded below by
\begin{equation}\label{eq:cost}
 |U_1\wedge U_2|^2+|V_1\wedge V_2|^2
                         +2|[M_1,M_2]|^2.
\end{equation}
The last term is one quarter of the squared norm of $[2M_1,2M_2]$
in the group metric.

If the curvature vanishes, both exterior products vanish. The
two projections of the covector plane have rank at most one.
Their ranks add up to at least two, so the plane is split. In
a split frame the last term gives $[X,Y]=0$. Thus $Y$ preserves
the image and kernel of $X$. Since $Y$ is skew-symmetric of rank
two, exactly one restriction is nonzero. The supports therefore
coincide or are orthogonal.

Conversely, in either case the map
\[
 (a,b)\longmapsto (e^{aX}p_1,e^{bY}p_2,e^{-2aX-2bY})
\]
parametrizes a horizontal totally geodesic flat, as $X$ and $Y$
commute and the two momenta are constant. The projection of
this flat is the product of the two great circles. It is again
totally geodesic and flat, and its tangent plane at $(p_1,p_2)$
is dual to the given covector plane.

To compute the normal Hessian we first consider the split
condition, which has codimension $2(n-1)$. At a split frame
the differentials of the two exterior products in \eqref{eq:cost}
are $v_1\wedge\dot U_2$ and $\dot V_1\wedge v_2$. Together they
account for all $2(n-1)$ normal directions.

On the submanifold of split planes we can use the two supports
and a point on each circle as local coordinates. Since $[X,Y]=0$
at the center, we can rotate both supports simultaneously so as to
keep $X$ fixed when differentiating the bracket. The derivative
of $Y$ is of the form $\dot Y=u\wedge v_2+p_2\wedge w$,
where $u,w$ are perpendicular to the support of $Y$. Thus
\[
 |[X,\dot Y]|^2=
 \begin{cases}
 |u|^2+|w|^2 &\text{for equal supports},\\
 |Xu|^2+|Xw|^2 &\text{for orthogonal supports}.
 \end{cases}
\]
The two ranks $2(n-1)$ and four are precisely the codimensions
of the conditions on the supports. Adding $2(n-1)$ for the split
condition gives the asserted codimensions. Thus the common kernel
of the three differentials is the tangent space of the family.
As \eqref{eq:cost} is a sum of squares and equality holds along
the family, the normal Hessian of $N$ is positive definite.
Dividing by the squared area preserves this property.

We shall also need the areas of these frames. In the aligned
case the Gram matrix has diagonal entries three and off-diagonal
entries two. For orthogonal supports it is $3\Id$. The squared
areas are therefore five and nine, respectively.
\end{proof}

\subsection{Transverse minimization}
Why do we need the Hessian estimate? In the examples of
Bourguignon, Deschamps and Sentenac
\cite[Theorem~4.1 and \S\S5.5--5.7]{BDS} each fixed mixed plane
acquires positive curvature for a small interval of the parameter.
The interval depends on the plane, however, and nearby moving planes
can have negative curvature. We shall therefore minimize over
variations of both point and plane.

By averaging we can choose an auxiliary metric on the Grassmann
bundle invariant under the diagonal $\mathrm O(n+1)$-action,
interchange of the factors and the antipodal map on either
factor. Choose disjoint tubular neighborhoods of the two
families in Lemma~\ref{lem:initial}. In normal exponential
coordinates the Hessian of sectional curvature is positive
definite at the center of each normal disk. By compactness
we can choose the radii so that sectional curvature is strictly
convex on each disk. Outside these neighborhoods it is bounded
away from zero.

Both properties persist under small smooth changes of the metric.
By the implicit function theorem and compactness, each disk has
a unique interior minimum depending smoothly on its center and
the parameters. For the disk centered at $\sigma$ we write this
minimum as $k_\sigma$, or simply $k$. The Taylor estimates for
$k_\sigma$ hold with any fixed number of derivatives in $\sigma$.

To see how minimization affects the first two variations, let
$u$ be the parameter and suppose that for $u=0$ the minimum is
zero and occurs at the center of the disk. Write the sectional
curvature before minimization as $K_0+uK_1+u^2K_2+O(u^3)$.
The linear coefficient of the minimum is simply $K_1$ at the
center. The quadratic coefficient is
\begin{equation}\label{eq:reduce}
 \min_w\left\{K_2+\dd K_1(w)+\frac12\dd^2 K_0(w,w)\right\}.
\end{equation}
Here we evaluate all terms at the center and let $w$ vary
over the tangent space of the disk there. Indeed, differentiating
the critical point equation at zero shows that the initial
velocity $w$ of the minimizing point and plane satisfies
$\dd^2K_0(w,\cdot)=-\dd K_1$. Substituting in the Taylor
expansion gives \eqref{eq:reduce}. Thus minimization reduces
$K_2$ by half the squared norm of $\dd K_1$ with respect to
the inverse Hessian of $K_0$ on the disk.

Suppose now that $K_0$ vanishes and is critical along the family
and that $K_1$ vanishes there. Tangent velocities lie in the kernel
of the Hessian of $K_0$ and annihilate $\dd K_1$. Thus in
\eqref{eq:reduce} we can minimize over all velocities or any
complement of the tangent space of the family. Coordinate changes
depending on $u$ and equal to the identity at zero simply translate
the velocities. Since the constant and linear terms vanish, we can
also minimize the quadratic coefficient of the numerator and divide
by the initial squared area.

\subsection{Variations on a totally geodesic flat}
A plane tangent to a totally geodesic flat surface is a critical
point of sectional curvature on the Grassmann bundle, even when
the curvature changes sign. To see this, first vary the plane
at a fixed point. The Gauss and Codazzi equations imply that
all curvature components with three tangent entries vanish.
Along the surface the sectional curvature of the tangent plane
is identically zero. It remains to move the point normally.
For this we vary the surface normally. As the surface is totally
geodesic, the first variation of the induced metric vanishes.
The second fundamental form enters the Gauss equation quadratically,
so the ambient curvature of the tangent plane is stationary as well.

Let us now vary the metric. Choose affine coordinates $a,b$
on the flat with parallel coordinate fields. If $h$ denotes
the metric variation, the first variation of the curvature
numerator is
\begin{equation}\label{eq:var}
 \partial_a\partial_b h_{12}
       -\frac12\left(\partial_b^2h_{11}+\partial_a^2h_{22}\right).
\end{equation}
This follows from the intrinsic curvature formula and the Gauss
equation. When varying the inverse metric we obtain $h_{ij}$
by evaluating the negative of its variation on the covectors
dual to the coordinate fields. Since the plane is critical,
we may use any continuation of it.

On each flat torus in Lemma~\ref{lem:initial} the integral of
\eqref{eq:var} vanishes by periodicity. As the initial squared
area is constant, the first variation of sectional curvature
also integrates to zero. For a deformation into positive curvature
this variation is nonnegative and must therefore vanish on every
initial flat plane. See Strake \cite{Strake} for this obstruction
and Berger \cite{Berger} for the corresponding result on mixed
planes of a product.

\subsection{The curvature formula in covectors}
In Sections~\ref{sec:moving}, \ref{sec:metric} and~\ref{sec:round}
it will be convenient to compute curvature directly from the
inverse metric. Let $U,V$ be the gradients of two functions and put
\[
 F=|U|_g^2,\quad G=|V|_g^2,\quad H=\ip{U}{V}_g,\quad J=[U,V].
\]
The formula of Micheli, Michor and Mumford \cite[Theorem~2.2]{MMM}
for closed one-forms gives
\begin{equation}\label{eq:grad}
\begin{aligned}
 N={}&\frac12(U^2G+V^2F)-U(VH)+\frac12 JH\\
 &+\frac14\big(|\dd H|_g^2-\ip{\dd F}{\dd G}_g-3|J|_g^2\big).
\end{aligned}
\end{equation}
Here we use the inverse metric to pair one-forms. To check
the signs, observe that symmetry of the Hessians gives
\[
 2\nabla_U U=\nabla F,\quad 2\nabla_V V=\nabla G,\quad
 2\nabla_U V=\nabla H+J .
\]
The two iterated covariant derivatives in the numerator contribute
\[
 \frac12 U^2G-\frac14\ip{\dd F}{\dd G}_g
    -V\big(UH-\frac12 VF\big)+\frac14\big(|\dd H|_g^2-|J|_g^2\big).
\]
Subtracting $g(\nabla_J V,U)=g(\nabla_U V,J)$ and using $UV-VU=J$
gives \eqref{eq:grad}. For functions linear in the local coordinates
we obtain the gradients simply by applying the inverse metric
matrix to constant covectors.

\section{Great circles with orthogonal supports}\label{sec:orth}

We first consider the flat planes with orthogonal supports.
Let $X=p_1\wedge v_1$ and $Y=p_2\wedge v_2$ at such a split plane.
Then $(p_1,v_1,p_2,v_2)$ is an orthonormal four-frame.
Put $\tau=C(X,Y)$.

\begin{lemma}\label{lem:orth-general}
For the metric $\bar g_r$ in \eqref{eq:firstmetric} the least
sectional curvature on the normal disk at this plane satisfies
\begin{equation}\label{eq:fourth}
 k(r)=\frac3{64}r^2\tau^2+r^3B+O(r^4),\quad
            B\big|_{\tau=0}=\frac19\Gamma(T).
\end{equation}
Here $B$ depends smoothly on the marked plane and the data.
The same conclusions hold if we add $r^2\mathcal Y+O(r^4)$ to
the inverse metric, where $\mathcal Y$ is any smooth quadratic
form that vanishes on pairs of angular covectors along every
flat torus with orthogonal supports. The remainder is assumed
to be smooth in $r$.
\end{lemma}

\begin{proof}
We shall vary the two terms in \eqref{eq:firstmetric} independently.
The group metric gives the cubic term when $\tau=0$, while the
four-form gives the term quadratic in $\tau$.

\smallskip
\noindent\emph{Changing the group metric.}
Write $\Lambda=2\Id+rT$. We claim that at $\bar g$ the first
variation of curvature with respect to $\Lambda$ vanishes at
the center, as does its differential in the point and plane.
We also claim that the mixed derivative vanishes if the other
variation of the inverse metric vanishes on angular pairs along
all the tori under consideration.

As the operators $J_0\otimes J_0$ span the self-adjoint operators
on $\g$, it suffices to consider $\Lambda=2\Id+\lambda J_0\otimes J_0$.
For $\lambda>0$ we can interpret this as a further Cheeger deformation
by the diagonal flow of $J_0$. The corresponding submersion is
\[
 (p_1,p_2,\ell)\longmapsto(e^{\ell J_0}p_1,e^{\ell J_0}p_2)
\]
from the product of $(S^n\times S^n,\bar g)$ and the line with
metric $\dd\ell^2/\lambda$. Since both momenta are constant on
the original flat torus, the affine graph
\[
 (\xi,\eta)\longmapsto
 (e^{3\xi X}p_1,e^{3\eta Y}p_2,\lambda(\xi\ip{J_0}X+\eta\ip{J_0}Y))
\]
is horizontal and totally geodesic. It projects to a flat whose
parallel coordinate fields are dual to the split angular covectors
rotated by $e^{\ell J_0}$. At the origin both the curvature and
its differential on the Grassmann bundle vanish. Moreover, the
two supports remain orthogonal along the flat. Thus the first
variation in any of the indicated mixed directions vanishes by
\eqref{eq:var}. Differentiating at $\lambda=0$ proves both claims.
By \eqref{eq:reduce} they continue to hold after minimization.

We now return to an arbitrary $\Lambda$ and give the group in
Lemma~\ref{lem:initial} the left-invariant metric $\Lambda^{-1}$.
At the identity the horizontal lifts are $(v_1,0,-\Lambda X)$
and $(0,v_2,-\Lambda Y)$. The two spheres contribute nothing to
the numerator, while the group contributes $r^3\Gamma(T)+O(r^4)$
by Lemma~\ref{lem:cubic}.

It remains to estimate the vertical part of the bracket of smooth
horizontal lifts. It vanishes at $r=0$ and its derivative is linear
in $T$. For a rank-one change we have just seen that the quotient
numerator vanishes. It follows from O'Neill's formula that the
quadratic coefficient of the squared norm of the vertical bracket
vanishes as well. Thus the derivative of the vertical bracket
is zero for every $T$. For the group variation alone the curvature
numerator at the fixed covector plane is therefore
\[
                     r^3\Gamma(T)+O(r^4).
\]

\smallskip
\noindent\emph{The hypersurface $\rho=0$.}
Add $-2\alpha\rho C(X,Y)$ to the inverse metric with group
operator $\Lambda$. To allow for minimization, tilt the first
covector and use $(v_1+\lambda v_2,0),(0,v_2)$ at the center.
Their duals are tangent to the hypersurface and unchanged there.
Under the quotient map $\rho$ pulls back to the inner product of
the two sphere coordinates. Thus $|\nabla\rho|^2=2$ on the
hypersurface for the quotient metric. On the horizontal lifts
the Hessian of the pullback has zero diagonal and mixed entry
$\lambda$. The Hessian downstairs has the same entries.

The change in the covariant metric vanishes on the hypersurface.
On the two dual vectors its differential has zero diagonal and
mixed entry $\alpha\tau\,\dd\rho$ since $C(p_1\wedge v_2,Y)=0$.
By Koszul's formula the mixed entry of the Hessian of $\rho$
therefore becomes $\lambda+\alpha\tau$ while the diagonal entries
remain zero. As the intrinsic metric of the hypersurface has not
changed, the Gauss equation gives the exact change in the numerator
\[
         \frac12\big((\lambda+\alpha\tau)^2-\lambda^2\big).
\]
At the center, taking $\alpha=r$ gives the numerator
$r^2\tau^2/2+r^3\Gamma(T)+O(r^4)$.

\smallskip
\noindent\emph{Minimizing the quadratic coefficient.}
Suppose first that $\tau=0$. Varying the four-form alone
preserves the original totally geodesic flat torus and the duals
of its angular covectors. Indeed, the change vanishes on the torus
and so do its first derivatives on angular pairs. The assertion
now follows by inversion and Koszul's formula. In particular, the
differential of the first variation of curvature vanishes at the
center. By linearity in $C$ we can therefore replace $C$ by
$\tau$ times the volume form of the four-frame, extended by
orthogonal projection, when computing \eqref{eq:reduce}.

To see which velocities can affect the minimum, reflect in
$v_1^\perp$ and $v_2^\perp$ separately, acting on both spheres.
Each reflection fixes the center and changes the sign of the
four-form. Thus only the component of a velocity that is odd
under both reflections can contribute to the linear functional
in \eqref{eq:reduce}. No variation of the point has this property.
For the first covector the only such direction is $(v_2,0)$
and for the second it is $(0,v_1)$. Indeed, the initial covectors
have opposite characters and their complement in the two cotangent
spaces contains just one more copy of each character. The difference
of the two tilts rotates $v_1,v_2$ simultaneously and is therefore
tangent to the family of flat planes. By invariance of the initial
Hessian it suffices to use the first tilt.

For $\bar g$ the numerator on this tilt is $16\lambda^2/5$.
To see this, note that the bracket of the momenta is
$M=\lambda p_1\wedge p_2$. The horizontal contribution is
therefore $2\lambda^2$ by \eqref{eq:cost}. To compute the
vertical bracket, pair it with the fundamental field of a
generator $J_0$. In the exterior derivative of the dual one-form
the sphere terms vanish since the lifts are split. The group
part of the form is $\ip{J_0}{\dd Q\,Q^{-1}}/2$ in the group
coordinate $Q$. Its exterior derivative on the lifts is
$2\ip{J_0}M$. The metric on vertical generators is
$\ip{J_0}{J_0}/2+|J_0p_1|^2+|J_0p_2|^2$, with eigenvalue $5/2$
on $p_1\wedge p_2$. Thus the vertical bracket contributes
$(3/4)4\lambda^2/(5/2)=6\lambda^2/5$, as claimed.

Taking $\lambda=rs$ and $\alpha=r$, we see that the quadratic
coefficient of the numerator after minimization is
\[
    \min_s\left\{\frac{16}{5}s^2+s\tau+\frac12\tau^2\right\}
                 =\frac{27}{64}\tau^2 .
\]
Dividing by nine gives the first term in \eqref{eq:fourth}.
When $\tau=0$ the minimizing plane and point move by $O(r^2)$
as the differential of the first variation vanishes. The minimum
and the value at the center then differ by $O(r^4)$. This proves
the assertion about the cubic term.

\smallskip
\noindent\emph{Higher-order changes.}
By \eqref{eq:var} the first variation in the direction
$\mathcal Y$ vanishes on the torus, leaving the quadratic
coefficient unchanged. For $\tau=0$ the displacement is still
$O(r^2)$. Only the mixed derivative with the first variation
of the inverse metric can affect the cubic. We have seen that
this vanishes for the group variation. For the four-form
variation we need only apply \eqref{eq:var} to $\mathcal Y$
on the unchanged flat for each $\alpha$.
\end{proof}

Let us apply the lemma to \eqref{metric}. The tensor
$\mathcal Y=\varepsilon H-\varepsilon^2F/64$ vanishes on angular
pairs as required. For the terms involving $F_w$ this follows
from orthogonality of the supports, and for $H$ from the second
expression for $\cL_w$. Assuming \eqref{test}, we get by
compactness a uniform positive lower bound for $B$ near $\tau=0$
for bounded $\varepsilon$. Away from this set the quadratic term
dominates. Thus for some $c>0$ and all sufficiently small $r>0$,
\begin{equation}\label{eq:perplower}
                   k(r)\ge c(r^2\tau^2+r^3).
\end{equation}
Notice that we have used no regularity of the zero set of $\tau$.

\section{Motion of the common great circle}\label{sec:moving}

We are left with the aligned planes. As in the construction of
Fang and Wu \cite[Lemma~1.1]{FW}, we shall follow the two-plane
supporting the common great circle. For $\bar g$ each aligned
plane is dual to the tangent plane of a torus obtained by taking
the product of a great circle with itself. What becomes of this
torus as we vary $r$?

Before introducing the heights we can deform the universal cover
of the torus through totally geodesic flat immersions. Only the
diagonal momentum enters into the motion of the circle, as $C$
and its first variation vanish whenever all four arguments lie
in the same two-plane.

We use primes for derivatives with respect to $\ell$ and dots
for derivatives along a geodesic.

\begin{lemma}[Motion of the common circle]\label{lem:moving}
For $\bar g_r$ the dual of each aligned plane in \eqref{eq:common}
is tangent to a totally geodesic flat. On this flat there are
local affine coordinates $\xi,\eta$ for which the coordinate
fields are dual to the split angular covectors. If $X=Y=P$
at the origin, the common unit bivector $P(\ell)$ satisfies
\[
 P'(\ell)=[TP(\ell),P(\ell)],\quad P(0)=P,\quad
 \ell=r(\xi+\eta).
\]
The squared area of the coordinate frame is $5+2r\ip{TP}{P}$.
\end{lemma}
\begin{proof}
Given $P=p_1\wedge v_1=p_2\wedge v_2$, we solve
\[
 U'(\ell)=(TP(\ell))U(\ell),\quad U(0)=\Id,\quad
 P(\ell)=U(\ell)PU(\ell)^{-1}.
\]
Differentiating the last identity gives the desired equation for
$P(\ell)$. Recall that for $r=0$ the duals of $(v_1,0),(0,v_2)$
have angular velocities $(3,2)$ and $(2,3)$ on the torus. Let us
keep these velocities and rotate both circles by $U(\ell)$.
This gives the surface
\begin{equation}\label{eq:surface}
 (\xi,\eta)\longmapsto
 \big(U(\ell)e^{(3\xi+2\eta)P}p_1,\ U(\ell)e^{(2\xi+3\eta)P}p_2\big),
 \quad \ell=r(\xi+\eta).
\end{equation}
To see that straight lines on the parameter plane give geodesics,
consider a line with constant velocities $\dot\xi,\dot\eta$ and
put $X=\dot\xi P(\ell)$ and $Y=\dot\eta P(\ell)$. In differentiating
$C(X,Y)$ we always have three arguments in the common support.
Thus the differential of $\rho C(X,Y)$ vanishes along the line,
and Hamilton's equations for $\bar g_r^{-1}/2$ become
\begin{align*}
 \dot p_1&=(X+2Z+r TZ)p_1,&
 \dot X&=[2Z+r TZ,X],\\
 \dot p_2&=(Y+2Z+r TZ)p_2,&
 \dot Y&=[2Z+r TZ,Y].
\end{align*}
To obtain these equations, note that the Hamiltonian $\ip{J}{X}$
rotates both $p_1$ and $v_1$ with generator $J$, so that
$\dot X=[J,X]$. Now use the chain rule and the identities
$|v_1|^2=|X|^2$ and $|v_2|^2=|Y|^2$.
Differentiating \eqref{eq:surface} gives the two equations for
the positions. The equations for the momenta follow from
$\dot\ell=r(\dot\xi+\dot\eta)$ and $[X,Y]=0$.

Thus each straight line gives an affinely parametrized geodesic.
Polarizing the geodesic equation in $\dot\xi,\dot\eta$, we see
that the coordinate fields are parallel along the surface. In
particular the surface is totally geodesic and flat. The two
coordinate lines give the claimed dual covectors. It follows
that the coordinate fields have Gram matrix
\[
 \begin{pmatrix}3&2\\2&3\end{pmatrix}
 +r\ip{TP(\ell)}{P(\ell)}
          \begin{pmatrix}1&1\\1&1\end{pmatrix}.
\]
Since $\ip{TP(\ell)}{[TP(\ell),P(\ell)]}=0$, we see that
$\ip{TP(\ell)}{P(\ell)}$ is constant. The determinant now gives
the formula for the squared area.
\end{proof}

\subsection{Second variation for one height}\label{subsec:jet}

Let us first see what a single height does to the curvature of
an aligned plane at $\bar g$. The calculation works in all
dimensions $n\ge2$. For Proposition~\ref{criterion} we need only
consider a fixed vector defining the height. In Theorem~\ref{th:least},
however, we also need to know how the normal component of this
vector changes to first order as the support moves. We shall
treat both cases at once.

Write $v=(v_1,v_2)$, $X=p_1\wedge v_1$, $Y=p_2\wedge v_2$ and
$\rho=p_1\cdot p_2$. For a smooth vector-valued function
$w=w(p_1,p_2)$ defined locally, consider the inverse metric
\begin{equation}\label{eq:height}
 \bar g^{-1}(v,v)+4u\cL_w(X,Y)
                   -16u^2\rho\,(w\wedge X)\cdot(w\wedge Y).
\end{equation}
At an aligned plane $\sigma$ we use the frame dual to the split
angular covectors, so that $X=Y=P$. Let $B_0(w)$ be the least
possible coefficient of $u^2$ in the curvature numerator as we
vary the initial velocities of the point and plane. Since
$\cL_w$ vanishes on angular pairs along every aligned flat,
the first variation vanishes by \eqref{eq:var}. We can therefore
use \eqref{eq:reduce}. Dividing by the squared area gives
$B_0(w)/5$ as the corresponding coefficient in the sectional
curvature.

\begin{proposition}[Constant and affine heights]\label{prop:jet}
Let $w^\perp$ be the component of the height vector perpendicular
to the support of $P$. Choose the affine coordinates $\xi,\eta$
of Lemma~\ref{lem:moving} at $\bar g$ with the marked point as
origin. Suppose that on a patch of the torus
\[
              w^\perp=w_0+(\xi+\eta)w_1
\]
with $w_0,w_1$ constant. Then
\begin{equation}\label{eq:jet}
 B_0(w)=\frac{9-\rho}{3+\rho}|w_0|^2+R(\rho)|w_1|^2,
\end{equation}
where
\begin{equation}\label{eq:R}
 R(\rho)=-\frac{357}{8}
        +\frac{(1+\rho)(861-432\rho-8\rho^2)}{8(3-\rho)} .
\end{equation}
In particular, for any constant $w$,
\[
 B_0(w)=\frac{9-\rho}{3+\rho}|w^\perp|^2
         \ge 2|w^\perp|^2.
\]
The minimum of $R$ occurs only at $\rho=-1$ and is
nondegenerate in the relative angle.
\end{proposition}

\subsubsection{The data along a flat}
To see why only the normal component of $w$ along the flat
matters, we first make a general observation about variations
of the inverse metric.

\begin{lemma}\label{lem:flat-data}
Suppose that $g$ admits a totally geodesic flat surface with
parallel coordinate fields. We call their $g$-duals angular
covectors. Consider a smooth family of metrics with
\[
 g_u^{-1}=g^{-1}+uH_1+u^2H_2+O(u^3)
\]
where $H_1$ vanishes on angular pairs along the surface.
Vary the point and plane starting with a tangent plane of the
surface and the given frame. The coefficient of $u^2$ in the
curvature numerator depends only on the initial velocity of
this variation. For fixed $g$ and initial velocity it is
determined by the following data along the surface.
\begin{enumerate}
\item[\textup{(i)}] $H_1$ with one angular argument and one arbitrary argument,
\item[\textup{(ii)}] $\nabla_V H_1$ on angular pairs for every ambient vector $V$,
\item[\textup{(iii)}] $H_2$ on angular pairs.
\end{enumerate}
Here $\nabla$ is the connection of $g$. Tangential derivatives
of these data through order two suffice.
\end{lemma}

\begin{proof}
We saw in Section~\ref{sec:flat} that the initial plane is a
critical point of sectional curvature with critical value zero.
By \eqref{eq:var} the first variation with respect to the metric
also vanishes. Thus neither the acceleration of the point and
plane nor the choice of extension of the frame affects the
coefficient of $u^2$.

We can realize any initial velocity by varying a patch of the
surface. In fact, the value of the variation field $V$ gives
the velocity of the point, while the normal components of its
two tangential derivatives give the velocity of the plane.
We are free to prescribe these independently. Inverting the
expansion of $g_u^{-1}$, we see that the coefficients of $u$
and $u^2$ in the ambient metric are, respectively,
\[
 h=-gH_1g,\quad gH_1gH_1g-gH_2g .
\]
On tangent pairs we need only \textup{(i)} and \textup{(iii)}
to compute the second coefficient. If $E,F$ are coordinate
fields, the variation of the restriction of $h$ contributes
\[
 (\nabla_V h)(E,F)+h(\nabla_E V,F)+h(E,\nabla_F V).
\]
For this we need \textup{(i)} and \textup{(ii)}. The remaining
terms in the induced metric depend only on $g$ and the chosen
variation of the patch. Two tangential derivatives now give
the intrinsic curvature numerator.

It remains to consider the second fundamental form in the Gauss
equation. Since it vanishes initially, only its first variation
enters at order $u^2$. By Koszul's formula the metric variation
involves tangential derivatives of $h$ with one tangent argument
and normal derivatives of $h$ on tangent pairs. As the surface
is totally geodesic, \textup{(i)} and \textup{(ii)} determine
these derivatives.
\end{proof}

If we pass from tangent planes to their duals, the initial
velocity changes by a term determined by \textup{(i)}. Since
the linear coefficient vanishes on the entire aligned family,
this translation leaves the minimum in \eqref{eq:reduce} unchanged.

We can apply the lemma with $\bar g$ as in \eqref{eq:height}
or with a metric admitting the moving flats of
Lemma~\ref{lem:moving}. In either case we may replace $w$ along
the flat by its component normal to the support and extend it
arbitrarily off the flat. To see this, let $v_*$ take values in
the support along the flat. There we have
\[
  p_1\wedge P(\ell)=p_2\wedge P(\ell)=v_*\wedge P(\ell)=0.
\]
Thus in $(p_2\wedge X)\cdot(v_*\wedge Y)$ each factor vanishes
when its argument is angular. It follows that the product
vanishes when either argument is angular and its differential
vanishes when both are angular. The same holds for the other
summand in $\cL_{v_*}$. Consequently \textup{(i)} and
\textup{(ii)} in Lemma~\ref{lem:flat-data} are unchanged if we
subtract $v_*$ from $w$. This includes the case where $v_*=0$
along the flat. For \textup{(iii)} simply note that
$|w\wedge P(\ell)|^2=|w^\perp|^2$.

\begin{proof}[Proof of Proposition~\ref{prop:jet}]
We may now assume that $w=w_0+(\xi+\eta)w_1$ along the original
torus. We claim that the minimum is a quadratic form in $w_0,w_1$
with no mixed term. In fact, the constant, linear and quadratic
terms in the velocity in \eqref{eq:reduce} are respectively
quadratic, linear and constant in the height data. Thus the
minimizing normal velocity is linear in $w_0,w_1$. To see that
the mixed term vanishes, interchange the factors and reflect
the circle so as to exchange the two points, fixing the
orthogonal complement of the support pointwise. This fixes the
initial point and plane and takes $(\xi,\eta)$ to $(-\eta,-\xi)$.
The minimum is therefore unchanged under $w_1\mapsto-w_1$.

By orthogonal invariance we need only fix a unit normal $w_*$
and consider $(w_0,w_1)=(w_*,0)$ and $(0,w_*)$ in turn.
In either case we can do the entire calculation on a product
of two-spheres. Indeed, reflection in the three-space spanned
by the support and $w_*$ preserves both variations and hence
fixes the unique minimizing normal velocity. The initial plane
is fixed pointwise, and a plane velocity is a linear map from
the plane to its orthogonal complement. Thus the fixed vectors
in the tangent space of the Grassmann bundle are precisely the
variations of point and plane within this three-space in both
factors. By extending the height vector equivariantly under the
reflection we make the corresponding product of two-spheres
totally geodesic for the model metric.

Let $\theta,\varphi$ be the initial angles on the circle and put
$\rho=\cos(\theta-\varphi)$, $d=\sin(\theta-\varphi)$. For the
moment assume that $|\rho|<1$. Using angular increments
$\alpha_1,\alpha_2$ and heights $h_1,h_2$, we write the two points as
\[
 \sqrt{1-h_1^2}\,\omega(\theta+\alpha_1)+h_1 w_*,\quad
 \sqrt{1-h_2^2}\,\omega(\varphi+\alpha_2)+h_2 w_* ,
\]
where $\omega$ parametrizes the oriented circle by arc length.
On the original flat $\alpha_1=3\xi+2\eta$ and
$\alpha_2=2\xi+3\eta$. Thus $\xi+\eta=(\alpha_1+\alpha_2)/5$.
We extend $w$ independently of $h_1,h_2$ and write $uw=\lambda w_*$
with
\[
 \lambda=u\quad\text{or}\quad \lambda=u(\alpha_1+\alpha_2)/5
\]
for the constant and varying heights, respectively. Denote the
cosine and sine of $\theta-\varphi+\alpha_1-\alpha_2$ by
$\widetilde\rho$ and $\widetilde d$. In the coordinates
$(\alpha_1,\alpha_2,h_1,h_2)$ the nonzero entries of the
inverse metric, up to symmetry and to the orders needed in
\eqref{eq:grad}, are
\begin{gather*}
 g^{12}=2+2\widetilde\rho\,h_1h_2
   +2\lambda(\widetilde\rho-1)(h_1+h_2)-8\widetilde\rho\,\lambda^2,\\
 \begin{aligned}
 g^{11}&=3+3h_1^2, & g^{22}&=3+3h_2^2,\\
 g^{14}&=2(h_1+\lambda)\widetilde d, &
 g^{23}&=-2(h_2+\lambda)\widetilde d,\\
 g^{33}&=g^{44}=3, & g^{34}&=2\widetilde\rho.
 \end{aligned}
\end{gather*}
For example, the angular and normal momenta of the first factor are
\[
 P+\frac{h_1}{\sqrt{1-h_1^2}}w_*\wedge \omega'(\theta+\alpha_1),
 \quad \sqrt{1-h_1^2}\,\omega(\theta+\alpha_1)\wedge w_* .
\]
We substitute these and the corresponding momenta of the second
factor in \eqref{eq:height}, assigning degree one to $h_1,h_2,u$
and degree zero to the angles. We need terms through degree two
in the angular block, one in the mixed block and zero in the
normal block. To see this, note that the normal components of
the covectors and their duals have degree at least one. Each
normal derivative occurring in a directional derivative comes
with such a factor. In the second line of \eqref{eq:grad} the
differentials and bracket vanish initially, so it suffices to
keep their linear terms.

We can now see the advantage of assuming $|\rho|<1$. The
two points determine a unique great circle. On the product of
two-spheres, varying the points and with them their common circle
accounts for all four directions tangent to the aligned family.
Thus in \eqref{eq:reduce} we can fix both points and vary just
the four normal components of the two angular covectors.

The reflection followed by interchange preserves the constant
height and reverses the varying height. It interchanges the
angular covectors with a minus sign and the normal covectors
with a plus sign. Thus it suffices to determine the variation
of the first angular covector. Let $x_1,x_2$ be the components
of this variation in the directions $\dd h_1,\dd h_2$.
By symmetry and uniqueness the minimizing covectors are
\[
 \begin{aligned}
 \dd\alpha_1&+u(x_1\,\dd h_1+x_2\,\dd h_2),\\
 \dd\alpha_2&\pm u(x_2\,\dd h_1+x_1\,\dd h_2)
 \end{aligned}
\]
to first order in $u$. We take the minus sign for the constant
height and the plus sign for the varying height. Let $N_-,N_+$
be the corresponding coefficients of $u^2$ in the curvature
numerator.

To keep track of the normal derivatives we shall use matrix
notation. Extend both covectors to have constant coefficients
in our coordinates. In the above expressions for the inverse
metric put $h_i=u y_i$, keeping the original coordinate frame.
The terms we have retained give the matrix
\[
 \begin{pmatrix}M+u^2 A_2&uB\\ uB^{\mathsf T}&D\end{pmatrix},
 \quad M=\begin{pmatrix}3&2\\2&3\end{pmatrix},
 \quad D=\begin{pmatrix}3&2\widetilde\rho\\2\widetilde\rho&3\end{pmatrix}.
\]
Let $x^{(1)}=(x_1,x_2)^{\mathsf T}$ and
$x^{(2)}=\pm(x_2,x_1)^{\mathsf T}$. Denote the $i$th row
of $B$, written as a column, by $B_i$. Set
\[
 \begin{aligned}
  z_i&=B_i+Dx^{(i)},\quad
  D_i=\sum_j M_{ij}\partial_{\alpha_j}+z_i\cdot\partial_y,\\
  H_{ij}&=(A_2)_{ij}+B_i\cdot x^{(j)}+ B_j\cdot x^{(i)}
                   +x^{(i)}\cdot Dx^{(j)} .
 \end{aligned}
\]
To second order the inner products of the gradients are
$M_{ij}+u^2H_{ij}$. To differentiate these expressions along
the gradients we need only use $D_i$, since the normal velocities
are $u z_i$ to first order. The coefficient of $u$ in the bracket
is normal and equals $j_*=D_1 z_2-D_2 z_1$. Writing $\partial_y$
for the column of $y$-derivatives, we obtain from \eqref{eq:grad}
at $\alpha=y=0$
\[
 \begin{aligned}
 N_\pm={}&\frac12\big(D_1^2H_{22}+D_2^2H_{11}
                          -(D_1D_2+D_2D_1)H_{12}\big)\\
 &+\frac14\big(\partial_yH_{12}\cdot D\partial_yH_{12}
        -\partial_yH_{11}\cdot D\partial_yH_{22}
        -3j_*\cdot D^{-1}j_*\big).
 \end{aligned}
\]
Both angular derivatives of $\lambda/u$ vanish for the constant
height and equal $1/5$ for the varying height. Thus at the origin
we obtain for $j_*$, respectively,
\begin{align*}
 &-2\big(d((2\rho-1)x_1+4x_2)-2\rho^2+\rho+2\big)(1,-1),\\
 &-2d\big((2\rho+1)x_1+4x_2+1\big)(1,1).
\end{align*}
To collect the quadratic terms let us put
\[
 Q_\rho(x_1,x_2)=4(1-\rho)(3+\rho)(x_1-x_2)^2
           -12(1-\rho)(x_1-x_2)x_2+(9-4\rho)x_2^2 .
\]
Substituting and using $d^2=1-\rho^2$, we obtain
\begin{align}
 \frac{3-2\rho}{2}N_-&=Q_{-\rho}(-x_1,x_2)+12d(x_1+2x_2)+9-8\rho,\notag\\
 \frac{3+2\rho}{2}N_+&=Q_\rho(x_1,x_2)-2(8\rho^2+\rho-9)x_1\notag\\
           &\hspace{21mm}+2(6\rho^2-7\rho-9)x_2+19\rho^2+24\rho-3 .
 \label{eq:twoquad}
\end{align}

The determinant of the matrix of $Q_\rho$ is
$8(3-\rho)(1-\rho)(3+2\rho)>0$ for $|\rho|<1$. Solving the
critical point equations in \eqref{eq:twoquad}, we obtain
\begin{align*}
 (x_1,x_2)_-&=\left(\frac{3d(2\rho+1)}{4(\rho+1)(\rho+3)},-\frac{3d}{2(\rho+3)}\right),\\
 (x_1,x_2)_+&=\left(\frac{4\rho^2+68\rho-45}{8(3-\rho)},\frac{2\rho^2+23\rho-9}{4(3-\rho)}\right).
\end{align*}
At these points, using $d^2=1-\rho^2$ once more, we find
\[
 \min N_-=\frac{9-\rho}{3+\rho},\quad
 \min N_+=\frac{4\rho^3+220\rho^2-393\rho+105}{4(\rho-3)}=R(\rho).
\]
At $\rho=\pm1$ we can rotate the circle without moving either
point, so the variations in \eqref{eq:twoquad} are no longer
transverse. In fact, for the constant height the minimizing
$x_1$ is unbounded as $\rho\downarrow-1$. Recall, however,
that for $|\rho|<1$ we get the same minima as on the normal
disks of Section~\ref{sec:flat}. Since the latter depend smoothly
on the angles, the formulas for the minimum values extend to
both endpoints.

Since there is no mixed term, this proves \eqref{eq:jet}.
Finally, $861-432\rho-8\rho^2>0$ on $[-1,1]$ and $1+\rho$
has a double zero at relative angle $\pi$, giving both
assertions about $R$.
\end{proof}

\subsection{The two heights and the moving support}
We are now ready to prove Proposition~\ref{criterion}. For a
marked common support $E$ with unit rotation $P$ put
\[
 f(P)=F(P,P)=|a_1^\perp|^2+|a_2^\perp|^2,\quad
 E_T(P)=\frac12\left.\frac{\dd^2}{\dd\ell^2}f(P(\ell))\right|_{\ell=0},
\]
where $P(\ell)$ is as in Lemma~\ref{lem:moving}. Note that $f$
vanishes precisely at the two orientations of
$\operatorname{span}(a_1,a_2)$. It is here that we need the
motion of the support.

\begin{proof}[Proof of Proposition~\ref{criterion}]
For the moment let us vary $u$ independently in
\[
              \bar g_r^{-1}+u(H-\lambda F)-16u^2\rho F_- .
\]
At $u=0$ Lemma~\ref{lem:moving} gives a totally geodesic flat
through the center of the disk. Thus the center is a critical
point and, by strict transverse convexity, minimizes curvature on
the disk for all small $r$. Now $H$ vanishes on angular pairs
along the moving flat. On the parallel frame $-\lambda F$
contributes only the mixed entry $\lambda f(P(\ell))/2$ to
the metric variation. By \eqref{eq:var} and $\ell=r(\xi+\eta)$
the coefficient of $u$ in the numerator is exactly
$\lambda r^2 E_T(P)$. Thus we get both powers of $r$ before
making any Taylor estimates.

Let $Q$ denote the coefficient of $u^2$ in the numerator after
minimization at $r=\lambda=0$. For these values of the parameters
we have added to $\bar g^{-1}$ the sum
\[
   (4u\cL_{a_1}-16u^2\rho F_{a_1})+J^*(4u\cL_{a_2}-16u^2\rho F_{a_2}).
\]
By Lemma~\ref{lem:flat-data} we may project both vectors onto
$E^\perp$. We again get a quadratic form in the two projections.
To see that there is no mixed term, reflect $E$ so as to exchange
the marked points, act trivially on $E^\perp$ and interchange
the factors. This fixes the marked plane and preserves the first
summand. In the second summand it reverses the sign of the linear
term, as the two terms in $J^*\cL_{a_2}$ occur with opposite
signs. Applying Proposition~\ref{prop:jet} with relative cosines
$\rho$ and $-\rho$, respectively, we obtain
\begin{equation}\label{eq:twoheights}
 Q=\frac{9-\rho}{3+\rho}|a_1^\perp|^2+
             \frac{9+\rho}{3-\rho}|a_2^\perp|^2\ge2f(P).
\end{equation}

At $u=0$ the squared area is $5+2r\ip{TP}P$. Since the minimum
on the disk depends smoothly on the parameters, we obtain on
setting $\lambda=\varepsilon/64$ and $u=\varepsilon r^2$
\begin{equation}\label{eq:doubleminimum}
 k_\sigma(r,\varepsilon)
 =\frac{\varepsilon^2r^4}{5}
   \left(Q+\frac{E_T(P)}{64}+O(r+|\varepsilon|)\right).
\end{equation}
Indeed, we divide the term linear in $u$ by the initial squared
area. The coefficient of $u^2$ in sectional curvature at
$r=\lambda=0$ is $Q/5$, as the linear coefficient vanishes there.
The estimates for the remainders are uniform by compactness of
the family of centers.

It remains to estimate the second derivative along the moving
support. To do this, regard $F$ as an operator on bivectors.
Its eigenvalues are $0,1,2$ on basis elements containing two,
one or neither of $a_1,a_2$, respectively, if we start our
orthonormal basis with $a_1,a_2$. Thus $f(P)\ge1-\ip P{A_*}^2$.
Writing $Z_0=P'(0)=[TP,P]$, we have
\[
 P''(0)=[TZ_0,P]+[TP,Z_0],\quad |Z_0|\le3,\quad |P''(0)|\le9|Z_0|.
\]
Here we have used $\|\ad_P\|=1$ for a unit simple rotation $P$
and the inequality $|[U,V]|\le2|U||V|$. Since $Z_0\perp P$,
we also have $\ip{Z_0}{A_*}^2\le9f(P)$. It follows that
\begin{align*}
 E_T(P)&=F(Z_0,Z_0)+F(P,P''(0))\\
 &\ge |Z_0|^2-9 f(P)-9\sqrt{2 f(P)}\,|Z_0|\\
 &\ge \frac12|Z_0|^2-90 f(P).
\end{align*}
Combining this with \eqref{eq:twoheights}, we obtain
\[
 Q+\frac{E_T(P)}{64}\ \ge\
           \frac12 f(P)+\frac1{128}|[TP,P]|^2 .
\]
By \eqref{motion} the two terms on the right cannot vanish
simultaneously. Compactness now gives the desired positive lower
bound in \eqref{eq:doubleminimum}. On the orthogonal disks, when
present, we have the stronger lower bound \eqref{eq:perplower}.
Outside the two neighborhoods the curvature is uniformly positive.
This proves the lower bound. For the upper bound it suffices to
consider any aligned disk. When $\varepsilon=0$ strict convexity
shows that the only zeros are the centers of the aligned disks.
\end{proof}

\section{The six- and seven-sphere products}\label{sec:hopf}

We shall construct the metrics for $n=6,7$ and obtain the examples
for $n=2,3$ by restricting both projections to fixed
point sets. In each case we can choose a four-form that makes
$K_T$ positive on the required orthogonal pairs. A four-form alone,
however, cannot move the common circle. For this we make a rank-one
change in the operator on bivectors. When $n=7$ we can arrange
that this also gives us a common Berger metric on $S^7$.

We take
$V=\HH\oplus\HH$, $W=\HH\oplus0$ when $n=7$, and
$V=\operatorname{Im}\mathbb O$, $W=\operatorname{Im}\HH$ when $n=6$.
In either case $S(W)$ is an equatorial $S^{n-4}$.
\subsection{The two four-forms}
\noindent\emph{The seven-sphere.}
For $\xi=(u,v)\in\operatorname{Im}\HH\oplus\HH$ define
\[
 I_\xi(a,b)=(ua-b\bar v,av-ub).
\]
Using quaternion multiplication we see that $I_\xi$ is skew-symmetric
and $I_\xi^2=-|\xi|^2\Id$. Let $I_1,\ldots,I_7$ correspond to
an orthonormal basis of $\operatorname{Im}\HH\oplus\HH$.
We normalize the Cayley form by
\begin{equation}\label{eq:cayley}
 \Phi(P,Q)=\ip{P}{Q}
       -\sum_{\nu=1}^7\ip{I_\nu}{P}\ip{I_\nu}{Q}.
\end{equation}
To see that this is indeed a four-form, note that for $|p|=1$
the seven vectors $I_\nu p$ form an orthonormal basis of $p^\perp$.
Thus $\Phi(p\wedge u,p\wedge w)=0$. Polarizing in $p$ shows that
the expression is alternating in all four variables.

\noindent\emph{The six-sphere.}
We multiply octonions according to the rule
\[
 (a+b\ell)(c+d\ell)=(ac-\bar d b)+(da+b\bar c)\ell
 \quad (a,b,c,d\in\HH).
\]
For $x,y\in V=\operatorname{Im}\mathbb O$ let $x\times y$
be the imaginary part of $xy$. Define
\begin{equation}\label{eq:phi}
 \Phi(x\wedge y,z\wedge w)=
 \ip{x\wedge y}{z\wedge w}-\ip{x\times y}{z\times w}.
\end{equation}
As the octonion norm is multiplicative, $|x\times y|^2=|x\wedge y|^2$.
Polarizing as before shows that we again have a four-form.
In either case we also use $\Phi$ to denote the corresponding
self-adjoint operator on $\Lambda^2 V$.

\subsection{The cubic term for the two four-forms}
The advantage of these choices is that in each case $\Phi$
is a linear combination of the identity and the orthogonal
projection onto a Lie subalgebra. For orthogonal supports put
$\tau=\Phi(X,Y)$. Our formula for $\Gamma(\Phi)$
gives a quantitative version of Wulle's noncommutation criterion
\cite[Lemma~4.10]{Wu}.

\begin{lemma}\label{lem:bracket}
For $n=7$ let $\Pi$ be the orthogonal projection onto the image of
$\mathfrak{spin}(7)$ in $\mathfrak{so}(8)$ under the spin
representation. For $n=6$ let it be the orthogonal projection onto
$\mathfrak g_2\subset\mathfrak{so}(7)$.
If $X,Y$ are unit simple rotations with orthogonal supports, then
\begin{equation}\label{eq:exact}
 \Gamma(\Phi)=
 \begin{cases}
 64|[\Pi X,\Pi Y]|^2=4(1-\tau^2),& n=7,\\
 27|[\Pi X,\Pi Y]|^2=2(1-\tau^2),& n=6.
 \end{cases}
\end{equation}
\end{lemma}
\begin{proof}
Let us first suppose that $\Pi$ is the orthogonal projection
onto an arbitrary Lie subalgebra. It then commutes with the
adjoint action of this subalgebra. In our normalization the
projection formula of Huizenga and Tapp \cite[(3.1)]{HT} gives
\[
 \Gamma(a\Pi+b\Id)=a^3|[\Pi X,\Pi Y]|^2 .
\]
To see this, observe that adding a multiple of the identity to
$H$ in \eqref{eq:gamma} leaves $C_1,C_2$ unchanged. The extra terms
cancel by the Jacobi identity used in Lemma~\ref{lem:cubic}.
For $H=\Pi$ we have by equivariance
\[
 \Pi C_1=\Pi C_2=[\Pi X,\Pi Y],\quad
 \Pi[X,\Pi X]=\Pi[Y,\Pi Y]=0 .
\]
Substituting and using homogeneity gives the claim.

\smallskip
\noindent\emph{The seven-sphere.}
The generators in \eqref{eq:cayley} satisfy
$I_\alpha I_\beta+I_\beta I_\alpha=-2(\alpha\cdot\beta)\Id$.
The seven generators together with the twenty-one products
$I_iI_j$, $i<j$, form an orthogonal basis of $\mathfrak{so}(8)$.
Each has squared norm four. To check orthogonality it suffices
to see that a product of one to four distinct generators has
trace zero. If the number of factors is even, conjugate by one
of the factors. If it is odd, conjugate by a generator which
does not occur in the product. Either way the product changes sign.

The products $I_iI_j$, $i<j$, span the spin Lie algebra.
By the Clifford relations the bracket of two generators or of two
products belongs to this algebra, while the bracket of a generator
with a product belongs to the span of the generators.
It now follows from \eqref{eq:cayley} that $\Phi=4\Pi-3\Id$.

Let $\alpha_i=\ip{I_i}{X}$ and $\beta_i=\ip{I_i}{Y}$. Then
$|\alpha|=|\beta|=1$ and $\alpha\cdot\beta=-\tau$ by
\eqref{eq:cayley}. The components of $X,Y$ normal to the spin
algebra are therefore $I_\alpha/4,I_\beta/4$. Projecting
$[X,Y]=0$ onto the algebra we obtain
\[
 [\Pi X,\Pi Y]=-\frac1{16}[I_\alpha,I_\beta].
\]
Another application of the Clifford relations gives
$|[I_\alpha,I_\beta]|^2=16(1-\tau^2)$, as desired.

\smallskip
\noindent\emph{The six-sphere.}
Write $X=a\wedge b$, $Y=c\wedge d$ using an orthonormal
four-frame, and let $E,F$ denote the two supports. Put
$C_a b=a\times b$ and define $L:\Lambda^2 V\to V$ by
$L(a\wedge b)=a\times b$. Then $L^*a=C_a$ and $LL^*=3\Id$.
In fact, for a unit vector $a$ the map $C_a$ vanishes on $a$
and defines an orthogonal complex structure on $a^\perp$.
Consequently $|C_a|^2=3$. It follows that $\Id-\frac13 L^*L$
is the orthogonal projection onto $\ker L$.

We next identify $\ker L$ with $\mathfrak g_2$. With
$\alpha=a\times b$ let us first see why $3X-C_\alpha$ is a
derivation. Choose a unit vector $\ell'$ orthogonal to the
quaternion subalgebra generated by $a,b$. The basic triple
$(a,b,\ell')$ gives us Cayley--Dickson coordinates
\cite[\S4.1]{Baez}. In these coordinates the family of automorphisms
\[
 x+y\ell'\longmapsto h x h^{-1}+(y h^{-1})\ell',
 \quad h=\exp(s\alpha),
\]
has derivative at zero given by $2X$ on the imaginary quaternions
and by $-C_\alpha$ on their orthogonal complement in $V$.
As $C_\alpha$ agrees with $X$ on $E$ and vanishes on $\alpha$,
the derivative is precisely $3X-C_\alpha$. This is three times
the projection of $X$ onto $\ker L$. Since these projections
span $\ker L$, we have $\ker L\subset\mathfrak g_2$.
Both spaces have dimension $14$ \cite[\S4.1]{Baez}. Thus
\[
 \Pi=\Id-\frac13 L^*L,\quad \Phi=3\Pi-2\Id,\quad \|\Phi\|=2.
\]

Put $\beta=c\times d$, so that $\tau=-\alpha\cdot\beta$, and
use subscripts $E,F$ for the orthogonal projections onto the two
supports. Since $\Pi X$ is a derivation,
$L[\Pi X,Y]=(\Pi X)\beta$. Thus
$[\Pi X,Y]=-[C_\alpha,Y]/3$ and
$(\Id-\Pi)[\Pi X,Y]=C_{(\Pi X)\beta}/3$. It follows that
\begin{align*}
 9|[\Pi X,\Pi Y]|^2
 &=2-|\alpha_F|^2-2\tau^2-3|(\Pi X)\beta|^2,\\
 9|(\Pi X)\beta|^2&=1+3|\beta_E|^2-\tau^2 .
\end{align*}
For the first identity we expand
$[C_\alpha,Y]=(C_\alpha c)\wedge d+c\wedge(C_\alpha d)$.
For the second we use the fact that $C_\alpha$ agrees with $X$
on $E$ and preserves $E^\perp$. We can thus compute the squared
length of $3X\beta-C_\alpha\beta$ on the two summands separately.

To finish the calculation we need $|\alpha_F|^2+|\beta_E|^2=1-\tau^2$.
Let $s=\alpha\cdot c$. Project $a\times b,b\times c,c\times a$
onto $\{a,b,c\}^\perp$ and adjoin $\alpha\times c$.
We get four mutually orthogonal vectors of squared length $1-s^2$,
as one sees from
$\ip{x\times u}{x\times v}=|x|^2\ip{u}{v}-\ip{x}{u}\ip{x}{v}$
and alternation of $\ip{x\times u}{v}$.
When $s^2<1$ we thus have an orthogonal basis for
$\{a,b,c\}^\perp$. Taking inner products with $d$ and summing
their squares we get
\[
 (\alpha\cdot d)^2+|\beta_E|^2+\tau^2=1-s^2
\]
and the same identity holds for $s^2=1$ since all four vectors
then vanish. Substitution gives the second line of the lemma.
\end{proof}

\subsection{A rank-one change of the group metric}
Let us now see how much freedom we have in changing the four-form
as an operator on bivectors. In both dimensions we take
\[
 T=\Phi+\eta L\otimes L,\quad C=\Phi,\quad \eta=1/4096,
\]
where $L\in\g$ has $|L|^2\le4$. Here $L\otimes L$ sends $P$ to
$\ip LP L$. Since $-3\Id\le\Phi\le\Id$ we have $\|T\|\le3$.
Lemma~\ref{lem:cubic} gives, for any self-adjoint $H$,
\begin{equation}\label{eq:perturb}
 |\Gamma(\Phi+H)-\Gamma(\Phi)|
       \le 8\big((\|\Phi\|+\|H\|)^3-\|\Phi\|^3\big).
\end{equation}
For $H=\eta L\otimes L$ the right-hand side is at most
$8((3+4\eta)^3-27)<1$. When $\Phi(X,Y)=0$, the unperturbed
cubic is either four or two by Lemma~\ref{lem:bracket}.
Thus \eqref{test} holds for all the perturbations under
consideration.

To check the motion condition, observe that $\Phi P$ vanishes
on the support of any simple rotation $P$ by alternation. Hence
\[
          [TP,P]=\eta\ip LP [L,P].
\]
We need only choose $L$ so that its projection onto $A_*$
is nonzero and it moves the plane of $A_*$. Note that although
our change of the operator on bivectors has rank one, $L$ itself
may be invertible on $V$.

We shall use the following symmetries to obtain the examples
in lower dimensions.
For $n=7$ let $\Sp(1)$ act on the right by $R_h(x,y)=(x,yh)$.
The identity $R_h I_{(u,v)}R_h^{-1}=I_{(u,vh)}$ shows that $R_h$
preserves \eqref{eq:cayley}. For $n=6$ take the left action
$R_h(x+y\ell)=x+(hy)\ell$. The multiplication rule above shows
that $R_h$ is an octonion automorphism, so it preserves \eqref{eq:phi}.
In either case the fixed space of each $h\ne1$ is $W$.
Both four-forms are also invariant under simultaneous conjugation
of the two components by a unit quaternion, as we see
from the formulas for $I_\xi$ and octonion multiplication.

\subsection{The seven-sphere and its Hopf maps}
On the seven-sphere we can arrange that the change in the base
metric affects only the lengths in the Hopf circle direction.
To this end let
\[
     L(x,y)=(ix,iy),\quad a_1=(1,0),\quad a_2=((i+k)/\sqrt2,0).
\]
Then $|L|^2=4$ and $\ip L{A_*}=1/\sqrt2$. Omitting the zero
second coordinates we get
\[
 [TA_*,A_*]=\frac{\eta}{\sqrt2}(La_1\wedge a_2+a_1\wedge La_2)
            =\frac{\eta}{2}(i\wedge k-1\wedge j)\ne0 .
\]
Conjugating both components by $j$ gives an involution $D_0$
which fixes $a_1$, changes the sign of $a_2$ and conjugates $L$
to $-L$. We thus obtain the desired metrics from
Proposition~\ref{criterion} and \eqref{eq:pullback}.
Since $\Phi(P,P)=0$ for simple $P$, we see from \eqref{base}
that the common base metric is the Berger metric
\begin{equation}\label{eq:berger}
     \widehat b_r^{-1}(v,v)=3|v|^2+\eta r\ip v{Lp}^2,
                 \qquad v\in T_p^*S^7 .
\end{equation}
In particular $\widehat b_r$ agrees with $b_0$ on the round
orthogonal complement of $Lp$, while
$\widehat b_r(Lp,Lp)=(3+\eta r)^{-1}$. The important point
here is that the circle $\theta\mapsto e^{i\theta}p$ lies in
the quaternionic Hopf fiber through $p$.

To see what this implies, recall that the quaternionic Hopf
map for simultaneous left multiplication is given by
\[
  h\colon S^7\longrightarrow S^4\subset\R\oplus\HH,\quad
            h(x,y)=(|x|^2-|y|^2,2\bar x y).
\]
The fibers are the orbits of the unit quaternions.
Differentiating in the direction $(u,w)\perp (x,y)$ we get
\[
           |\dd h_{(x,y)}(u,w)|^2
          =4\big(|u|^2+|w|^2-|u\bar x+w\bar y|^2\big).
\]
Indeed, $\dd h(u,w)$ has components
$2\Rea(u\bar x-w\bar y)$ and $2(\bar u y+\bar x w)$, and
$\Rea(u\bar x+w\bar y)=0$. If we write $p=(x,y)$, the three
imaginary components of $u\bar x+w\bar y$ are the inner products
of the tangent vector with $ip,jp,kp$, an orthonormal basis of the
vertical space for the round metric. Thus $h$ doubles the lengths
of round horizontal vectors and $\dd h_p(Lp)=0$. The extra term
in the inverse metric therefore drops out when we pull back a
covector $\xi$ from the unit four-sphere. We get
\[
        \widehat b_r^{-1}(h^*\xi,h^*\xi)=3|h^*\xi|^2=12|\xi|^2 .
\]
It follows that both $h\circ\pi_i$ are Riemannian submersions
onto $(S^4,b_{\mathrm{round}}/12)$, with fibers $S^3\times S^7$.

We can also divide out by the circle generated by $L$ first.
This gives a Riemannian submersion onto $(\CP^3,b_{\mathrm{FS}}/3)$,
where $b_{\mathrm{FS}}$ is the Fubini--Study metric of holomorphic
sectional curvature four. For either projection we thus obtain
a sequence of Riemannian submersions
\[
 (S^7\times S^7,\widehat g_{r,\varepsilon})\ \longrightarrow\
 (S^7,\widehat b_r)\ \longrightarrow\
 (\CP^3,b_{\mathrm{FS}}/3)\ \longrightarrow\ (S^4,b_{\mathrm{round}}/12)
\]
Indeed, the last two maps compose to give $h$. Since pullback by
the first of these two maps preserves lengths of covectors, so
does pullback by the last one. The two maps from the product
to $\CP^3$ have fibers $S^1\times S^7$.

\subsection{The six-sphere}
On the six-sphere we take $a_1=i$, $a_2=j$ and $L=i\wedge(j+k)$
in $W=\operatorname{Im}\HH$.
Then $|L|^2=2$, $\ip L{A_*}=1$ and
$[TA_*,A_*]=\eta\, k\wedge j$. Simultaneous conjugation by $i$
gives the involution $D_0$. Thus \eqref{eq:pullback} again gives
the required metrics, now with common base
\begin{equation}\label{eq:simple}
 \widehat b_r^{-1}(v,v)
       =3|v|^2+\eta r\ip v{(i\wedge(j+k))p}^2,
                    \qquad v\in T_p^*S^6 .
\end{equation}
Up to a change of scale this is the Cheeger deformation by the
circle rotating a single two-plane. The fixed point set of this
circle on the base is a four-sphere.

\subsection{The fixed products}
In both constructions the choice of $L$ was such that the maps
$R_h$ commute with $L$ and fix $a_1,a_2$. Consequently
$R_h\times R_h$ preserves $\widetilde g_{r,\varepsilon}$.
After the pullback \eqref{eq:pullback} the action takes the form
\[
 (p_1,p_2)\longmapsto(R_hp_1,D_0R_hD_0p_2).
\]
Since $D_0$ preserves $W$, the fixed point set is $S(W)\times S(W)$
and the action is free elsewhere. The two projections are equivariant
for $R_h$ and $D_0R_hD_0$, respectively. At a fixed point the
horizontal lift of a fixed vector must itself be fixed, by
uniqueness. It follows that both projections restrict to Riemannian
submersions from the totally geodesic fixed point set onto
$(S(W),\widehat b_r|_{S(W)})$.

We can in fact obtain the inverse of the induced metric simply
by restricting our formula to $W$. To see this, note that the
differential of $R_{-1}$ is the identity on the tangent space to
the fixed point set and minus the identity on its normal complement.
The splitting is thus orthogonal for both the metric and its inverse.

The restriction of $\Phi$ to $W$ vanishes for $n=6$, while for
$n=7$ it takes the value $-1$ on $(i,j,1,k)$. In dimensions two and
three the condition
\eqref{test} is therefore vacuous. In dimension two there are no
orthogonal supports, and in dimension three the four-form is a
signed volume form whose absolute value on such pairs is one.
As the commutators computed above are unchanged, we get the same
two-sided curvature estimate for the induced metrics from
Proposition~\ref{criterion}.

Finally on $S(W)=S^3$ the circle acts by left multiplication
by $e^{i\theta}$. The differential of the Hopf map
$x\mapsto\bar x i x$ vanishes on $ix$ and doubles round lengths
on the orthogonal complement of $ix$ in $T_x S^3$.
Thus either restricted projection followed by this Hopf map gives
a Riemannian submersion onto $(S^2,b_{\mathrm{round}}/12)$ with fibers
$S^1\times S^3$. This proves Theorem~\ref{th:all} for $n=2,3,6,7$
and the geometric assertions of Theorem~\ref{th:hopf}.

\section{The four-sphere product}\label{four}

It remains to treat $n=4,5$, the two cases which contradict
Liu and Xu's restricted conjecture. On $\R^5=\R e_0\oplus W$
we extend the volume form $C$ of $W$ by zero on $e_0$. If we
take twice the projection onto the self-dual ideal, we get
$K_T(A,B)>0$ for orthogonal supports with $C(A,B)=0$ unless
one of the supports contains $e_0$. For these pairs we couple $e_0\wedge W$ to the anti-self-dual ideal.

\subsection{Choice of the operator}
Let $e_1,\ldots,e_4$ be an oriented orthonormal basis of $W$.
Write $e_{ij}=e_i\wedge e_j$ and define $L\colon W\to\Lambda^2_- W$
by
\[
 L(v)=2v_1(e_{12}-e_{34})+v_4(e_{13}-e_{42})-v_3(e_{14}-e_{23}).
\]
Put $m(v)=e_0\wedge v$ and identify $m(W)$ with $W$. On
$m(W)\oplus\Lambda^2 W$ take
\begin{equation}\label{fourT}
 T_\delta=\begin{pmatrix}
 -\delta^2 L^*L&\delta L^*\\ \delta L&\Id+*
 \end{pmatrix},
 \quad a_1=\frac{e_0+e_2}{\sqrt2},\quad a_2=e_1 ,
\end{equation}
where $*$ is the Hodge star on $W$. The upper left block will
cancel a term in the quadratic expansion of the cubic.

The circle rotating the $e_3,e_4$ plane acts on the last two
bivectors in the formula for $L$ just as it does on $e_3,e_4$.
The involution $D_0=\diag(1,-1,1,1,-1)$ acts on the three
bivectors with signs $-,-,+$, respectively. Thus the circle
and the involution both preserve $T_\delta$ and $C$. The circle
fixes $a_1,a_2$, while $D_0$ fixes $a_1$ and changes the sign
of $a_2$. For $A_*=a_1\wedge a_2$ we have
$[T_0A_*,A_*]=-e_{02}/2$. Since $\|T_0\|=2$, the norm and
motion conditions of Proposition~\ref{criterion} hold for all
small $|\delta|$.

\subsection{Orthogonal supports}
Suppose $A,B$ are unit simple rotations with orthogonal supports
and $C(A,B)=0$. This last condition says that the unit normal
$n$ to the sum of the supports lies in $W$. Thus their sum contains
$e_0$. Interchanging the supports if necessary, we may assume
that the projection of $e_0$ onto the first has length at least
$1/\sqrt2$. Write a multiple of this projection as $e_0-w$ and
choose a unit vector $x$ in the first support perpendicular to it.
Then $x\in W$, $w\in W\cap\{x,n\}^\perp$ and $|w|\le1$.

Orient the three-space $W\cap x^\perp$ by putting $x$ first,
and let $\times$ denote its cross product. For $v\in W$ put
\[
 X_v=x\wedge v,\quad Y_v=*X_v,\quad J_v=X_v+Y_v,\quad z=w\times n.
\]
Since the cubic is quadratic in each rotation, we can use the
unnormalized representatives
\[
 A=m(x)+X_w,\quad B=Y_n-m(z).
\]
Indeed, $A=(e_0-w)\wedge x$, while $B$ vanishes on $x,n,e_0-w$
since $Y_n w=n\times w=-z$. Both rotations have squared norm
$1+|w|^2$.

For $U\in\Lambda^2 W$ one has
$[U,m(v)]=m(Uv)$ and $[m(u),m(v)]=u\wedge v$.
Since $Y_v u=v\times u$ for $u,v\perp x$, we have
\[
 [X_w,J_n]=[J_w,Y_n]=J_z,\quad [J_w,J_n]=2J_z .
\]
In the notation of \eqref{cubic}, equivariance of the self-dual
projection gives
\[
 T_0 D=T_0 E=[T_0 A,T_0 B]=[J_w,J_n]=2J_z,\quad T_0 F_i=0 .
\]
Hence $K_{T_0}(A,B)=\ip{T_0 E}E=4|z|^2=4|w|^2$.
Thus we need only study $K_{T_\delta}$ near $w=0$, i.e., where
the first support contains the distinguished axis.

\subsection{The quadratic terms}
To compute the quadratic terms, put
\[
 \xi=L^*X_n,\quad y=L(x)n,\quad u=L(n)x .
\]
The relation we shall need is $u=\xi+y$. To see this, note that
the three-form $\sum_{i=1}^4 e_i\wedge L(e_i)$ vanishes, since
the three nonzero terms add up to $(-2+1+1)e_1\wedge e_3\wedge e_4$.
Evaluating on $(n,x,v)$ gives
\[
 \ip{L(n)x}v-\ip{L(x)n}v=\ip{L(v)x}n=\ip{\xi}v .
\]
We will also use $\ip U V=2\ip{Ux}{Vx}$ for anti-self-dual
$U,V$, which follows from $U=X_{Ux}-Y_{Ux}$.

Write $T=T_\delta$, $R=-L^*L$ and $Z=[TA,TB]$.
By anti-self-duality $L^*Y_n=-\xi$, so
\begin{align*}
 TA&=J_w+\delta L(x)+\delta m(L^*X_w+\delta Rx),\\
 TB&=J_n-\delta m(\xi)-\delta L(z)-\delta^2m(Rz).
\end{align*}
Let the subscripts indicate the homogeneous degree in $(w,\delta)$.
Of the five brackets $D,E,F_1,F_2,Z$ only $D$ has a constant
term, namely $-m(n)$. The linear parts of both $F_i$ belong to
$m(W)$. Using the fact that the two ideals of $\mathfrak{so}(W)$
commute we get
\begin{align*}
 D_1&=J_z-\delta X_\xi,\quad E_1=J_z+\delta[L(x),Y_n],\quad
 Z_1=2J_z=T_0 E_1,\\
 Z_2&=-\delta m\big((J_w+\delta L(x))\xi+J_n(L^*X_w+\delta Rx)\big).
\end{align*}
We now substitute in \eqref{cubic}. Since $T_0$ vanishes on $m(W)$
and the terms pairing $T_0E_1-Z_1$ with $D_1+E_1$ cancel,
the constant and linear terms vanish and the quadratic term is
\[
 K_2=\delta^2\ip{Rn}n+\ip{T_0D_1}{D_1}
       -\delta\ip{L(n)}{2D_1+E_1}+\ip{m(n)}{Z_2}.
\]
Let $\xi^\perp=\xi-\ip{\xi}x x$. Projecting onto the self-dual
ideal we get $\ip{T_0D_1}{D_1}=|2z-\delta\xi^\perp|^2$.
For the next term note that $[L(x),Y_n]$ is anti-self-dual.
As $L(x)$ commutes with $J_n$, we have
\[
 [L(x),Y_n]x=-Y_nL(x)x=-y-\ip{\xi}x x .
\]
Thus $-\delta\ip{L(n)}{2D_1+E_1}=2\delta^2\ip u{\xi+y}
=2\delta^2|u|^2$. This cancels the contribution $\delta^2\ip{Rn}n$
from the upper left block.
Finally $J_wn=z$, $J_nn=-x$ and
$\ip x{L^*X_w}=-\ip y z$ by anti-self-duality and
$*X_w=n\wedge z$. This gives
\[
 \ip{m(n)}{Z_2}=\delta\ip u z+\delta^2(\ip{\xi}y+2|y|^2).
\]
We can now complete the square. Using $\xi=u-y$ and $u\perp x$ we get
\begin{align*}
 K_2&=|2z-\delta\xi^\perp|^2+\delta\ip u z
                      +\delta^2(\ip u y+|y|^2)\\
    &=\left|2z-\delta\xi^\perp+\frac{\delta}{4}u\right|^2
       +\frac{\delta^2}{16}\big(3|u|^2+4|u+y|^2+12|y|^2\big).
\end{align*}
If $u=y=0$, anti-self-duality would imply $L(n)=L(x)=0$.
This is impossible since $\ker L=\R e_2$ and $x,n$ are
orthonormal. Thus $K_2$ is positive definite in $(w,\delta)$,
uniformly in the frame. By Taylor's theorem the full cubic is
therefore bounded below near the origin by a positive multiple
of $|w|^2+\delta^2$. On the remaining compact set we need only
recall that $K_{T_0}=4|w|^2$. This proves \eqref{test} for all
sufficiently small nonzero $\delta$.

Fix such a $\delta$ in \eqref{fourT} and apply
Proposition~\ref{criterion}. After pullback by $\Id\times D_0$
the circle rotates the two $e_3,e_4$ planes in opposite directions.
Its fixed set
\[
 \big(S^4\cap\operatorname{span}\{e_0,e_1,e_2\}\big)^2
      = S^2\times S^2
\]
is totally geodesic. As both projections are equivariant,
uniqueness of horizontal lifts again shows that the lift of a
fixed tangent vector at a fixed point is fixed. Thus both
projections restrict to Riemannian submersions on this product,
proving Theorem~\ref{th:all} for $n=4$.

\section{The five-sphere product}\label{five}

Identify $\R^6$ with $\C^3$ and let $J$ denote multiplication by $i$.
Once again we start with a projection, this time onto $\su$.
Among the orthogonal pairs annihilated by the four-form the cubic
vanishes precisely when one of the supports is a complex line.
We shall see that on this set a rank-one variation of the operator
gives a positive first variation of the cubic unless the line lies
in a fixed complex two-plane and the other support is Lagrangian
in its complex span. We are then left with an inequality involving
a line in $\C^2$ and a traceless Hermitian matrix on its orthogonal
complement in $\C^3$.

\subsection{Choice of the operator}
Write $\pi$ and $P_0$ for the orthogonal projections onto
$\mathfrak u(3)$ and $\su$, respectively. Thus
\[
 \pi A=\frac12(A-JAJ),\quad P_0A=\pi A-\frac13\ip J A J .
\]
With $e_1,e_2,e_3$ the complex coordinate vectors, take
\begin{align*}
 W&=\C e_1+\C e_2,\quad v=e_1\wedge e_2-Je_1\wedge Je_2,
       \quad w=J+v,\quad S=w\otimes w,\\
 C&=*w=\frac12 J\wedge J+J\wedge v,\quad
 a_1=e^{i\pi/4}e_1,\quad a_2=Ja_1.
\end{align*}
We use the complex orientation for the Hodge star.
Note that $v$ is the real part of $dz_1\wedge dz_2$.

We shall need a self-adjoint operator $\mathcal R_h$ on
$\mathfrak u(3)$ which vanishes on the center. We extend it by
zero on the orthogonal complement, the space of complex antilinear
skew maps. Under the identification $M\mapsto iM$ of the Hermitian
matrices with $\mathfrak u(3)$ the inner product is $\tr(MN)$.
For $M$ with diagonal $(d,e,f)$ and entries $(X,Y,Z)$ in
positions $(12,13,23)$ we define
\begin{equation}\label{R}
 \ip{\mathcal R_h(iM)}{iM}=
  2h|Y|^2+4(d-f)\Rea(X+Z)-2(e-f)^2-4\Rea(X\bar Y).
\end{equation}
Thus $-i\mathcal R_h(iM)$ has diagonal $(p,q,-p-q)$ and upper entries
\[
 (d-f-Y,\ hY-X,\ d-f),\quad p=2\Rea(X+Z),\quad q=2(f-e).
\]
At the end of the proof we shall see why we need a large
coefficient $h$ in the $13$-entry.

Fix $h$ sufficiently large and put
\begin{equation}\label{fiveT}
 T_\delta=P_0+\delta^2\mathcal R_h+\delta^5 S,\quad \delta>0.
\end{equation}
We choose the power five so that the contribution from $S$ comes
between the quadratic and cubic terms in $\delta^2$.
We shall choose $\delta$ small only after fixing $h$.

The involution $D_0 z=i\bar z$ acts by $iM\mapsto-i\bar M$ on
$\mathfrak u(3)$. It sends $J,v$ to $-J,-v$ and reverses the
orientation of $\R^6$. Hence it preserves $T_\delta,C$, fixes
$a_1$ and negates $a_2$. Also $\|T_\delta\|\le3$ for small $\delta$.
Since $A_*=a_1\wedge a_2=i e_1 e_1^*$, the $12$-entry of
$-i\mathcal R_h(A_*)$ is one. In particular
\[
 [T_\delta A_*,A_*]=\delta^2[\mathcal R_h A_*,A_*]+O(\delta^5)
\]
is nonzero for small $\delta>0$.

\subsection{The unitary parts}
To verify \eqref{test}, let $A,B$ be unit simple rotations
with orthogonal supports and $C(A,B)=0$. Write
\[
 A_0=\pi A,\quad B_0=\pi B,\quad B_1=B-B_0,\quad
 \rho=|[A_0,B_0]| .
\]
For $U\in\mathfrak u(3)$ we have $\pi[A,U]=[\pi A,U]$.
Thus when evaluating \eqref{cubic} for
$P_0+\delta^2\mathcal R_h$, we may project all the brackets onto
$\mathfrak u(3)$. The brackets are then traceless, and the
center commutes with both projected rotations. We are thus
left with $K_{\Id+\delta^2\mathcal R_h}(A_0,B_0)$.
Let $\mathcal L$ denote the derivative of $K_{P_0+sS}(A,B)$ at
$s=0$. By \eqref{expand},
\begin{equation}\label{poly}
 \begin{aligned}
 K_{T_\delta}(A,B)
 &=(1+O(\delta^2))\rho^2+O(\delta^4\rho)+\delta^5\mathcal L\\
 &\quad +\delta^6 K_{\mathcal R_h}(A_0,B_0)+O(\delta^7).
 \end{aligned}
\end{equation}
In fact, any term involving both $\mathcal R_h$ and $S$ has
order at least seven. For fixed $h$ the estimates are uniform
on the compact set of pairs.

Let us see when $\rho=0$. A unit simple rotation whose support
is not a complex line can be written as
\[
 (\sqrt\alpha\,u+\sqrt\beta\,y)\wedge
 (\sqrt\alpha\,Ju-\sqrt\beta\,Jy),\quad
 \alpha,\beta>0,\quad \alpha+\beta=1
\]
where $u,y$ are complex orthonormal vectors. To see this, take
an oriented orthonormal frame $p,q$ for the support and normalize
$p-Jq$ and $p+Jq$. The unitary part of the rotation has three
distinct eigenvalues $i\alpha,-i\beta,0$. Note that the support
projects onto each of the two nonzero eigenspaces as a real plane.

Suppose now that neither support is a complex line. Since the
unitary parts commute, they have a common eigenbasis. The two
pairs of eigenlines for the nonzero eigenvalues must have at least
one line in common. If they share just one, orthogonality of the
supports implies that their projections onto this line are
orthogonal. But both projections are onto. If they share both
lines, the sum of the supports is a complex two-plane, as it
would also be if both supports were complex lines. In either
case the normal plane is complex, contradicting $C(A,B)=0$
since $w(u,Ju)=1$ for every unit $u$.

Thus exactly one support is a complex line. Conversely, if one
support is complex, the other support and its complex span are
orthogonal to it, so that $\rho=0$.

Interchanging the rotations and changing signs if necessary, we
may assume that $A=J_\ell$ at such a pair, where $\ell=\ker B_0$
and $J_\ell$ agrees with $J$ on $\ell$ and vanishes on $\ell^\perp$.
Near this pair the second support remains noncomplex, so we can
still determine $\ell$ from $B$. We claim that
\begin{equation}\label{dist}
 |A-J_\ell|=O(\rho).
\end{equation}
To prove this, write the first support as the graph of a real
linear map $Z\colon\ell\to\ell^\perp\cap\ker B$. The target
is a real two-plane containing no complex line, for otherwise
its orthogonal complement in $\ell^\perp$, the second support,
would also be complex. Wedging the graph vectors over an
orthonormal frame $p,Jp$ of
$\ell$ shows that the $\ell\to\ell^\perp$ block of $A$ is
$ZJ_\ell/\sqrt{\det(\Id+Z^*Z)}$. Passing to $A_0$ amounts to
taking the complex-linear part of this block. The map taking
$Z$ to the complex-linear part of $ZJ_\ell$ is injective, as
the image of a nonzero antilinear map on a complex line is itself
a complex line. To get the corresponding block of $[A_0,B_0]$
we multiply on the left by $-B_0$, which is invertible on
$\ell^\perp$. By continuity both linear maps remain bounded
below near our pair. Hence $|Z|=O(\rho)$, proving \eqref{dist}.

\subsection{The rank-one term}
We now compute the effect of the rank-one perturbation.
In the neighborhood just considered put
\[
 \eta=\ip J B,\quad \sigma=\ip v{B_1},\quad
 \tau=\ip v{JB_1}.
\]
Since $B$ is supported in $\ell^\perp$, the formula for $C$ gives
\[
 \eta+\sigma=C(J_\ell,B)=O(\rho),\quad SJ_\ell=w,\quad
 SB=(\eta+\sigma)w .
\]
On $\ell^\perp$ the antilinear skew map $B_1$ satisfies
$[B_0,B_1]=\eta JB_1$. To see this, choose a unitary basis of
this complex two-plane. Conjugating $z\mapsto M\bar z$ by a
unitary matrix $U$ replaces the skew-symmetric matrix $M$ by
$UMU^t=(\det U)M$. Now differentiate at the identity and use
$\tr_{\C} B_0=i\eta$.

By \eqref{dist} we may compute $\mathcal L$ at $(J_\ell,B)$
up to an error $O(\rho)$. At this pair the only possibly
nonzero brackets in \eqref{cubic} for $P_0$ are
\[
 E=[P_0J_\ell,B]=-\frac23 JB_1,\quad
 F_2=[B,P_0 B]=-\frac{\eta}{3}JB_1 .
\]
Both are killed by $P_0$. Using $SB=O(\rho)$ and
$[P_0B,JB_1]=-\eta B_1/3$, we get
\begin{align*}
 \mathcal L&=\ip{SE}E-\ip{[w,P_0B]}E+O(\rho)\\
 &=\frac49\tau^2-\frac29\eta\sigma+O(\rho)
  =\frac49\tau^2+\frac29\sigma^2+O(\rho).
\end{align*}

Suppose now that $\rho=\sigma=\tau=0$. We then also have $\eta=0$.
The two nonzero orthogonal bivectors $B_1,JB_1$ span the space
of antilinear skew maps on $\ell^\perp$. It follows that $v$
vanishes on this subspace. Since it is the real part of a complex
bilinear form and the subspace is complex, $dz_1\wedge dz_2$
must vanish there as well. This says that the projection of
$\ell^\perp$ onto $W$ has rank less than two, or equivalently
that $\ell\subset W$.

We can now state the inequality needed to finish the argument.
\begin{lemma}\label{lem:flag}
For all sufficiently large $h$, if $X$ is a unit vector in $W$
and $0\ne V\in\su$ satisfies $VX=0$, then
\[
 K_{\mathcal R_h}(iXX^*,V)>0 .
\]
\end{lemma}
To see why this suffices, fix such an $h$ and suppose that
\eqref{test} fails along a sequence $\delta\downarrow0$.
Passing to a subsequence we may assume that the pairs converge.
By \eqref{poly} we have $\rho\to0$. Near the limit we use the
estimate for $\mathcal L$ and bound the errors $O(\delta^4\rho)$
by $\rho^2/4+O(\delta^8)$. This gives
\[
 K_{T_\delta}(A,B)\ge
 \frac12\rho^2+\frac29\delta^5(\sigma^2+\tau^2)
 +\delta^6 K_{\mathcal R_h}(A_0,B_0)-O(\delta^7).
\]
It follows that $\sigma,\tau\to0$. Thus at the limit
$A_0=iXX^*$ for a unit vector $X$ spanning $\ell\subset W$.
Moreover $B_0$ is traceless, vanishes on $X$ and has eigenvalues
$i/2,-i/2,0$ since $\eta=0$. The lemma now tells us that the
coefficient of $\delta^6$ is positive at the limit, a contradiction.

\subsection{The flag inequality}
\begin{proof}[Proof of Lemma~\ref{lem:flag}]
It will be convenient to use Hermitian matrices and write
$[L,M]=i(LM-ML)$. After multiplying $X$ by a complex number
of absolute value one, we can use the unitary frame
\[
 X=(c,\zeta,0)^t,\quad Y=(-\bar\zeta,c,0)^t,\quad Z=e_3,
 \quad c\ge0,\quad \zeta=\alpha+i\beta,\quad s=|\zeta| .
\]
Thus $c^2+s^2=1$. Put $A=XX^*$. We are free to add multiples
of $A$ and $\Id$ to $-iV$ without changing the cubic. In fact,
\eqref{cubic} is unchanged if we add a multiple of the first
argument to the second, and $\mathcal R_h$ vanishes on the
center. Subtracting the $YY^*$-coefficient times $\Id-A$
we obtain a representative of the form
\[
 B=uZZ^*+\omega YZ^*+\bar\omega ZY^*,\quad
 \omega=v+iw .
\]
This is nonzero, since $-iV$ on $X^\perp$ is nonzero and
traceless. By homogeneity we may assume $u^2+|\omega|^2=1$.

Consider $Q_h=K_{\mathcal R_h}(iA,iB)/2$ as a polynomial in $h$.
It will suffice to compute the three coefficients of $Q_h-Q_0$.
We shall see that as the parameter tends to infinity the minimizers
can accumulate only on two sets, on each of which $Q_0$ is easy
to compute.

\smallskip
\noindent\emph{The $13$-entry.}
We use the pairing $(L,M)=\tr(LM)/2$ to account for the factor
$1/2$ in $Q_h$. Write $-i\mathcal R_h(iM)=R M+h\Pi M$, where
$\Pi$ keeps only the $13$-entry and its adjoint. Since $\Pi A=0$,
the images of $A,B$ are $L,M+hN$, where
\[
 L=RA,\quad M=RB,\quad N=\Pi B .
\]
Set $\lambda=-\bar\zeta$, $\xi=(c,\zeta)^t$ and
$\eta=(\lambda,c)^t$. From \eqref{R},
\[
 L=\begin{pmatrix}2c\alpha&c^2&c\lambda\\
 c^2&-2s^2&c^2\\c\bar\lambda&c^2&2s^2-2c\alpha\end{pmatrix},
 \quad M=\begin{pmatrix}2cv&-u-\lambda\omega&0\\
 -u-\bar\lambda\bar\omega&2u&-u\\0&-u&-2cv-2u\end{pmatrix}.
\]
The upper left block of $L$ minus $L_{33}\Id$ is
\[
 H=\begin{pmatrix}4c\alpha-2s^2&c^2\\
 c^2&2c\alpha-4s^2\end{pmatrix}.
\]
Put $k=H\eta$ and $n=(\lambda\omega,0)^t$. The upper right
blocks of $L,B,N$ are the column vectors $c\eta,\omega\eta,n$,
respectively.

Write
\[
 D=[A,M],\quad E=[L,B],\quad F=[A,L],\quad
 G=[B,M],\quad W_0=[L,M] .
\]
A prime on $D,G,W_0$ indicates that we have replaced $M$ by $N$.
Multiplying in blocks we find that the upper right blocks of
$D,E,D',W_0',F$ are $id,ie,ip,iHn,0$, where
\[
 d=\lambda u\xi,\quad e=\omega k+cu\eta,\quad
 p=c\lambda\omega\xi .
\]
In particular $D'$ has zero diagonal blocks.

We shall use two cancellations. First, $RD'$ is precisely the
block diagonal part of $W_0'$. Indeed, both have diagonal
$2cs^2w(1,0,-1)$ and $12$-entry $-ic^2\lambda\omega$.
Second, the upper left block of $[N,M]+RG'$ is
$\diag(2c\beta|\omega|^2,0)$. To see this note that
$G'_{12}=-ic\lambda|\omega|^2$ and
$G'_{13}=-iu\lambda\omega$, so the two $12$-entries cancel.
As $F_{11}=2\beta c^3$ and $F_{33}=0$, we obtain
\[
 (F,[N,M]+RG')=2c^4\beta^2|\omega|^2.
\]

\smallskip
\noindent\emph{The coefficients.}
Write $Q_h-Q_0=hQ^{(1)}+h^2Q^{(2)}+h^3Q^{(3)}$.
In \eqref{cubic} we replace $D,G,W_0$ by $D+hD',G+hG',W_0+hW_0'$.
For the linear term it is convenient to use the Jacobi identity
in the form
\[
 (D',W_0)=(F,[N,M])+(D,W_0').
\]
The terms involving $RD'$ and $W_0'$ then combine to give
$(RD'-W_0',2D+E)$. Using the two cancellations above we get
\begin{align*}
 Q^{(3)}&=|p_1|^2,\\
 Q^{(2)}&=\Rea\big(\bar p_1(2d_1+e_1)-p^*Hn\big),\\
 Q^{(1)}&=|d_1|^2+\Rea(\bar d_1e_1)+|e_1|^2
     -\Rea\big((2d+e)^*Hn\big)-2c^4\beta^2|\omega|^2 .
\end{align*}
Here subscripts denote components of vectors. For example, the
coefficient of $|\omega|^2$ in $Q^{(2)}$ is
\[
 c^2\Rea(\bar\lambda k_1)-cs^2\Rea((\xi^*H)_1)=-c^3\alpha.
\]
To simplify $Q^{(1)}$ we use $k_1=\lambda H_{11}+c^3$ and
$k_2=c^2\lambda+cH_{22}$ to obtain
\begin{align*}
 3c\bar\lambda k_1-2s^2(\xi^*H)_1-c\lambda\bar k_1
   &=-2c^2\big(\alpha+i(2c^2-s^2)\beta\big),\\
 |k_1|^2-\Rea\big(\lambda(k^*H)_1\big)
   &=c^2\Rea(c\bar k_1-\lambda\bar k_2).
\end{align*}
It follows that
\begin{align*}
 Q^{(3)}&=c^4s^2|\omega|^2,\\
 Q^{(2)}&=3c^3s^2uv-c^3\alpha|\omega|^2,\\
 Q^{(1)}&=c^2\big(3s^2u^2+2u(-\alpha v+(2c^2-s^2)\beta w)\\
         &\hspace{52pt}+(c^4-3c^2s^2-2cs^2\alpha)|\omega|^2\big).
\end{align*}

\smallskip
\noindent\emph{The limiting flags.}
Let $h\to\infty$ and consider any sequence of normalized
arguments for which $Q_h$ is bounded above. In particular we
can take a sequence of minimizers, since $c=0$ gives $Q_h=Q_0$.
Passing to a subsequence we may assume that the arguments
converge and that $\tau=hcs$ has a limit in $[0,\infty]$. Put
\[
 x=\sqrt h\,csu,\quad y=\sqrt h\,c(v,w),\quad
 (\alpha,\beta)=s(\alpha_0,\beta_0),\quad
 \alpha_0^2+\beta_0^2=1 .
\]
When $s=0$ we may use any unit vector $(\alpha_0,\beta_0)$.
In these variables the three coefficients give
\begin{align*}
 Q_h-Q_0={}&3x^2+3\tau xy_1+\tau^2|y|^2
  +2x\big(-\alpha_0 y_1+(2c^2-s^2)\beta_0 y_2\big)\\
 &+(1-\tau\alpha_0+O(s^2))|y|^2 ,
\end{align*}
since $c^4-3c^2s^2-2cs^2\alpha=1-s^2(1+4c^2+2c\alpha)$.

If $\tau\to\infty$, put $Y'=\tau y$. Then
\[
 Q_h-Q_0=3(x+Y'_1/2)^2+(Y'_1)^2/4+(Y'_2)^2+
                   o(1)(x^2+|Y'|^2).
\]
Since $Q_0$ is bounded on the compact set given by our
normalization, $x,Y'$ must be bounded. In particular
$\liminf(Q_h-Q_0)\ge0$.

If $\tau$ stays bounded, then $x=\tau u/\sqrt h\to0$ and
$cs\to0$. When $c\to0$ we have $s\to1$ and hence
$|y|\le\tau/(\sqrt h\,s)\to0$. Otherwise $s\to0$ and the
coefficient of $|y|^2$ is
$\tau^2-\tau\alpha_0+1+o(1)\ge3/4+o(1)$, while the mixed term
is $o(1)|y|$. Thus $y$ is again bounded and
$\liminf(Q_h-Q_0)\ge0$.

In either case we get $csu=c\omega=0$ in the limit. Our
normalization leaves only the possibilities $c=0$ and
$s=\omega=0$. To evaluate the constant term in these two cases
we list the entries $(12,13,23)$ of $D,E,W_0$ divided by $i$.
All three diagonals vanish.
\[
 \begin{array}{c|ccc}
 &D/i&E/i&W_0/i\\ \hline
 c=0&(u+\lambda\omega,0,-u)&(0,-2\lambda\omega,0)
     &(-2(u+\lambda\omega),0,4u)\\
 s=\omega=0&(-u,0,0)&(0,0,u)&(2u,0,-4u)
 \end{array}
\]
In the first row $F=0$. In the second row $F,G$ are supported
in positions $12,23$, respectively, so that again $(RF,G)=0$.
For matrices with zero diagonal the pairing with $R$ couples
only the $12,13$ entries and does so with a minus sign. Thus
\[
 Q_0\big|_{c=0}=6u^2-6u(\alpha v+\beta w)+4|\omega|^2,
 \quad Q_0\big|_{s=\omega=0}=6u^2 .
\]
In the first case $|\alpha v+\beta w|\le|\omega|$, giving the
lower bound $6(|u|-|\omega|/2)^2+5|\omega|^2/2$.
In the second case $u^2=1$. The constant term is therefore
positive in either case. This rules out a sequence on which
$Q_h$ is nonpositive and $h\to\infty$, proving the lemma.
\end{proof}

We can now choose $h$ as in Lemma~\ref{lem:flag} and then
$\delta>0$ sufficiently small in \eqref{fiveT}. Having verified
\eqref{test} and \eqref{motion}, we apply Proposition~\ref{criterion}
and pull back by $\Id\times D_0$. This proves Theorem~\ref{th:all}
for $n=5$.

\section{The dimension of the fibers}\label{sec:fibers}

For either coordinate projection the fiber and the base have the
same dimension. If we compose with the quaternionic Hopf map as
in Theorem~\ref{th:hopf}, we get the smooth bundle
\[
 S^3\times S^7\ \longrightarrow\ S^7\times S^7\
                   \xrightarrow{\ h\circ\pi_i\ }\ S^4 .
\]
Here all three spaces are simply connected and the fiber has
dimension ten. Can the fiber have still larger dimension if we consider all
smooth bundles with this total space, connected fiber and
positive-dimensional closed base?
Note that the rational cohomology of the total space is an
exterior algebra on two generators of degree seven. Thus the
bundle above is an exception to the dimension inequality in
\cite[Corollary~4.14]{AK} as stated. We used that inequality in
the second version of this paper. We shall now give a direct
proof of the sharp bounds.

\begin{proposition}\label{prop:dimensions}
Consider smooth fiber bundles $F\to S^n\times S^n\to B$ with
connected fiber and positive-dimensional closed base. The first
row of the table gives the largest possible value of $\dim F$.
The second gives the corresponding value if we also require
$F$ to be simply connected.
\[
 \begin{array}{l@{\quad}rrrrrr}
 \toprule
 n &2&3&4&5&6&7\\
 \midrule
 F\ \text{connected}        &2&4&4&6&6&10\\
 F\ \text{simply connected} &2&3&4&5&6&10\\
 \bottomrule
 \end{array}
\]
\end{proposition}

\begin{proof}
Write $M=S^n\times S^n$ and let $\pi\colon M\to B$ be the bundle map.
From the homotopy sequence we have $\pi_1(B)=0$, so $m=\dim B\ge2$.
We may assume that the fiber has positive dimension.

Suppose first that $n$ is even. Then $\chi(F)\chi(B)=4$.
Let $e$ be the Euler class of the vertical bundle, oriented using
$M$ and $B$. Integration along the fiber gives
$\pi_!(e\smile\pi^*u)=\chi(F)u$. It follows that $\pi^*$ is
injective over $\mathbb Q$. In particular the orientation class
of $B$ pulls back to a nonzero class of intermediate degree.
Thus $m=n$.

For $n=5,7$ we claim that $m\ge4$. Suppose to the contrary
that $m=2$ or $3$. In either case $B$ is a rational homology
sphere. Thus the cohomological Serre spectral sequence over
$\mathbb Q$ has only two nonzero columns, in degrees $0,m$.
If $u$ is the orientation class, write $d_m x=u\,D x$ on the
fiber column. The product rule tells us that $D$ is a derivation
of degree $1-m$ on $H^*(F;\mathbb Q)$. As $H^m(M;\mathbb Q)=0$,
the orientation class must be hit. Thus there is a class $z$ of
degree $m-1$ with $Dz=1$.

If $m=3$, the derivation is even. Choosing the least $j>0$ for
which $z^j=0$ gives $0=D(z^j)=jz^{j-1}$, a contradiction.
If $m=2$, the class $uz$ in bidegree $(2,1)$ must also be hit,
since $H^3(M;\mathbb Q)=0$. We thus have $Dx=z$ for some class
$x$ of degree two. The square of an odd derivation is an even
derivation. As $D^2x=1$, we obtain the same contradiction by
considering the first power of $x$ which vanishes.

Let us now assume that $F$ is simply connected and $n$ is odd.
The homotopy sequence gives $\pi_2(B)=0$. This rules out $m=2$
when $n=3$. For $n=5$ a four-dimensional base would be a rational
homology sphere by the Hurewicz theorem and Poincar\'e duality.
Since $H^3(M;\mathbb Q)=H^4(M;\mathbb Q)=0$, the differential
\[
              d_4\colon H^3(F;\mathbb Q)\to H^4(B;\mathbb Q)
\]
would be an isomorphism. But then the middle Betti number of the
fiber would be one, whereas that of any closed oriented
six-manifold is even.

Whenever the entry is $n$ the coordinate projections give
equality. For the remaining entries we need only compose a
projection with one of the Hopf maps $S^3\to S^2$, $S^5\to\CP^2$
and $S^7\to S^4$.
\end{proof}

This proves the maximality assertion in Theorem~\ref{th:hopf}.
In particular, if we require the fiber to be simply connected,
our positively curved metrics realize the largest possible fiber
dimension for smooth bundles in all six cases. If we only require
the fiber to be connected, the one case left open is $n=5$.
Here we have a smooth bundle with fiber $S^1\times S^5$ over
$\CP^2$. Can we choose a metric of positive sectional curvature
on the total space for which the bundle map is a Riemannian
submersion?

\section{The one-height family}\label{sec:metric}

Let us now return to the metrics $g_{r,t}$ of Theorem~\ref{th:main}.
In dimensions six and seven we need only one height function in
the term linear in $t$. A second vector enters in the quadratic
term. We shall first study the common base metric $b_r$ and then
see how large we can take $t$ without losing positive curvature
near the planes with orthogonal supports.

\subsection{The metric and the two submersions}\label{subsec:formula}
Fix $n\in\{6,7\}$ and $0<\mu\le10^{-3}$. We use $c_6=2/5$ and
$c_7=3/5$. Write $S^n=S(V)$ and $S^{n-4}=S(W)$, where $W\subset V$,
and identify the octonions with $\mathbb O=\HH\oplus\HH\ell$.
We choose the spaces and the orthonormal triples as follows.
\[
\begin{array}{c|cc|c}
 n & V & W & (e_1,e_2,e_3)\ \text{in }W\\ \hline
 7 & \HH\oplus\HH & \HH\oplus0 & (i,j,1)\\
 6 & \operatorname{Im}\mathbb O & \operatorname{Im}\HH & (i,j,k)
\end{array}
\]
We keep the notation $X,Y,Z,\rho$ of Section~\ref{sec:criterion}.
For a bivector $P$ let us denote the three-vectors $e_k\wedge P$
by $P_k$, $k=1,2,3$. In the discussion of this family $A$ will
always be the self-adjoint operator on bivectors given by
\[
 P\cdot AP=2P_1\cdot(2P_2+P_3).
\]
For $n=7$ we take the Cayley form $\Phi$ of \eqref{eq:cayley}
and for $n=6$ the four-form $\Phi$ coming from the octonionic
cross product in \eqref{eq:phi}. We define the metric by
\begin{equation}\label{eq:metric}
\begin{aligned}
 g_{r,t}^{-1}(v,v)
 &=|v_1|^2+|v_2|^2+2|Z|^2
       +2r(1-\rho)\Phi(X,Y)+\mu r\,Z\cdot AZ\\
 &\quad-t\big((p_2\wedge X)\cdot Y_3+(p_1\wedge Y)\cdot X_3\big)\\
 &\quad-t^2\big((6+\rho)X_3\cdot Y_3+
                         3(X_3\cdot Y_2+X_2\cdot Y_3)\big).
\end{aligned}
\end{equation}
To see what the two projections do, set $v_2=0$ or $v_1=0$
in \eqref{eq:metric}. In either case we obtain
\begin{equation}\label{eq:base}
 b_r^{-1}(x,x)=3|x|^2+\mu r\,\ip{A(p\wedge x)}{p\wedge x},
                     \qquad x\in T_p^*S^n .
\end{equation}
In particular the base metric is independent of $t$. We shall
see in Proposition~\ref{prop:base} that its first variation in
$r$ is nonzero and that the metric is nonround for small $r>0$.
At $r=t=0$ we have
\[
 g_{0,0}^{-1}(v,v)=3(|v_1|^2+|v_2|^2)+4X\cdot Y .
\]
Thus $g_{0,0}=\bar g$ and both projections have base metric $b_0$.
Notice that if we choose an oriented great circle through $p_1,p_2$
and let $v_1,v_2$ be the unit tangents at these points, then
$X=Y$ and the mixed term is four. Consequently the two vertical
spaces are nowhere orthogonal. This remains true for small
$|r|+|t|$.

The terms involving $t$ are all mixed. The term linear in $t$
is nontrivial even on $S(W)\times S(W)$. Its coefficient is one, for
instance, at $p_1=e_3$, $p_2=e_2$, $v_1=v_2=e_1$. The two
summands linear in $t$ are interchanged by $\iota$. It is their
interaction in the second variation that accounts for the term
involving $\rho$ in the last line of \eqref{eq:metric}.

At $r=t=0$ the inverse metric dominates $|v_1|^2+|v_2|^2$.
By compactness it is still positive definite for small $|r|+|t|$,
so that inversion gives a real-analytic metric. Interchanging the
factors leaves \eqref{eq:metric} unchanged. Taking antipodes in
both factors changes only the sign of the term linear in $t$.

\subsection{Isometries and fixed point sets}
Recall that the actions $R_h$ of $\Sp(1)$ preserve $\Phi$.
For $n=7$ we have $R_h(a,b)=(a,bh)$ and for $n=6$ we have
$R_h(a+b\ell)=a+(hb)\ell$. In either case $R_h$ fixes $W$
pointwise. Thus the diagonal action preserves each term in
\eqref{eq:metric}. The action on the base preserves
\eqref{eq:base}, and $\pi_i\circ(R_h\times R_h)=R_h\circ\pi_i$
for $i=1,2$.

As in Section~\ref{sec:hopf}, the action is free away from
$S^{n-4}\times S^{n-4}$, and both projections restrict to
Riemannian submersions on this fixed point set. Using the
reflection $R_{-1}$ we see that the inverse of the induced
metric is obtained simply by restricting \eqref{eq:metric}
to $W$. The four-form restricts to zero for $n=6$ and to a
signed volume form for $n=7$.

The map taking both points to their antipodes preserves
orientation and has no fixed points. By Synge's theorem
\cite{Synge} it cannot be an isometry in positive curvature.
Thus the two signs of $t$ give distinct but isometric metrics
in this range.

We can also read off the metric on the diagonal, which is the
fixed point set of $\iota$. Under the embedding $p\mapsto(p,p)$
a covector $w$ has a unique $\iota$-invariant extension
$(w/2,w/2)$. Its dual is tangent to the diagonal. Thus, writing
$P=p\wedge w$, we obtain for the inverse of the induced metric
evaluated on $w$
\[
 \frac52|w|^2+\mu r\,P\cdot AP
       -\frac{t^2}{4}\big(7|P_3|^2+6P_3\cdot P_2\big).
\]

\subsection{The base metric}
To understand the base metric we use the identity for bivectors $P,Q$
\[
 (u\wedge P)\cdot(w\wedge Q)
       =(u\cdot w)(P\cdot Q)-(Pw)\cdot(Qu).
\]
Applied to the quadratic form defining $A$, this gives
\begin{equation}\label{eq:operator}
 S=-e_1\otimes(2e_2+e_3)-(2e_2+e_3)\otimes e_1,\quad AP=SP+PS .
\end{equation}
Here $S$ acts on $V$ and $A$ on $\g$. The only nonzero
eigenvalues of $S$ are $\pm\sqrt5$. Since $A$ acts on the
wedge of two eigenvectors of $S$ by the sum of the corresponding
eigenvalues, we have $\|A\|=\sqrt5$.

\begin{proposition}\label{prop:base}
At each $p\in S^n\cap\ker S$ there are two tangent planes
on which $b_r$ has sectional curvatures
\[
 \frac{(3+\sqrt5\,\mu r)^2}{3}
 \quad\text{and}\quad
 \frac{(3-\sqrt5\,\mu r)^2}{3}.
\]
In particular, the two curvatures differ by $4\sqrt5\,\mu r$
when $r>0$. For $n=7$ and $p\in S^3\cap\ker S$ both planes
can be taken tangent to the fixed $S^3$.
\end{proposition}
\begin{proof}
For $p\in S^n$ and $w\perp p$ we see from \eqref{eq:base} and
\eqref{eq:operator} that $b_r^{-1}(w,w)$ is given by
\[
 (3+\mu r\,Sp\cdot p)|w|^2+\mu r\,Sw\cdot w .
\]
Now fix $p\in\ker S$ and choose a two-plane in $\ker S$
containing $p$. When $n=7$ and $p\in W$ we can choose this
plane in $W$. Adjoin a unit eigenvector of $S$ with eigenvalue
$\lambda=\pm\sqrt5$. Reflection in the resulting three-space
commutes with $S$. Its unit sphere is therefore totally geodesic
for $b_r$. Taking the great circle in the kernel as equator, we
obtain in latitude and longitude the metric
\[
 \frac{\dd\phi^2}{3+\mu r\lambda}
    +\frac{\cos^2\phi}{3+\mu r\lambda\sin^2\phi}\,\dd\theta^2.
\]
Let $f$ be the square root of the coefficient of $\dd\theta^2$.
Then $f''(0)/f(0)=-1-\mu r\lambda/3$, so the Gauss curvature
at the equator is
\[
 -(3+\mu r\lambda)\frac{f''(0)}{f(0)}
 =\frac{(3+\mu r\lambda)^2}{3}.\qedhere
\]
\end{proof}

To distinguish these bases intrinsically from those in
\eqref{eq:simple} and \eqref{eq:berger} we shall use the scalar
curvature. This also takes care of the restriction to $S^2$,
where there is only one tangent plane at each point.
For $d\in\{n,n-4\}$ put $s=\mu r/3$ and $f(p)=Sp\cdot p$ on
$S^d$. As the restriction of $S$ to the ambient space of $S^d$
has trace zero, we have
\[
 \Hess_{b_{\mathrm{round}}} f=2S|_{TS^d}-2f\,b_{\mathrm{round}},\quad
 \Delta_{b_{\mathrm{round}}} f=-2(d+1)f.
\]
Inverting \eqref{eq:base} gives, on $S^d$,
\[
 3b_r=b_{\mathrm{round}}-s\big(2f\,b_{\mathrm{round}}+\frac12\Hess_{b_{\mathrm{round}}} f\big)+O(s^2).
\]
The Hessian term is a Lie derivative. Since the round metric
has constant scalar curvature, this term contributes nothing to
the first variation of the scalar curvature. The conformal term gives
\begin{align*}
 \operatorname{Scal}(3b_r)
 &= d(d-1)+2s(d-1)(\Delta_{b_{\mathrm{round}}} f+d\,f)+O(s^2)\\
 &= d(d-1)-2s(d-1)(d+2)f+O(s^2).
\end{align*}
In particular, the fixed $S^2$ has Gauss curvature
$3-4\mu r f+O_\mu(r^2)$.

The extreme eigenvalues of $S$ are simple. It follows that the
maxima and minima of $f$ are isolated and nondegenerate. If we
subtract $d(d-1)$ and divide by $s$, the expansion holds in $C^2$.
Thus for small $r>0$ the scalar curvature assumes its maximum and
minimum only near the extrema of $f$, with just one critical point
near each. In particular we have two distinct finite sets of extrema.

This distinguishes the metrics from the Berger metrics
\eqref{eq:berger}, which are homogeneous. The metrics in
\eqref{eq:simple} are invariant under $\mathrm O(2)\times\mathrm O(d-1)$.
For $d\ge3$ all the orbits have positive dimension, and for $d=2$
the two poles form the only finite orbit. Thus neither
\eqref{eq:berger} nor \eqref{eq:simple} is homothetic to a
one-height base metric of the same dimension.

\subsection{The mixed terms}
Let us group together the terms in the last line of
\eqref{eq:metric} whose coefficients are independent of $\rho$.
To this end put
\[
 \cF(X,Y)=X_3\cdot Y_3+\frac12(X_3\cdot Y_2+X_2\cdot Y_3).
\]
Suppressing the arguments $X,Y$ when they are understood, we have
\begin{equation}\label{eq:short}
 g_{r,t}^{-1}(v,v)=g_{r,0}^{-1}(v,v)+t\cL_{e_3}
                -t^2\rho\, X_3\cdot Y_3-6t^2\cF .
\end{equation}
Since $-6t^2\cF$ is already quadratic in the parameter, its
contribution to the quadratic coefficient of curvature is given
by a first variation. We need only differentiate $\cF$ along
a flat of $g_{r,0}$. For the other two terms involving $t$ we
must allow both the point and the plane to move. Here we shall
use the motion of the common circle described in Section~\ref{sec:moving}.

\subsection{The estimate at orthogonal supports}
Fix a split plane with orthogonal supports. As before we write
$X=p_1\wedge v_1$, $Y=p_2\wedge v_2$, where $|v_1|=|v_2|=1$,
and put $\tau=\Phi(X,Y)$. Near these planes varying $r$ alone
gives positive curvature. We now ask how much of this curvature
we retain when we vary the height parameter as well.

\begin{proposition}[Orthogonal supports]\label{prop:orth}
For $c=c_n$ there are $c_0,r_0>0$ such that the minimum
on every normal disk about this family satisfies
\[
 k(r,t)\ge c_0(r^2\tau^2+r^3)
        \quad\text{for }0<r\le r_0,\quad |t|\le c r^{3/2}.
\]
\end{proposition}

To see where the two powers of $r$ come from, observe that by
alternation $\ip{\Phi Z}{Z}=2\Phi(X,Y)$. Thus
\begin{equation}\label{eq:orthvar}
 g_{r,0}^{-1}(v,v)=|v_1|^2+|v_2|^2+\ip{\Lambda Z}{Z}-2r \rho\Phi(X,Y),
 \quad \Lambda=2\Id+r(\Phi+\mu A).
\end{equation}
The last term contributes a term quadratic in $r\tau$.
When $\tau=0$ we must go to third order, where the change in
the group metric enters. In the notation of Section~\ref{sec:orth}
we have $T=\Phi+\mu A$ and $C=\Phi$. Lemma~\ref{lem:orth-general}
applied to \eqref{eq:orthvar} gives
\[
 k(r,0)=\frac3{64}r^2\tau^2+r^3 B+O_\mu(r^4),
 \quad B|_{\tau=0}=\frac19\Gamma(\Phi+\mu A).
\]
Using \eqref{eq:perturb} together with $\|A\|=\sqrt5$ and the
norms of the two four-forms, we obtain
\[
 \big|\Gamma(\Phi+\mu A)-\Gamma(\Phi)\big|
 \le 8\big((\|\Phi\|+\sqrt5\,\mu)^3-\|\Phi\|^3\big)
 <\begin{cases}1/2& n=7,\\0.216& n=6.\end{cases}
\]
Let us see what happens when we introduce the height.
At every center with orthogonal supports we have $k_t(0,0)=0$
by \eqref{eq:var}. We claim that $k_{rt}(0,0)=0$ as well.
For the variation of the group metric this follows from the
rank-one argument of Section~\ref{sec:orth}.
In the remaining term $-2r\rho\Phi(X,Y)$ replace $\Phi$ by
an arbitrary four-form $\Theta$ and replace $e_3$ in
$\cL_{e_3}$ by $w$. The mixed derivative is bilinear in
$\Theta,w$. When $\Theta(X,Y)=0$, the $r$-variation alone
preserves the totally geodesic flat torus by the argument in
Section~\ref{sec:orth}.
Its angular duals are unchanged and $\cL_w$ vanishes on these
covectors. Thus both $k(r,0)$ and $k_t(r,0)$ vanish.

Consequently the mixed derivative has the form $\Theta(X,Y)L_0(w)$
for some linear functional $L_0$. Reflection reversing $v_1$ and
fixing $v_1^\perp$ preserves the unoriented center and its normal
disk, while pullback changes the sign of $\Theta(X,Y)$. It follows
that $L_0$ vanishes on $v_1^\perp$. Reflecting also in $v_2^\perp$
we see that $L_0=0$.

\begin{lemma}\label{lem:loss}
Put $a=p_1,b=v_1,c'=p_2,d=v_2$, and let $w=e_3$.
With $u=w\cdot a$ and $v=w\cdot c'$ we have
\begin{equation}\label{eq:loss}
 -\frac12 k_{tt}(0,0)=D=
 \frac{(u-v)^2}{2}+\frac{13(u+v)^2}{128}
       +\frac3{32}\big((w\cdot b)^2+(w\cdot d)^2\big).
\end{equation}
In particular $0\le D\le1$, with $D=1$ exactly for
$w=\pm(a-c')/\sqrt2$.
\end{lemma}
\begin{proof}
On the original torus $\rho=0$ and $X,Y$ are constant. Thus
the quadratic term in the inverse metric has constant angular
entries and makes no contribution by \eqref{eq:var}. This
leaves us free to vary $w$ in $\cL_w$.

We know from \eqref{eq:reduce} that it suffices to work in a
complement to the tangent space of the family. We keep $a,b$
fixed, vary $c',d$ with velocities in $\operatorname{span}(a,b)$
and use covectors of the form $(b,tV_0),(tU_0,d)$ to first order,
where $V_0\perp c',d$ and $U_0\perp a,b$ at $t=0$. To see that
these $4+2(n-1)$ directions give a complement, observe that
the four orthogonality conditions between $a,b$ and $c',d$
have independent differentials on the first four directions.
The others account for moving the plane away from the split
planes, as in Lemma~\ref{lem:initial}.

In this complement the minimizing velocity is unique and depends
linearly on $w$. It is therefore fixed by reflection in the span
of the four-frame and $w$. We may work in this span, as the
corresponding product of spheres is totally geodesic for the
variation by $\cL_w$ alone. We may also reverse $b$ and $d$
independently, each time restoring the sign of the corresponding
covector. To see the effect on the velocities write
$\dot c'=s_1a+s_2b$ and $\dot d=s_3a+s_4b$. If we give $b,d$
the signs $\sigma,\delta$ and denote the corresponding reflection
by $R$, we obtain
\[
 (s_1,s_2,s_3,s_4,V_0,U_0)\longmapsto
 (s_1,\sigma s_2,\delta s_3,\sigma\delta s_4,
       \sigma R V_0,\delta R U_0).
\]
Using these symmetries and the orthogonal group of the complement
of the frame, we need only compute the quadratic form in $w$ in
three cases, up to interchange.
\begin{enumerate}
\item For $w=ua+vc'$ the only invariant velocities are
$\dot c'=s a$, $V_0=B b$, $U_0=L d$. The quadratic coefficient of
the numerator is
\begin{align*}
 &27(B^2+L^2)+52BL+28s(B+L)+8s^2\\
 &\quad +(13u+7v)B+(7u+13v)L+7s(u+v)+\frac54(u+v)^2 .
\end{align*}
The minimum occurs at $B=(-39u+57v)/32$,
$L=(57u-39v)/32$, $s=-91(u+v)/64$. The value is
$-9(77u^2-102uv+77v^2)/128$.
\item For $w=ub$ the possible velocities are
$\dot c'=s b$, $V_0=B a$. The quadratic coefficient of the numerator is
\[
 11B^2-12Bs+4s^2-9Bu+5su+u^2.
\]
At $(B,s)=(3u/8,-u/16)$ the minimum is $-27u^2/32$.
Interchanging the factors takes care of $w$ parallel to $d$.
\item For $w\perp a,b,c',d$, the minimizing velocity and the
coefficient both vanish.
\end{enumerate}
We include the details of the substitutions that give these
quadratic forms. Rotate $c'$ toward $a$ or $b$ through an angle
$st$, keeping $d$ fixed. On each sphere use the chart
$x\mapsto p\sqrt{1-|x|^2}+x$, $x\perp p$, centered at the
resulting point $p$. The differential of the coordinate
$x\mapsto x\cdot f$, $f\perp p$, is represented at the
variable point $z$ by $f_z=f-(z\cdot f)z$. For coordinate
functions determined by $f$ on the first sphere and $k$ on the
second, the mixed block of the inverse metric at the variable
points $p,q$ is
\[
 2\ip{p\wedge f}{q\wedge k}
 +\frac t2\left(\ip{w_p\wedge f_p}{q\wedge k}
       +\ip{p\wedge f}{w_q\wedge k_q}\right).
\]
Both diagonal blocks are three times the round inverse metric.
We keep terms through degree two in the chart variables and,
separately, through degree two in $t$. Let $[\,\cdot\,]_2$
denote the coefficient of $t^2$ at the center. In taking
iterated derivatives we use, for instance, the formula for $H$
\[
 U(VH)=\sum_{i,j} U^i V^j\partial_i\partial_j H
              +\sum_{i,j} U^i (\partial_i V^j)\partial_j H .
\]
In the first case put $p_\pm=B\pm L$, $u_\pm=u\pm v$.
Substitution gives
\begin{align*}
 \frac12[U^2G+V^2F]_2
 &=24BL-2sp_++\frac14 p_+u_++\frac34p_-u_-,\\
 -[U(VH)]_2
 &=\frac{45}2p_+^2+\frac92p_-^2+30sp_+
        +\frac{39}4p_+u_++\frac94p_-u_-\\
 &\quad+8s^2+7su_++\frac54u_+^2 .
\end{align*}
Here $J$ vanishes to first order and the differential
pairings in \eqref{eq:grad}, including their factors, give
$-8BL$. In the second case put $h=2s+u/2$. We obtain
\begin{align*}
 \frac12[U^2G+V^2F+JH]_2 &=18Bs-\frac12 h(8B+h),\\
 -[U(VH)]_2 &=27B^2-(14s+5u)B+4s^2+5su+u^2 .
\end{align*}
The differential pairings contribute $3h^2/4$ and the squared
bracket contributes $-(8B+h)^2/4$. Adding gives the two quadratic
forms above. In the third case all three contributions vanish.
Indeed, keeping the plane fixed, we see that $F,G$ are three
times the squared lengths of the round coordinate differentials
and that $H$ vanishes to first order at the center. Here $U,V$
are the two angular velocities of length three. On the product
of the circles the mixed block vanishes when paired with $b$ or $d$.
Thus $H$ vanishes there and the angular fields commute.

Dividing the minima by nine gives \eqref{eq:loss}. In the
orthonormal directions $(a-c')/\sqrt2,(a+c')/\sqrt2,b,d$
the eigenvalues of $D$ are $1,13/64,3/32,3/32$, respectively.
The orthogonal complement lies in its kernel.
\end{proof}

\subsection{The asymptotic endpoint}
We can now determine the limiting size of the height parameter.
For $n\in\{6,7\}$ and fixed $\mu$ put
\begin{equation}\label{eq:threshold}
 c_{*,n}(\mu)^2=
 \min_{\substack{\text{orthogonal centers}\\\tau=0,\ D>0}}
       \frac{\Gamma(\Phi+\mu A)}{9D}.
\end{equation}
To see that we can even arrange $D=1$, take $a=(e_1+e_3)/\sqrt2$,
$c'=(e_1-e_3)/\sqrt2$, $b=e_2$, and $d$ a unit vector in $W^\perp$.
In either dimension reflection in $W$ gives $\tau=0$.
By \eqref{eq:exact} and \eqref{eq:perturb} the numerator has a
positive lower bound on $\{\tau=0\}$. Thus the quotient tends to
infinity as $D\downarrow0$ and the minimum is attained. Since
$D\le1$ with equality at the center just constructed, the same
estimates give
\[
 c_{*,n}(\mu)>c_n,\quad
 \lim_{\mu\downarrow0}c_{*,7}(\mu)=\frac23,\quad
 \lim_{\mu\downarrow0}c_{*,6}(\mu)=\frac{\sqrt2}{3}.
\]

For $0<\mu\le10^{-3}$ both limits are in fact strict upper
bounds. To see this let $I=(e_1-e_2)/\sqrt2$ and put
$a=(I+e_3)/\sqrt2$, $c'=(I-e_3)/\sqrt2$. Take
$(b,d)=((k,0),(0,1))$ for $n=7$ and $(b,d)=(\ell,I\ell)$ for
$n=6$. Again $\tau=0$ and $D=1$. For $H=\Phi+\mu A$, the first
term, the sum of the middle terms and the last term of
\eqref{eq:gamma} are as follows.
\[
\begin{array}{c|ccc}
 n & \text{first} & \text{middle} & \text{last}\\ \hline
 7 & 4-4\mu-\frac72\mu^3 & 0 & \frac74\mu^3\\
 6 & 2-\mu-\frac72\mu^3 & -\frac92\mu & \frac74\mu^3
\end{array}
\]
We obtain these entries by substituting \eqref{eq:operator} and
either \eqref{eq:cayley} or \eqref{eq:phi} in \eqref{eq:gamma}.
Thus $9c_{*,7}^2\le4-4\mu-7\mu^3/4$ and
$9c_{*,6}^2\le2-11\mu/2-7\mu^3/4$. We need not know whether
these frames minimize the quotient.

\begin{proof}[Proof of Proposition~\ref{prop:orth}]
We shall prove the estimate for any fixed $0<c<c_{*,n}(\mu)$.
Lemma~\ref{lem:loss} and the expansion at $t=0$ give, uniformly
for $|t|\le cr^{3/2}$,
\[
 k(r,t)=r^2 Q+r^3 B-t^2D+O_\mu(r^{7/2}),\quad
 Q=3\tau^2/64,\quad
 B|_{\tau=0}=\Gamma(\Phi+\mu A)/9 .
\]
Both $Q,B$ depend smoothly on the center. On the compact set
$\{\tau=0\}$ we have $B-c^2D$ strictly positive. Thus this
difference has a positive lower bound in a neighborhood of
the set. Outside this neighborhood $Q$ has a positive lower
bound, so we can use half of $r^2 Q$ to absorb the cubic term
and retain the other half. This proves the estimate.

Conversely, if $c>c_{*,n}(\mu)$, choose a center realizing
\eqref{eq:threshold}. There $Q=0$ and $B-c^2D<0$, so the
minimum on the corresponding disk is negative at $|t|=cr^{3/2}$
for all small $r>0$. We make no assertion at the endpoint.
\end{proof}

\begin{proposition}\label{prop:range}
There is a smooth family of planes of sectional curvature
$-t^2+O_\mu((|r|+|t|)^3)$. Consequently no path to the origin
with $r>0$ and $|t|/r^{3/2}\to\infty$ gives positive curvature
in \eqref{eq:metric}.
\end{proposition}
\begin{proof}
Choose a center with $\tau=0$ and $D=1$ as above and follow
the smoothly varying minimizer on its disk. At the origin
the linear terms, the mixed term and the $r^2$ term vanish,
and the coefficient of $t^2$ is $-1$. The assertion now follows
since the hypothesis implies $r^3+|t|^3=o(t^2)$.
\end{proof}

\subsection{The motion in the one-height family}
Let us turn to the aligned planes. The four-form part of $T$
does not affect the motion in Lemma~\ref{lem:moving}. Indeed,
$\Phi P$ annihilates the support of a simple bivector $P$.
Thus $[\Phi P,P]=0$ and at each instant the rotation it generates
fixes the moving support pointwise. In \eqref{eq:surface} we
can therefore use the rotation with generator $AP(\ell)$ and
parameter $\ell=\mu r(\xi+\eta)$. From now on a prime denotes
differentiation with respect to $\ell$. We have
\[
 P'=[AP,P],\quad
 \det\big(g_{r,0}(\partial_i,\partial_j)\big)_{i,j=\xi,\eta}
       =5+2\mu r\ip{AP}{P}.
\]

By Lemma~\ref{lem:moving} and the first variation argument of
Section~\ref{sec:flat}, each aligned plane is a critical point of
sectional curvature for $g_{r,0}$. By strict convexity it is the
unique minimum on its normal disk. Thus $k(r,0)=0$.
For small $r>0$ we already know from Proposition~\ref{prop:orth}
that the curvature is positive near the planes with orthogonal
supports. Away from both families it stays positive by compactness.
This proves Theorem~\ref{th:main}\,\textup{(iv)} for $g_{r,0}$
and shows that \eqref{eq:common} accounts for all its flat planes.

Along the moving flat, both $p_1$ and $p_2$ lie in the support
of $P(\ell)$. Hence $\cL_{e_3}$ vanishes on angular pairs, and
\eqref{eq:var} gives $k_t(r,0)=0$. It follows that $k(r,t)/t^2$
extends smoothly to $t=0$ for all aligned centers.

\subsection{The second derivative along the moving flat}
Let us first compute the effect of $-6t^2\cF$ in \eqref{eq:short}.
On inverting we see that this term contributes only to the mixed
entry of the induced metric at order $t^2$, with coefficient
$3\cF(P(\ell),P(\ell))$. Each derivative in \eqref{eq:var} brings
down a factor of $\mu r$. Thus the contribution to the coefficient
of $t^2$ in the curvature numerator is
\begin{equation}\label{eq:first}
 6\mu^2r^2 E(P),\quad
 E(P)=\frac12\left.\frac{\dd^2}{\dd\ell^2}
               \cF(P(\ell),P(\ell))\right|_{\ell=0}.
\end{equation}
When the initial support contains $e_3$, we shall need both $E(P)$
and the velocity of the component of $e_3$ normal to the support.

\begin{lemma}\label{lem:poly}
Let $P=e_3\wedge \nu$ with $|\nu|=1$ and $\nu\perp e_3$.
Put $a=\nu\cdot e_1$, $b=\nu\cdot e_2$. If $\Pi(\ell)$ is
the orthogonal projection onto the moving support, then
\begin{align}
 E(P)&=1+4a^2+b^2-10a^2b^2,\notag\\
 -\Pi'(0)e_3&=2(be_1+ae_2-2ab\nu),\quad
 |\Pi'(0)e_3|^2=4(a^2+b^2-4a^2b^2).
 \label{eq:velocity}
\end{align}
\end{lemma}
\begin{proof}
Along the flat, $\Pi=-P^2$. By \eqref{eq:operator} and
Lemma~\ref{lem:moving},
\begin{align*}
 \cF(P,P)&=1-(e_2+e_3)\cdot\Pi e_3, &
 P'&=[\Pi,S],\\
 \Pi'&=-PP'-P'P, &P''&=[\Pi',S],\\
 \Pi''&=-PP''-P''P-2(P')^2 .
\end{align*}
Evaluating at $\ell=0$ gives
\[
 P'e_3=e_1-a\nu,\quad P'\nu=2b(e_1-a\nu)+2a(e_2-b\nu).
\]
Hence $\Pi'e_3=-P'\nu$ and $\Pi'\nu=P'e_3$.
Differentiating $\Pi^2=\Pi$ twice yields
\[
 -\frac12 e_3\cdot\Pi''e_3=|P'\nu|^2=4(a^2+b^2-4a^2b^2).
\]
To compute the remaining entry, substitute $\Pi'$ into
$P''=[\Pi',S]$. This gives $e_2\cdot P''\nu=2-2b^2+4a^2b^2$.
Since $P'$ maps the support into its orthogonal complement
and conversely, we have
$e_2\cdot(P')^2e_3=-b\,P'e_3\cdot P'\nu$. Thus
\[
 -\frac12 e_2\cdot\Pi''e_3
 =\frac12 e_2\cdot P''\nu-b\,P'e_3\cdot P'\nu=1-3b^2+6a^2b^2.
\]
Adding the two entries gives $E(P)$ by \eqref{eq:first}.
\end{proof}

\section{The least curvature and the minimizing planes}\label{sec:proof}

Let us now find the least curvature for $c=c_n$, $0<r\le r_0$
and $|t|\le cr^{3/2}$. Proposition~\ref{prop:orth} gives a lower
bound of order $r^3$ near the planes with orthogonal supports.
We shall see that near the aligned planes the minimum is of
order $r^2t^2$, hence at most of order $r^5$. It is therefore
near the aligned planes that we must look for the minimum.
We first minimize transversely to this family, then over the
choice of common circle and finally over the relative positions
of the two points on the circle.

Fix $0<\mu\le10^{-3}$. By compactness and smooth dependence,
the Taylor estimates below are uniform in the geometric variables
held fixed in each expansion. This remains true after any fixed
number of differentiations in these variables. We leave the
common angle of the two points free until the last step.

\subsection{The second variation along the moving circle}
The terms $t\cL_{e_3}-t^2\rho\, X_3\cdot Y_3$ in \eqref{eq:short}
are precisely of the form considered in Section~\ref{subsec:jet},
except that the background metric is now $g_{r,0}$. Along the
moving flat only the normal component of the height vector enters
the calculation. It is given by
\[
 \zeta(\ell)=(\Id-\Pi(\ell))e_3,\quad \Pi(\ell)=-P(\ell)^2.
\]
We shall see that once we have minimized over the point and plane,
$\zeta(0)$ and $\zeta'(0)$ contribute separately to second order.

Set $t=4u$ as in \eqref{eq:height}. At an aligned plane $\sigma$,
let $B_r(\sigma)$ be the minimum, over all initial velocities
of the point and plane, of the coefficient of $u^2$ in the
curvature numerator for the inverse metric
\begin{equation}\label{eq:height-r}
 g_{r,0}^{-1}(v,v)+4u\cL_{e_3}-16u^2 \rho X_3\cdot Y_3 .
\end{equation}
We take as initial frame the duals of the split angular covectors.
When the center is fixed we omit $\sigma$ from $B_r$ and $k$.
Since the linear coefficient vanishes at every aligned plane,
we can apply \eqref{eq:reduce}. Putting back the term $-6t^2\cF$
and using \eqref{eq:first} and Lemma~\ref{lem:moving}, we obtain
\begin{equation}\label{eq:coefficient}
 \left.\frac{k(r,t)}{t^2}\right|_{t=0}
 =\frac{B_r/16+6\mu^2r^2 E(P)}
            {5+2\mu r\ip{AP}{P}} .
\end{equation}
Here and below the quotient at zero denotes its smooth extension.

Near a support containing $e_3$, use the coordinates
\begin{equation}\label{eq:chart}
 P=(\sqrt{1-|z|^2}\,e_3+z)\wedge \nu,\quad
 |\nu|=1,\quad \nu\perp e_3,\quad z\perp e_3,\nu .
\end{equation}
The first vector is obtained by projecting $e_3$ onto the support
and normalizing. Thus $|\zeta(0)|=|z|$, and we use this frame
to measure the angles of $p_1,p_2$ on the circle.

\begin{proposition}[Second variation at aligned planes]\label{prop:common}
At $r=0$ we have, for every common support,
\[
 B_0=\frac{9-\rho}{3+\rho}\,|\zeta(0)|^2 .
\]
In the coordinates \eqref{eq:chart}, write $a=\nu\cdot e_1$,
$b=\nu\cdot e_2$. Then
\begin{equation}\label{eq:heightcost}
 B_r=\frac{9-\rho}{3+\rho}|z|^2+
  4\mu^2r^2(a^2+b^2-4a^2b^2)R(\rho)+O_\mu((|r|+|z|)^3),
\end{equation}
where $R$ is given by \eqref{eq:R}.
\end{proposition}

\begin{proof}
For $r=0$ the first formula follows from the calculation for
a constant height in Proposition~\ref{prop:jet}. For small $r$
we know from Lemma~\ref{lem:flat-data} and the observation following
it that we can replace $e_3$ by $\zeta(\ell)$ in
\eqref{eq:height-r} along the flat. Let $U$ be the rotation in
\eqref{eq:surface} with $U'=(AP(\ell))U$, $U(0)=\Id$.
We use $U(\ell)^{-1}$ to bring the moving support and its
orthogonal complement back to their initial positions. On a
fixed patch we then have
\begin{equation}\label{eq:affine}
 U(\ell)^{-1}\zeta(\ell)=-z+2\mu r(\xi+\eta)(be_1+ae_2-2ab\nu)
                              +O_\mu((|r|+|z|)^2).
\end{equation}
Indeed, \eqref{eq:chart} gives
$\zeta(0)=|z|^2e_3-\sqrt{1-|z|^2}\,z$. At $z=0$ this vanishes,
so differentiating $U(\ell)^{-1}$ contributes nothing to the
linear term. The derivative of $\zeta$ is then $-\Pi'(0)e_3$,
given by \eqref{eq:velocity}. The estimate holds with any
fixed number of derivatives in $\xi,\eta$. A further rotation
taking the initial bivector to $e_3\wedge\nu$ differs from the
identity by $O(|z|)$ and changes only the error term.

Put $\delta=|r|+|z|$. We would like to replace $g_{r,0}$ by
$\bar g$ and the normal component by the affine part of
\eqref{eq:affine} on the original torus. Let us check what
error this introduces in $B_r$. We identify the normal disks
of Section~\ref{sec:flat} locally by smooth orthonormal frames.
These disks remain transverse even at $\rho=\pm1$.

The data in Lemma~\ref{lem:flat-data}\,\textup{(i)} and
\textup{(ii)} are linear in the height vector, and those in
\textup{(iii)} are quadratic. Thus they are $O_\mu(\delta)$
and $O_\mu(\delta^2)$, respectively. The replacement changes
them by $O_\mu(\delta^2)$ and $O_\mu(\delta^3)$, respectively,
and changes the background by $O_\mu(\delta)$. These estimates
include the required tangential derivatives.

Consider now the quadratic polynomial in the normal velocity
$w$ giving the numerator in \eqref{eq:reduce}. Its constant term is
quadratic in the first variation and linear in the second. The
coefficient of $w$ is linear in the first variation, while the
Hessian depends only on the background metric. The two polynomials
therefore differ by
\[
 O_\mu\big(\delta^3+\delta^2|w|+\delta|w|^2\big).
\]
By Lemma~\ref{lem:initial} and compactness both Hessians are
uniformly positive definite. As the linear coefficients are
$O_\mu(\delta)$, both minimizing velocities are $O_\mu(\delta)$.
Evaluating each polynomial at the minimum point of the other,
we see that the two minima differ by at most $O_\mu(\delta^3)$.

It remains to apply \eqref{eq:jet}. The constant term
in \eqref{eq:affine} has squared length $|z|^2$ and the
coefficient of $\xi+\eta$ has squared length
$4\mu^2r^2(a^2+b^2-4a^2b^2)$ by \eqref{eq:velocity}.
Their contributions add without a mixed term, which proves
\eqref{eq:heightcost}.
\end{proof}

\subsection{The limiting problem}
For an aligned plane $\sigma$ denote by $k_\sigma(r,t)$ the
minimum of sectional curvature on the normal disk centered at
$\sigma$. Near a support containing $e_3$ we write
$\sigma=\sigma(z,\nu,\theta,\varphi)$, where $z,\nu$ specify
the support as in \eqref{eq:chart} and $\theta,\varphi$ give
the positions of the two points on the circle. We shall divide
out $t^2$, minimize in $z$ and only then divide out $r^2$.
More precisely, for $rt\ne0$ put $q=t/r$ and define
\begin{equation}\label{eq:reduce2}
\begin{aligned}
 f(r,t;\sigma)&=\frac{80}{t^2}\,k_\sigma(r,t),\\
 F(r,t;\nu,\theta,\varphi)&=\min_z f\big(r,t;\sigma(z,\nu,\theta,\varphi)\big),\\
 G(r,q;\nu,\theta,\varphi)&=\frac{1}{r^2}F(r,rq;\nu,\theta,\varphi).
\end{aligned}
\end{equation}
Here we minimize over a fixed small ball about the origin in
$\{e_3,\nu\}^\perp$. We usually omit the geometric variables.
Let us first see why the minimum is well defined and why both
quotients extend smoothly.

The factor $80=5\cdot4^2$ in \eqref{eq:reduce2} accounts for the squared area of the
initial frame and the substitution $t=4u$ in \eqref{eq:height-r}.
By Section~\ref{sec:metric}, $f$ extends smoothly to $t=0$ on
the entire aligned family. By \eqref{eq:coefficient} and
Proposition~\ref{prop:common},
\[
 f(0,0)=\frac{9-\rho}{3+\rho}\,|\zeta(0)|^2 .
\]
As the first factor is at least two, every minimizer of $f$ for
small $r,t$ must lie near a support containing $e_3$. In the
coordinates \eqref{eq:chart} we have $|\zeta(0)|^2=|z|^2$.
Hence $f$ is strictly convex in $z$ on the ball for small $r,t$.
By the implicit function theorem the minimizing $z$
is unique and depends smoothly on all the variables, so that $F$
is smooth as well. This $z$ is $O_\mu(|r|+|t|)$. At $t=0$ it
is even $O_\mu(r^2)$, since \eqref{eq:heightcost} has no term
bilinear in $r,z$.

To extend $G$ it suffices to show that $F$ vanishes to second
order at the origin. In computing the first derivatives of $F$
we may keep $z$ fixed at its minimizing value as $\dd_z f=0$
there. Thus $F(0,0)=F_r(0,0)=0$ by \eqref{eq:coefficient} and
\eqref{eq:heightcost}.

For the $t$ derivative we set $r=0$ and $z=0$. Observe that for
small $u$ the torus is still flat and totally geodesic for the
metric with inverse \eqref{eq:height-r}, and that the duals of
its angular covectors are unchanged. Indeed, $\cL_{e_3}$ and
$\rho\,X_3\cdot Y_3$ annihilate angular covectors and have
vanishing differential on angular pairs since $p_1,p_2,e_3$ lie
in the support of $P$. Thus the perturbation of the Hamiltonian
and its differential vanish at every angular covector. This
leaves the geodesics of the flat and their lifted covectors unchanged.

Now add $-6s\cF$ to \eqref{eq:height-r} and vary $s$
independently of $u$. At $s=0$ the center is critical by total
geodesy and flatness. By strict convexity it therefore realizes
the minimum on the disk. This minimum is zero and its $s$
derivative vanishes by \eqref{eq:var}, since on angular pairs
$\cF$ has constant mixed entry and zero diagonal entries.
Taking $s=t^2$ and $u=t/4$ gives
$k_\sigma(0,t)=O(t^4)$. Hence $f_t(0,0;\sigma)=0$ at $z=0$,
which gives $F_t(0,0)=0$.

These identities hold for all $\nu,\theta,\varphi$. Taylor's
formula along $t=rq$ gives
\[
 G(r,q)=\int_0^1(1-s)
 \big(F_{rr}+2qF_{rt}+q^2F_{tt}\big)(sr,srq)\,\dd s .
\]
We have thus extended $G$ smoothly across $r=0$, treating $q$
as independent of $r$. We may differentiate under the integral
with respect to all the geometric variables. Since $|q|\le c\sqrt r$
in Theorem~\ref{th:least}, we first minimize the limiting function
\begin{equation}\label{eq:last}
 \frac{G(0,0)}{\mu^2}
 =96(1+4a^2+b^2-10a^2b^2)+4(a^2+b^2-4a^2b^2)R(\rho) .
\end{equation}
Here $a=\nu\cdot e_1$ and $b=\nu\cdot e_2$. The two terms
come from Lemma~\ref{lem:poly} and Proposition~\ref{prop:common},
respectively. The term in $|z|^2$ drops out since the minimizing
$z$ at $t=0$ is $O_\mu(r^2)$.

Since $a^2+b^2-4a^2b^2\ge0$, \eqref{eq:R} shows that $\rho=-1$
minimizes \eqref{eq:last} for every $\nu$. Substituting
$R(-1)=-357/8$ gives
\begin{equation}\label{eq:minimum}
 \frac{27}{2}+42a^2+246a^4+
       \left(\frac{165}{2}+246a^2\right)(1-a^2-b^2).
\end{equation}
We see that the lower bound $27/2$ is attained only when $a=0$
and $b^2=1$. Thus the minimizing line is $[e_2]$. There the
coefficient of $R$ is positive, so we must have $\rho=-1$.
In fact for $\nu=e_2$ the expression in \eqref{eq:last} reduces
to $192+4R(\rho)$. Its value is $224$ when the two points coincide
and $27/2$ when they are antipodal. Dividing by $80$ gives the
coefficients $14/5$ and $27/160$ of $\mu^2 r^2 t^2$, respectively.

The Hessian at the minimum is positive definite in the variables
specifying the line and the relative angle. To see this, note
that $a^2$ and $1-a^2-b^2$ are the squared lengths of the
projections of $\nu$ onto $\R e_1$ and $\{e_1,e_2,e_3\}^\perp$,
respectively. These projections give local coordinates for the
line near $[e_2]$. For the angular variable we have $R'(-1)>0$
by \eqref{eq:R}, and $1+\rho$ has a double zero when the relative
angle is $\pi$.

We can now see why we chose the coefficient six in \eqref{eq:short}.
Replacing it by $\lambda$ changes $96$ in \eqref{eq:last} to
$16\lambda$. At $\nu=e_2$, $\rho=-1$ we then get
$32\lambda-357/2$. Six is the smallest integer for which this
is positive, and \eqref{eq:minimum} shows that it suffices
everywhere.

\subsection{The two symmetries}
Near $[e_2]$ choose the representative $\nu$ with
$\nu\cdot e_2>0$. We now use $\theta$ for the common angle
and $\beta$ for the deviation from antipodality, so the points
have angles
\begin{equation}\label{eq:angles}
 \theta-\beta/2,\quad \theta+\pi+\beta/2 .
\end{equation}
Thus $\rho=-\cos\beta$. The limiting minimum leaves $\theta$
undetermined. We write $G(r,q;\nu,\theta,\beta)$ for the function
obtained by using the angles in \eqref{eq:angles}. For each
$\theta$ and all small $r,q$ the implicit function theorem gives
a unique local minimizer of $G$ in $(\nu,\beta)$ near $(e_2,0)$.
By compactness and the strict inequality away from the limiting
minimum set, we obtain all global minimizers in this way.
The following estimates are uniform in $\theta$.

Interchanging the factors and then taking antipodes sends
$(p_1,p_2)$ to $(-p_2,-p_1)$. This changes $t$ to $-t$ and
$\beta$ to $-\beta$ while leaving $\theta,\nu,z$ fixed. Since we
chose the normal disks equivariantly, uniqueness implies that
the minimizing $\nu$ and the minimum for each $\theta$ are even
in $q$, while the minimizing $\beta$ is odd. In particular
\begin{equation}\label{eq:even}
 \nu=e_2+O_\mu(|r|+q^2),\quad
 \min_{\nu,\beta}G(r,q)=\frac{27}{2}\mu^2+O_\mu(|r|+q^2).
\end{equation}
The estimate is unchanged when we minimize over $\theta$.
Since $q^2\le c^2r$, multiplying by $r^2t^2/80$ gives
\eqref{eq:least} near the aligned family. For $t\ne0$ this
minimum is positive and $O_\mu(r^5)$. Thus for small $r>0$ it
is strictly smaller than the lower bound near orthogonal supports
in Proposition~\ref{prop:orth}. Away from the two families the
curvature is bounded away from zero. We have therefore found
the expansion of the ambient minimum.

For fixed $r>0$, smoothness and evenness give
\[
 \min_{\nu,\beta}G(r,q;\nu,\theta,\beta)
 =\min_{\nu,\beta}G(r,0;\nu,\theta,\beta)+O_\mu(q^2)
\]
uniformly in $\theta$. After multiplication by $r^2t^2/80$
the error is $O_\mu(t^4)$, even after minimizing in $\theta$.
Thus
\[
 a_n(r)=\frac{r^2}{80}\min_{\theta,\nu,\beta}G(r,0)
     =\frac{27}{160}\mu^2r^2+O_\mu(r^3),
\]
where we may take the minimum in the above neighborhood. Notice
that we never had to choose a minimizing $\theta$ smoothly.
It is important here that the symmetry fixes $\theta$. Evenness
of the global minimum alone would allow a term in $|t|^3$.

\subsection{Distance to the antipodal locus}
So far we know from oddness that $\beta=O_\mu(|q|)$. To improve
this estimate, let us take $r=0$, $\nu=e_2$ and $z=0$. The
entire torus $\mathcal C\times\mathcal C$ remains flat and totally
geodesic for small $t$. Indeed, since the support contains both
$e_3$ and $e_2$, the term $\cF$ also annihilates the angular
covectors and has vanishing first derivative on angular pairs.
The first variation in $r$ has constant angular entries there.
Thus by \eqref{eq:var} we have, for all angles on the torus,
\[
 k(0,t)=k_r(0,t)=0 .
\]
The center is a critical point of curvature on the Grassmann
bundle, so $z=0$ remains critical for $f$ at $r=0$ and $t\ne0$.
Strict convexity makes it the unique minimizer in $z$. It follows
that $F(0,t)=F_r(0,t)=0$ at $\nu=e_2$ for every pair of angles,
also at $t=0$ by continuity.

Differentiating the first identity twice and the second once
in $t$ gives $F_{tt}(0,0)=F_{rt}(0,0)=0$. Thus at $\nu=e_2$
the integral formula for $G$ reduces to
\[
 G(0,q)=\frac12 F_{rr}(0,0)
\]
independently of $q$ for all angles. In particular
$\partial_q\partial_\beta G(0,0)=0$ there. With $\theta$ fixed,
differentiate $\partial_\beta G=0$ in $q$ along the minimizing
pair $(\nu,\beta)$ at $r=q=0$. Since $\partial_q\nu=0$ by
evenness and $\partial_\beta^2 G>0$, we get $\partial_q\beta=0$.
Oddness and Taylor's formula now give
\[
 |\beta|=O_\mu(|rq|+|q|^3)=O_\mu(|t|),
\]
where the last estimate uses $q^2\le c^2r$.

\subsection{Passing to the tangent plane}
Suppose $t\ne0$ and consider the normal disk containing a
minimizing plane. At $t=0$ the minimum on this disk occurs at
its center for every small $r$. By smooth dependence the
minimizing plane in the covector Grassmann bundle lies within
$O_\mu(|t|)$ of the center. At the center we know from
\eqref{eq:angles} that $|p_1+p_2|=2|\sin(\beta/2)|\le|\beta|$.
Hence $|p_1+p_2|=O_\mu(|t|)$ at the minimizing plane as well.

Since $z=O_\mu(|r|+|t|)=O_\mu(r)$ and
$\nu=e_2+O_\mu(r)$ by \eqref{eq:even}, the support in
\eqref{eq:chart} lies within $O_\mu(r)$ of that of $\mathcal C$.
At the aligned center the $\bar g$-duals of the angular
covectors are $(3v_1,2v_2)$ and $(2v_1,3v_2)$. They span the
tangent plane of the circle product. Passing to $g_{r,t}$-duals
moves the plane by $O_\mu(r)$. Together with the displacement
and angle estimates this proves the distance assertion in
Theorem~\ref{th:least}.

It remains to see why the plane is tangent to the fixed product.
Reflection $R_{-1}$ in $W$ fixes $e_3,e_2$ and preserves the
angles. For each $\theta$ uniqueness shows successively that
the reflection fixes the minimizing pair $(\nu,\beta)$, the
minimizing $z$ and the minimizer on the corresponding disk.
Thus the point lies in $S^{n-4}\times S^{n-4}$ and the tangent
plane is invariant under the reflection.

If a vector in this plane had a nonzero normal component,
subtracting its reflection would give a nonzero normal vector
in the plane. This is impossible for a plane sufficiently close
to the tangent planes of $\mathcal C\times\mathcal C$. Hence
every minimizing plane is tangent to the fixed product. By
decreasing $r_0$ we can arrange that $|p_1+p_2|=O_\mu(|t|)<2$,
so that $p_1\ne p_2$. Interchanging the factors therefore pairs
each minimizing plane with a distinct one.

Since the fixed product is totally geodesic, the ambient and
intrinsic minima agree for $t\ne0$. For $t=0$ we need only choose
the circle in \eqref{eq:common} to lie in $S^{n-4}$. Its dual
plane is tangent to the fixed product by the symmetry in
Section~\ref{sec:metric} and flat by Lemma~\ref{lem:moving}.
Thus both minima vanish. This proves \eqref{eq:least} and
completes the proofs of Theorems~\ref{th:main} and~\ref{th:least}.

\begin{remark}
For any integer $j\ge2$ and $\lambda\ne0$ consider the two paths
$g_{r,\lambda r^j}$ and $g_{r,0}$. They have the same bases
and, by \eqref{eq:base}, the same nonzero initial velocity.
They first differ at order $j$, since we see from \eqref{eq:short}
that the leading term in the difference of their inverses is
$\lambda r^j\cL_{e_3}$. For small $r>0$ the second path has a
flat plane at every point. For the first path \eqref{eq:least} gives
\[
 \min\sec_{g_{r,\lambda r^j}}
 =\frac{27}{160}\mu^2\lambda^2 r^{2j+2}
       +O_{\mu,\lambda}(r^{2j+3}).
\]
The same conclusions hold on the fixed product. Indeed,
$\cL_{e_3}$ is nonzero there by the example following
\eqref{eq:base}, and we may choose the circle in
\eqref{eq:common} to lie in $S^{n-4}$.
\end{remark}

\section{Geometry of the two submersions}\label{sec:submersion-geometry}

\subsection{Symmetry}
We shall first determine the identity component of the isometry
group. Recall that the symmetry rank of a Riemannian manifold is
the dimension of a maximal torus in its isometry group. T.~P\"uttmann and
C.~Searle \cite[Theorem~2]{PS} proved Hopf's conjecture on
the Euler characteristic under a lower bound on the symmetry
rank that grows linearly with the dimension. X.~Rong and
X.~Su \cite{RS} improved this bound. More recently J.~Nienhaus
and D.~Wulle \cite[Theorem~A]{NW} showed that an effective
isometric $T^3$-action suffices in every even dimension.

\begin{corollary}[Symmetry]\label{cor:symmetry}
For $n=6,7$ let $g$ be one of the positively curved metrics
constructed in Theorems~\ref{th:all} and~\ref{th:main}. Then
\[
              \operatorname{Isom}_0(S^n\times S^n,g)=\Sp(1).
\]
Every circle subgroup has the same fixed point set $S^{n-4}\times S^{n-4}$.
This submanifold has finite isometry group in the induced metric
and is preserved by every isometry of the ambient space. In the
one-height family the identity component fixes every minimizing
plane pointwise.

No positively curved metric on $S^7\times S^7$ admits an effective
isometric $T^2$ action. Thus our fourteen-dimensional examples
attain the largest possible symmetry rank and isometry group
dimension for a counterexample to Hopf's conjecture on the Euler
characteristic in that dimension.
\end{corollary}

\begin{proof}
Let $M=S^n\times S^n$ and denote by $F$ the fixed point set of
$\Sp(1)$. Since $F$ is totally geodesic, it has positive curvature.
For $n=7$ we have $F=S^3\times S^3$, so $\chi(F)=0$. It follows
from P\"uttmann and Searle \cite[Theorem~2]{PS} that $F$ admits
no nontrivial isometric circle action. For $n=6$ we have
$F=S^2\times S^2$, and Hsiang and Kleiner \cite[Corollary~2]{HK}
give the same conclusion. Thus the compact isometry group of $F$
is finite.

We next show that the symmetry rank is one. For $n=7$ this
follows from Rong and Su \cite{RS}, since $\chi(M)=0$. For
$n=6$ let $T$ be a maximal torus containing a circle in $\Sp(1)$.
As $T$ commutes with this circle, it preserves the fixed point
set $F$. Being connected, it must act trivially on $F$.
Suppose now that $T$ has rank at least two and choose an involution
$h$ independent of the involution $z$ in the circle.
Along $F$ the involution $z$ acts as $-\Id$ on the normal spaces.
Thus the negative eigenspaces of $h$ and $hz$ are complementary
in each normal space. Both are nonzero since the isotropy
representation is faithful, and both have even dimension since
the involutions preserve orientation. The normal spaces have
dimension eight. Hence for one of the two involutions the component
$P$ of the fixed point set containing $F$ has codimension $k=2$
or $4$ in $M$.

By Wilking's connectedness lemma \cite[Theorem~2.1]{Wil} the
inclusion $P\to M$ is $(13-2k)$-connected. Since $M$ is
$5$-connected, $P$ is $5$-connected if $k=2$ and $4$-connected
if $k=4$. In either case Poincar\'e duality gives $\chi(P)=2$.
On the other hand, the circle preserves $P$ and its fixed point
set is precisely $F$ in $P$. Thus $\chi(P)=\chi(F)=4$ by
\cite[Lemma~1]{HK}, a contradiction.

In either dimension the identity component is now a compact
connected group of rank one containing $\Sp(1)$ and hence equals
this subgroup. In particular every circle has fixed point set $F$.
As the identity component is normal, every isometry preserves $F$.
The assertion about minimizing planes follows from
Theorem~\ref{th:main}\,\textup{(i)}.
\end{proof}

\subsection{A family with the same two bases}
How much freedom do we have if we prescribe both base metrics?
In the one-height family on $S^6\times S^6$ we can rotate the
four-form without changing either base metric. The curvature
estimates are uniform under these rotations, although the dimension
of the totally geodesic product containing the minimizing planes
can change.

\begin{corollary}\label{cor:family}
For each sufficiently small $r>0$ and $0<|t|\le(2/5)r^{3/2}$,
the space of positively curved metrics on $S^6\times S^6$ making
both projections Riemannian submersions onto $(S^6,b_r)$ contains
an embedded $\RP^7$ of real-analytic metrics invariant under
interchange. Throughout this family the least sectional curvature
is $\frac{27}{160}\mu^2r^2t^2+O_\mu(r^3t^2)$.
For one metric all minimizing planes are tangent to a totally
geodesic $S^2\times S^2$, and for another they are all tangent
to a totally geodesic $S^3\times S^3$.
\end{corollary}
\begin{proof}
Let us replace $\Phi$ in \eqref{eq:metric} by $R^*\Phi$, $R\in\SO(7)$,
leaving $e_1,e_2,e_3$ and all coefficients fixed. This changes
only a mixed term. The orbit of $\Phi$ is $\SO(7)/G_2\cong\RP^7$
\cite[\S2.8]{Bry}. To see this, recall that up to sign $\Phi$ is the
Hodge dual of the three-form $\ip{a\times b}{c}$, as one checks on
the octonion basis. Its stabilizer in $\SO(7)$ is therefore the
group preserving the cross product. The inverse metric depends
affinely on the four-form, and for $r\ne0$ we recover the components
of the four-form by evaluating on orthonormal four-frames. Since inversion is smooth,
we obtain an embedding in the space of metrics. Here we have taken
no quotient by diffeomorphisms.

For orthogonal supports we still have \eqref{eq:perturb} by
conjugation and the norm bound for $A$. On $\tau=0$ the
quantity $B-(2/5)^2D$ in the proof of Proposition~\ref{prop:orth}
is bounded below by $(2-0.216)/9-4/25>0$. For common supports
the argument up to and including \eqref{eq:even} uses only the
alternating property of the four-form. We can thus include
$R\in\SO(7)$ in the compactness arguments and obtain both positivity
and the asserted expansion uniformly over the orbit.

The identity gives the first fixed product. To obtain the second,
choose $R$ taking the triple into $\HH\ell$. Reflection in
$R^{-1}(\HH\ell)$ preserves $R^*\Phi$, since reflection in
$\HH\ell$ is $-R_{-1}$ and $\Phi$ has even degree.
It also fixes the triple pointwise. The reflection argument at
the end of Section~\ref{sec:proof} now shows that every minimizing
plane is tangent to the product of the unit spheres in this
four-space. Both submersions restrict as in Section~\ref{sec:metric}.
\end{proof}

\begin{corollary}\label{cor:compare}
In the second example of Corollary~\ref{cor:family} we can
arrange that the induced metric on $S^3\times S^3$ is isometric
to the one induced by Theorem~\ref{th:main} for $n=7$, with the
isometry identifying both projections. For the same $\mu,r,t$
the two ambient metrics then have the same least sectional curvature
whenever $r>0$ is sufficiently small and $|t|\le(2/5)r^{3/2}$.
\end{corollary}
\begin{proof}
We use subscripts to distinguish the two four-forms.
By \eqref{eq:cayley} and \eqref{eq:phi} we have
\[
 \Phi_7(i,j,1,k)=-1,\quad
 \Phi_6(\ell,i\ell,j\ell,k\ell)=1 .
\]
In $\operatorname{Im}\mathbb O$ choose a unit $d\perp W$
and take $R\in\SO(7)$ sending $(e_1,e_2,e_3,d)$ to
$(\ell,i\ell,j\ell,-k\ell)$. The linear isometry from the first
quaternionic summand of $\HH\oplus\HH$ onto $W+\R d$ sending
$(i,j,1,k)$ to $(e_1,e_2,e_3,d)$ identifies the restrictions
of $\Phi_7$ and $R^*\Phi_6$ and also identifies all the other terms
in \eqref{eq:metric}. Reflection in the respective four-spaces
shows that restricting the inverse metrics gives the inverses
of the induced metrics. Thus for $t\ne0$ both ambient minima
are equal to the intrinsic minimum on the same $S^3\times S^3$.
For $t=0$ both vanish.
\end{proof}

\subsection{Prescribing the base metrics}
We now allow the two base metrics to vary independently. On
each sphere we take norms with respect to the unit round metric.
For $n=2,3$ we write $b_r$ and $g_{r,t}$ for the restrictions of
the one-height metrics to the fixed spheres and their products
and put $c_2=c_6$, $c_3=c_7$.

\begin{corollary}\label{cor:open}
Let $2\le n\le7$. The pairs of smooth metrics $(b^{(1)},b^{(2)})$
on $S^n$ for which a positively curved metric on $S^n\times S^n$
makes both projections Riemannian submersions onto the respective
factors form a $C^2$-open set. Its $C^\infty$ closure contains
$(b_0,b_0)$.

For any fixed data satisfying Proposition~\ref{criterion},
there is a constant $c>0$ such that for all sufficiently small
$r>0$ this set contains every pair satisfying
\[
 \max_{i=1,2}\|b^{(i)}-\widehat b_r\|_{C^2}<c r^4.
\]
If the data admit the involution $D_0$, equal bases in this
neighborhood can be realized with interchange symmetry.

For $n=2,3,6,7$ and fixed $0<\mu\le10^{-3}$ the same conclusions
hold with $\widehat b_r$ replaced by the one-height base $b_r$
of \eqref{eq:base}, including interchange for equal bases.
\end{corollary}

\begin{proof}
Suppose $g$ realizes the two submersions with base metrics $b_1,b_2$.
To prescribe $b^{(1)},b^{(2)}$ we need only change the diagonal
blocks of the inverse metric. Thus we put
\[
 (g')^{-1}=g^{-1}+
 \begin{pmatrix}
  (b^{(1)})^{-1}-b_1^{-1}&0\\
  0&(b^{(2)})^{-1}-b_2^{-1}
 \end{pmatrix}
\]
in the product splitting, as in \cite[Corollary~6.3]{Round}.
Both positive definiteness and positive sectional curvature persist
under small $C^2$ changes. If $g$ is invariant under interchange,
equal changes in the two diagonal blocks preserve this symmetry.

To estimate the size of the neighborhood, fix a sufficiently
small nonzero $\varepsilon$ independently of $r$. Proposition~\ref{criterion}
bounds the least curvature of $\widetilde g_{r,\varepsilon}$
below by a positive multiple of $r^4$. When $D_0$ is available we
use the pullback $\widehat g_{r,\varepsilon}$. Both families have
smooth positive definite limits as $r\to0$. Since sectional
curvature depends smoothly on the metric and its first two
derivatives, the change in curvature on any plane is at most
\[
 M\max_{i=1,2}\|b^{(i)}-\widehat b_r\|_{C^2},
\]
where $M$ is independent of $r$. This proves the estimate if $c$
is sufficiently small. As $\widehat b_r\to b_0$ smoothly and we
have such data in each of the dimensions in question, the assertion
about the closure follows as well.

For the one-height bases $b_r$ we could take $t=c_n r^{3/2}$ in
Theorem~\ref{th:least}. This gives the lower bound
$\frac{27}{320}\mu^2c_n^2r^5$ for the least curvature when $r$
is small. To get a neighborhood of order $r^4$ we shall use two
heights starting at the same metric $g_{r,0}$. Suppose first that
$n=6,7$. In the space $W$ of Section~\ref{subsec:formula} put
\[
 a_2=e_1,\quad d=\frac{2e_2+e_3}{\sqrt5},
\]
and choose $a_1\in W$ of unit length orthogonal to $a_2,d$.
Set
\[
 T=\frac12(\Phi+\mu A),\quad C=\frac12\Phi .
\]
The form $\Phi$ vanishes on each simple bivector paired with
itself. Consequently
\[
 2r\big(\ip{TZ}Z-2\rho C(X,Y)\big)
 =2r(1-\rho)\Phi(X,Y)+\mu r\,\ip{AZ}Z .
\]
For these data we therefore have
\[
 \bar g_{2r}=\widetilde g_{2r,0}=g_{r,0},
 \qquad \widehat b_{2r}=b_r .
\]
The equalities on the total space hold in the coordinates
before we make the pullback \eqref{eq:pullback}. The two base metrics
agree even after the pullback.

We have $\|T\|\le(3+\sqrt5\,\mu)/2<3$. On orthogonal supports
with $C(X,Y)=0$, \eqref{eq:exact} and \eqref{eq:perturb} give
$K_T(X,Y)=\Gamma(\Phi+\mu A)/8>0$. For $A_*=a_1\wedge a_2$ the
rotation $\Phi A_*$ annihilates its support. Since the operator
$S$ in \eqref{eq:operator} satisfies $Sa_1=0$ and $Sa_2=-\sqrt5\,d$,
\[
 [TA_*,A_*]=-\frac{\sqrt5\,\mu}{2}[a_1\wedge d,a_1\wedge a_2]\ne0 .
\]
For $n=2,3$ we simply restrict the data to $W$ and compress the
operators to $\Lambda^2W$. There are no orthogonal pairs of supports
when $n=2$, and the restriction of $\Phi$ is a signed volume form
when $n=3$. The motion condition is unchanged.

It remains to find the involution. Put $\alpha=d\overline{a_2}$,
$\beta=\overline{a_2} d$ and apply $v\mapsto\alpha v\beta$ to each
quaternionic component. Both multipliers are imaginary units.
Writing $v=a_2w$, we have
$\alpha v\beta=a_2\beta w\beta$, so $D_0$ negates $a_2,d$ and fixes
their orthogonal complement in $W$ pointwise. For $n=6$ we have
$\beta=\bar\alpha$. Thus $D_0$ conjugates both components by
$\alpha$ and preserves the octonion product.
For $n=7$ it conjugates the Clifford generator $I_{u,v}$ in
\eqref{eq:cayley} to $I_{\alpha u\bar\alpha,\bar\beta v\beta}$.
Thus it preserves $\Phi$ and $S$ in both cases. The involution
also restricts to $W$. Applying the preceding estimate at $2r$
proves the last assertion.
\end{proof}

\subsection{Mean curvature of the fibers}
We next ask how the mean curvature varies along a fiber.
For a nontrivial Riemannian submersion from a closed positively
curved four-manifold, Chen \cite[Theorem~1.3]{Chen} showed that
the mean curvature field cannot be basic. In our examples we can
quantify the variation of its projection on every fiber.
Let $n\ge2$. For a fiber $F$ of $\pi_i$ let $H_i$ be the trace
of its second fundamental form. Denote by $B_a$ the open ball of
radius $a$ in $T_{\pi_i(F)}S^n$ for the unit round metric. We use
the round product to compute the $C^1$ norm below.

\begin{proposition}[Mean curvature of a fiber]\label{prop:submersion-fibers}
Put $R_n=2(n-1)/(3\sqrt5)$. For every smooth metric $g$ with
$\delta=\|g-\bar g\|_{C^1}$ sufficiently small, each fiber
of either projection satisfies
\[
 B_{R_n-C\delta}\ \subset\
 \{\dd\pi_i H_i(z):z\in F\}\
 \subset\ \overline B_{R_n+C\delta}
\]
with $C$ independent of the fiber and the metric. The field $H_i$
vanishes at two or more points of each fiber. No fiber is minimal.
\end{proposition}

\begin{proof}
Let us first compute the mean curvature for $\pi_1$ and the metric
$\bar g$. Raising the covector $(W/3,0)$ for $W\in T_{p_1}S^n$
gives the horizontal lift
\[
 \left(W,\frac23(p_1\wedge W)p_2\right),
\]
so horizontal transport acts by rotations and preserves the round
volume on the second sphere. It therefore suffices to compute
how the volume density of the fiber relative to this volume
varies under horizontal transport.

To find the squared length of a covector $v_2$ on the fiber we
minimize $\bar g^{-1}(v,v)$ over all extensions $v=(v_1,v_2)$.
Completing the square in $v_1$ gives
\[
 3|v_2|^2-\frac43|(p_2\wedge v_2)p_1|^2
 =\frac{9-4\rho^2}{3}|v_2|^2-\frac43(p_1\cdot v_2)^2 .
\]
For $|\rho|<1$ the eigenvalue is $5/3$ along $p_1-\rho p_2$
and $(9-4\rho^2)/3$ in the $n-1$ perpendicular directions.
Thus the relative volume density is
\[
 \sqrt{\frac35}\left(\frac3{9-4\rho^2}\right)^{(n-1)/2},
\]
also at $p_1=\pm p_2$ by continuity.

Along the horizontal lift we have $\dot\rho=W\cdot p_2/3$.
By the first variation of volume the logarithmic derivative of
the density is $-b_0(\dd\pi_1 H_1,W)$. Recalling that $3b_0$
is the unit round metric, we obtain
\begin{equation}\label{eq:fiber}
 \dd\pi_1 H_1=-\frac{4(n-1)\rho}{9-4\rho^2}(p_2-\rho p_1).
\end{equation}
The round length attains its maximum $R_n$ at $\rho^2=9/14$.
On the boundary of each of the disjoint caps
\[
 \rho\geq 3/\sqrt{14},\quad \rho\leq-3/\sqrt{14}
\]
the map in \eqref{eq:fiber} is a nonzero constant multiple of
orthogonal projection onto $p_1^\perp$. It therefore maps
each boundary diffeomorphically onto the sphere of radius $R_n$.

We now perturb the metric. Since $\dd\pi_1 H_1$ depends smoothly
on the metric and its first derivatives, compactness bounds the
change in this map by $C\delta$. This gives the outer inclusion.
To prove the inner inclusion, fix a point in $B_{R_n-C\delta}$.
On the boundary of either cap the straight-line homotopy from
the original map to the perturbed one misses this point. The
degree on each cap is consequently still $\pm1$, so each cap
maps onto a set containing the ball. Since $\dd\pi_1$ is injective
on the normal space of the fiber, $H_1$ vanishes somewhere in
each cap and cannot vanish identically. The interchange symmetry
of $\bar g$ gives the result for $\pi_2$ as well.
\end{proof}

The estimate uses only $C^1$ proximity to $\bar g$. It applies
also near $(\Id\times D_0)^*\bar g$ with $\delta$ measured from
this pullback, since $D_0$ is a round isometry. Hence it applies
to both families and to the metrics obtained by varying the bases
in the $cr^4$-neighborhoods of Corollary~\ref{cor:open} for small $r$.

\section{Derivatives of horizontal transport}\label{sec:holonomy}

To prove Theorem~\ref{th:derivative} we shall keep track of what
happens to a frame tangent to the fiber as we go around a loop.
Once we know where the frame goes, we know the derivative of the
return map. The main question is how we can vary the frame
infinitesimally while keeping its foot point fixed.

By interchange it suffices to consider the first projection.
In the case of $\widehat g_{r,\varepsilon}$ we can work with
$\widetilde g_{r,\varepsilon}$ before pulling back by $\Id\times D_0$,
since this merely conjugates the return maps by a round isometry
of the fiber. We include the projections on the fixed products.
The compositions with the Hopf maps in Theorem~\ref{th:hopf}
have different horizontal distributions.

We write $p$ for a point in the base, $y$ for the variable point
in the second sphere, $q$ for a marked point in the fiber and
$z=p\cdot y$. In the product splitting a projectable field has the
form $X=(U,W)$, where $U$ depends only on $p$. On either sphere
we take covariant derivatives with respect to the unit round metric.

\subsection{Horizontal lifts and rotations}
Let $U$ be a vector field on the base and put $u=b(U,\cdot)$,
where $b=\widehat b_r$ for two heights and $b=b_r$ for one.
As usual we identify $u$ with a vector using the unit round metric
and put $P=p\wedge u$. To give a single formula for the horizontal
lift in both families we regard symmetric bilinear forms on
bivectors as self-adjoint operators. Thus $F_dP=P-d\wedge(Pd)$
is the projection of $P$ onto $\Lambda^2 d^\perp$ when $d$ is a
unit vector.

In the two-height family \eqref{metric} we keep $T,C$ as given
and put
\[
 s=4\varepsilon r^2,\quad v=-\varepsilon^2 r^2/64,\quad
 w=a_1-a_2,\quad w'=a_1+a_2,\quad \mathcal Q=F_{a_1}-F_{a_2}.
\]
The change in the quadratic form on covectors is then
$vF+sH/4-s^2z\mathcal Q$, with $F=F_{a_1}+F_{a_2}$.
In the one-height family \eqref{eq:short} we use
\[
 T=\Phi+\mu A,\quad C=\Phi,\quad s=t,\quad v=-6t^2,\quad
 w=w'=e_3,\quad \mathcal Q=F_{e_3},
\]
with $\cF$ in place of $F$. In both cases we let $\mathcal M$
denote the operator multiplying $v$. For the time being we allow
$r,v,s$ to vary independently near zero. Raising $(u,0)$ gives
the horizontal lift $H_U=(U,F_U)$, where on polarizing the mixed
terms we find
\begin{equation}\label{eq:transport}
\begin{aligned}
 F_U={}&\left(2P+rTP-rzCP+\frac v2\mathcal M P
                               -\frac{s^2}2 z\mathcal Q P\right)y\\
 &+\frac s2\big(Pw-(y\cdot Pw)y-(w\cdot y)Py
              +((w'-(p\cdot w')p)\wedge u)y\big).
\end{aligned}
\end{equation}
On the fixed products we restrict the bilinear forms to the
corresponding subspaces and let $n$ denote the dimension of either
sphere. For fixed smooth fields on the base we may differentiate
the expansions below any fixed number of times in $p,y$.

Write $K(U,V)=[H_U,H_V]-H_{[U,V]}$. At $r=v=s=0$ we have
$F_U=\lambda(p\wedge U)y$ with $\lambda=2/3$. Given $U,V,Z\in T_pS^n$,
extend $U,V$ locally so that $\nabla U=\nabla V=0$ at $p$.
With $\kappa=\lambda(2-\lambda)=8/9$, the vertical fields at
$r=v=s=0$ are
\begin{equation}\label{eq:brackets}
\begin{aligned}
 K(U,V)&=\kappa(U\wedge V)y,\\
 [H_Z,K(U,V)]&=-\kappa(1-\lambda)
                       \big(p\wedge((U\wedge V)Z)\big)y .
\end{aligned}
\end{equation}
Indeed differentiating $p\wedge U$ antisymmetrically gives
$2U\wedge V$, and the bracket of the rotation fields contributes
$-\lambda^2[\,p\wedge U,p\wedge V\,]=-\lambda^2 U\wedge V$.
For the second line the ambient derivative of $U\wedge V$ is
$-p\wedge((U\wedge V)Z)$, and the rotation bracket supplies
the factor $1-\lambda$.

The first line spans the rotations in $\Lambda^2 p^\perp$ and
the second spans $p\wedge p^\perp$. Their values at $q$ therefore
span the vertical space. Together with the horizontal lifts,
brackets of length at most three thus span the tangent space
at every point of the product. By compactness this remains true
for all sufficiently small $|r|+|v|+|s|$, even outside the range
where we have positive curvature.

\subsection{From points to frames}
Let $G$ be the group generated by the flows of the $H_U$.
We can always extend local fields on the base by using cutoffs
before lifting them. Each $\varphi\in G$ takes fibers to fibers
and on each fiber is given by horizontal transport along a
piecewise smooth path in the base. By reparametrizing each
piece to be stationary to all orders at its endpoints, we obtain
a smooth path with the same transport.

Let us first see why $G$ acts transitively on the product.
At any point consider the span of the values of the fields
$\varphi_*H_U$, $\varphi\in G$. This span also contains the
values of all their iterated brackets. Indeed, the flow of each
such field belongs to $G$ by conjugation. We can therefore
differentiate successive pushforwards at time zero to obtain
the brackets, since the span at a point is closed.
By \eqref{eq:brackets} we can now select a basis from the values
of the fields themselves. Applying the inverse function theorem
to the composition of their flows shows that each orbit is open.
As the product is connected, there is only one orbit.

All fields in the Lie algebra generated by the $\varphi_*H_U$
are projectable. To see how they act on frames at $(p,q)$, we
consider the vertical derivatives of those that vanish there.
We put
\[
 \mathfrak l=\{D_yW(p,q)\mid X=(U,W),\ X(p,q)=0\}
               \subset\mathfrak{gl}(T_qS^n),
\]
where $X$ ranges over this Lie algebra. At a common zero the
vertical derivative of a bracket is the reversed commutator of
the two vertical derivatives. Thus $\mathfrak l$ is itself a Lie
algebra. Since pushforward by $G$ preserves the algebra of fields,
transitivity implies that the algebras $\mathfrak l$ at different
points are conjugate by the corresponding vertical derivatives.
This allows us to choose the marked point separately for each
calculation.

\begin{lemma}\label{lem:frames}
If $\mathfrak l=\mathfrak{gl}(T_qS^n)$ at one point, then $G$
acts transitively on the bundle of oriented vertical frames.
If the transports preserve round volume and
$\mathfrak l=\mathfrak{sl}(T_qS^n)$, the same holds for oriented
frames of unit volume. If they preserve round lengths and
$\mathfrak l=\mathfrak{so}(T_qS^n)$, it holds for oriented
orthonormal frames.
\end{lemma}
\begin{proof}
We lift a projectable field $(U,W)$ to the vertical frame bundle
by differentiating its flow along the fibers. In local coordinates
the lift at a frame $B$ is
\[
                       (U,W,(D_yW)B).
\]
By differentiating compositions of flows we see that lifting
commutes with brackets and with pushforward by elements of $G$.
The argument for points now applies to frames. Indeed, at each
frame the span of the lifted pushforwards contains the values
of all the lifted brackets. It therefore projects onto the
tangent space of the product and contains all vectors $(0,0,LB)$
with $L\in\mathfrak l$. In each of the three cases these vectors
span the tangent space of the fiber of the corresponding frame
bundle. The lifted flows preserve this bundle, so each orbit
is open in it. The result follows since all three bundles are
connected.
\end{proof}

In particular, when the initial and final frames lie over $(p,q)$
and $(p,q')$, the path in the base is a loop at $p$.

In finding elements of $\mathfrak l$ we shall often have to
\emph{correct} a vertical field so that it vanishes at $q$.
Choose $n$ fields in \eqref{eq:brackets} whose values at $q$ are
independent when $r=v=s=0$. They remain independent for small
$r,v,s$. We simply subtract the unique linear combination of these
fields having the prescribed value at $q$. The coefficients are
constant on the product and depend smoothly on $r,v,s$. By applying
this correction to fields that initially generate the rotations
fixing $q$, we obtain elements of $\mathfrak l$ converging to a
basis of $\mathfrak{so}(T_qS^n)$.

\subsection{A derivative with nonzero trace}
To compute the trace we are free to choose a convenient density
on the fiber. For a projectable field $X=(U,W)$ let $\delta X$
denote the divergence of $W(p,\cdot)$ with respect to the density
\[
              \exp\big(-(n-1)s\, w\cdot y/4\big)\,\dd\mathrm{vol}_{\mathrm{round}}(y).
\]
Indeed, at a zero of $X$ the divergence is the trace of the
vertical derivative for any choice of density. Since our density
is independent of $p$ and the base components depend only on $p$,
we have
\begin{equation}\label{eq:div-bracket}
             \delta[X,Y]=X(\delta Y)-Y(\delta X).
\end{equation}

When $s=0$, the only term in \eqref{eq:transport} whose coefficient
varies along the fiber is $-rz(CP)y$. But $(CP)p=0$ by alternation,
so the rotation field $(CP)y$ is tangent to the level sets of $z$.
It follows that $\delta H_U=0$ and that all transports preserve
round volume. If in addition $rC=0$, the transports are rotations.

We claim that $\mathfrak l$ contains an element of nonzero trace
whenever $s\ne0$ and $|r|+|v|+|s|$ is small. To see why it
suffices to calculate at $r=v=0$, observe that the simultaneous
antipodal map takes horizontal lifts at $(r,v,s)$ to horizontal
lifts at $(r,v,-s)$. By transitivity the two algebras at a given
marked point are therefore conjugate for the two signs of $s$.
Suppose $\mathfrak l$ consisted of trace-free matrices along a
sequence of parameters with $s\ne0$ tending to the origin. Then
the trace $f(r,v,s)$ of any smoothly corrected derivative would
vanish for both signs. Since $f(r,v,0)=0$ for every $r,v$,
Taylor's formula along this sequence would give
\[
 \frac12 f_{ss}(0,0,0)=
       \lim\frac{f(r,v,s)+f(r,v,-s)}{2s^2}=0.
\]

We shall find a derivative for which the quadratic coefficient
is nonzero. Set $r=v=0$ and write $P_U=p\wedge U$ and
$Q_U=\mathcal Q P_U$. Then $P=P_U/3$ and
\begin{equation}\label{eq:weighted}
 \delta H_U=s^2\left(\frac16 y\cdot Q_U p
    -\frac{n-1}{24}w\cdot\big(((w'-(p\cdot w')p)\wedge U)y\big)\right)
      +O(s^3).
\end{equation}
Here we see the reason for the choice of density. The coefficient
of $s$ in \eqref{eq:transport} has round divergence
$-(n-1)y\cdot P_Uw/6$. Differentiating the logarithm of the weight
along $\lambda P_Uy$ cancels this linear term. The round divergence
of $-zQ_Uy/6$ is $-p\cdot Q_Uy/6=y\cdot Q_U p/6$.
The remaining term in \eqref{eq:weighted} comes from differentiating
the logarithm of the weight along the linear term of the lift,
since the first three terms in the parentheses in
\eqref{eq:transport} sum to a vector perpendicular to $w$.

In either family the fields we use for the correction in
\eqref{eq:brackets} have divergence $O(s^2)$ by \eqref{eq:div-bracket}
and \eqref{eq:weighted}. If a vertical field already vanishes at
the marked point when $s=0$, the coefficients of the correction
are $O(s)$. Thus correcting the field changes its divergence by
only $O(s^3)$.

\smallskip
\noindent\textit{Two heights.}
Both terms in parentheses in \eqref{eq:weighted} vanish along
the diagonal $y=p$. There the derivative of either term along
the initial lift $(U,\lambda P_Uy)$ is $(\lambda-1)$ times its
fiber derivative in the direction $U$. Choose $p=q$ perpendicular
to $a_1,a_2$ and take $U=a_2$, $V=a_1$. In computing the divergence
of $K(U,V)$ the first term drops out since
$U\cdot Q_V p=\ip{P_U}{\mathcal Q P_V}$ is symmetric in $U,V$.
We thus obtain from \eqref{eq:div-bracket}
\[
 \delta K(U,V)=\frac{n-1}{72}s^2
    \big((w\cdot V)(w'\cdot U)-(w\cdot U)(w'\cdot V)\big)
    +O(s^3)=\frac{n-1}{36}s^2+O(s^3).
\]
By \eqref{eq:brackets}, $K(U,V)$ initially vanishes at $(p,q)$.
The corrected derivative therefore has trace
$f(0,0,s)=(n-1)s^2/36+O(s^3)$, as required.

\smallskip
\noindent\textit{One height.}
Here $w'=w$ and $|w|=1$. Put $c=p\cdot w$ and define the one-form
in the base variable
\[
 B(U)=y\cdot Q_U p=(1-c^2)y\cdot U-(w\cdot U)(w\cdot y-cz).
\]
The second scalar product in \eqref{eq:weighted} is $-B(U)$, so
$\delta H_U=(n+3)s^2B(U)/24+O(s^3)$.
Suppressing the common factor $(n+3)/24$ in the coefficients
of $s^2$, we find for $\delta K(U,V)$ from \eqref{eq:div-bracket}
\[
                   \dd_p B(U,V)=3c\, w\cdot (U\wedge V)y .
\]
Indeed $B=(1-c^2)\dd_p z-(w\cdot y-cz)\dd_p c$.
The two vertical derivatives cancel since differentiating $B(V)$
in the direction $\lambda P_Uy$ gives
$\lambda z\big((1-c^2)U\cdot V-(w\cdot U)(w\cdot V)\big)$.

Now take $p=e_1$, $U=e_2$, $V=w=e_3$ and
$Z=q=(U+V)/\sqrt2$. Use the extensions in \eqref{eq:brackets}
and put $Y=U\wedge V$. For $\delta[H_Z,K(U,V)]$ the coefficient at
this point is
\[
 3(w\cdot Z)(w\cdot Yq)
       -\kappa\big(Z\cdot Yq-(w\cdot Z)(w\cdot Yq)\big)
 =\frac{3+\kappa}{2}.
\]
Since $c=0$, only the derivative of $c$ enters the first term.
The bracket vanishes at the marked point when $s=0$
by \eqref{eq:brackets}. Restoring the common factor and correcting
the bracket, we obtain a derivative with trace
\[
              f(0,0,s)=\frac{35(n+3)}{432}s^2+O(s^3).
\]
The nonzero quadratic coefficient proves the claim.

\subsection{The trace-free part}
It remains to determine the trace-free part. Put
$L_0=L-(\tr L)\Id/n$ and let $\mathfrak a$ be the image of
$\mathfrak l$ under $L\mapsto L_0$. This map preserves brackets.
Once we know that $\mathfrak a=\mathfrak{sl}(n,\R)$, we also have
$[\mathfrak l,\mathfrak l]=\mathfrak{sl}(n,\R)$, since scalar
matrices commute and $\mathfrak{sl}(n,\R)$ is spanned by its
commutators. For $s\ne0$ the element of nonzero trace then gives
the full matrix algebra. We shall use two consequences of the
following lemma to rule out proper subalgebras. One involves
symmetric matrices and the other the trace of a cube.

\begin{lemma}\label{lem:linear}
Suppose $\mathfrak a$ is proper in $\mathfrak{sl}(n,\R)$ along a
sequence tending to the origin. At any fixed
$(p,q)$, after passage to a subsequence the algebras $\mathfrak a$
converge to $\mathfrak{so}(T_q S^n)$. For all large indices each
$X\in\mathfrak a$ satisfies $\tr(X^3)=0$.
\end{lemma}
\begin{proof}
Passing to a subsequence, we can assume that the dimension is
constant and that the algebras converge in the Grassmannian.
By the correction argument the limit is a proper Lie subalgebra
containing $\mathfrak{so}(n)$. It must equal $\mathfrak{so}(n)$,
as the trace-free symmetric matrices form an irreducible
$\SO(n)$-module under conjugation. To see this, diagonalize a
nonzero such matrix and subtract its conjugate by a quarter turn
interchanging two unequal diagonal entries. We obtain a nonzero
multiple of $E_{ii}-E_{jj}$. Signed permutations and plane rotations
now give a spanning set.

For all sufficiently large indices $\mathfrak a$ acts irreducibly
on $\R^n$. Otherwise a limit of proper nonzero invariant subspaces
would be invariant under $\mathfrak{so}(n)$. By convergence the
invariant form $-\tr(XY)$ is also positive definite on $\mathfrak a$.
Thus for fixed $X\in\mathfrak a$ conjugation by $\exp(sX)$ is
bounded on $\mathfrak a$ as $s\in\R$ varies.

We claim that the matrices $\exp(sX)$ themselves are bounded.
If not, take a sequence along which the norms tend to infinity
and divide each matrix by its norm. A subsequential limit $T$ has
norm one but is singular, since the original determinants are one.
For $v\in\ker T$ and $Y\in\mathfrak a$ we have
\[
 \frac{\exp(sX)Yv}{\|\exp(sX)\|}
 =\big(\exp(sX)Y\exp(-sX)\big)
       \frac{\exp(sX)v}{\|\exp(sX)\|}\longrightarrow 0
\]
along this sequence. Thus $\ker T$ is invariant, a contradiction.
Boundedness for both signs of $s$ implies that all eigenvalues
of $X$ are purely imaginary. They occur in conjugate pairs apart
from zeros, so $\tr(X^3)=0$.
\end{proof}

\subsection{A shear on the two-sphere}
Suppose $s\ne0$. If $\mathfrak a$ were proper along a sequence
approaching the origin, the antipodal symmetry would make it proper
for both signs of $s$. By Lemma~\ref{lem:linear} we can pass to a
subsequence so that at a fixed marked point both algebras converge
to the skew matrices. Thus for all large indices neither algebra
can contain a nonzero symmetric matrix. Indeed, by normalizing
such matrices and taking a subsequence we would obtain a symmetric
matrix of norm one in $\mathfrak{so}(n)$.

We shall get a contradiction by constructing a smooth family of
symmetric matrices in $\mathfrak a$ with nonzero derivative in
$s$ at the origin. To compute this derivative we may set $r=v=0$.
Choose an oriented three-space $E$ containing $w,w'$. Reflection
in $E$ preserves both families at $r=v=0$ since $\mathcal Q$ is
determined by $w,w'$. Hence the lifts of fields tangent to $S(E)$
restrict to $S(E)\times S(E)$, as do their brackets.

Let us first work on this product. Using the cross product in $E$, put
\[
 R_d(y)=d\times y,\quad
 B(d,e)(y)=\frac12\big((d\cdot y)R_e(y)+(e\cdot y)R_d(y)\big).
\]
We write $\equiv$ if the constant terms agree and the coefficients
of $s$ differ by a conformal field for the round metric.
We may use this equivalence in taking the brackets below, since
the constant vertical terms are rotations and differentiation in
the base preserves smooth families of conformal fields.
From \eqref{eq:transport} we get
\[
 F_U\equiv\lambda R_{p\times U}-\frac s6 B(w,p\times U).
\]
Indeed the term involving $w'$ is a rotation,
$P_Uw-(y\cdot P_Uw)y$ is the gradient of a linear function on the
sphere, and the difference of the two summands in $2B(d,e)$ is
the round gradient of $y\mapsto (e\times d)\cdot y$. We use
\[
 [R_d,R_e]=-R_{d\times e},\quad
 [R_d,B(e,f)]=-B(d\times e,f)-B(e,d\times f).
\]
Choose a local oriented orthonormal frame $(U,V)$ on the
sphere, so $U\times V=p$, and write $K=K(U,V)$.
The antisymmetrized base derivative of $p\times U$ gives $2p$.
For the rotation brackets put $d=p\times U$, $e=p\times V$.
Using $\sum_i B(e_i,e_i)=0$ in an orthonormal basis of $E$ gives
\[
 [R_d,B(w,e)]-[R_e,B(w,d)]=-3B(w,p).
\]
Thus
\[
 K\equiv\kappa R_p-\frac s6(2-3\lambda)B(w,p)=\kappa R_p.
\]
This cancellation holds for every $p$. Now take $p=w/|w|$ and put
$L_Z=[H_Z,K]/(\kappa(1-\lambda))$. The same bracket identities give
\[
 L_Z\equiv R_Z+\frac{s|w|B(p,Z)}{6(1-\lambda)},\quad
 [L_U,L_V]+K/\kappa\equiv-\frac32s|w|B(p,p).
\]

We now return to the ambient product. Extend $U,V$ to fields
on the base which agree with the chosen fields on $S(E)$ near
$p$. Take $q=U$ at $p=w/|w|$. When $r=v=s=0$ the three fields
$K/\kappa,L_U,L_V$ on this fiber are precisely the rotations
$R_p,R_U,R_V$ extended by zero on $E^\perp$. Indeed, along $S(E)$
both the rotation $U\wedge V$ and its derivatives in tangent
directions are supported in $E$. Consequently $[L_U,L_V]+K/\kappa$
vanishes on the entire fiber at the origin.

For small $r,v,s$ we can now subtract a linear combination of
the ambient fields in \eqref{eq:brackets} so that both the value
and the skew part of the round covariant derivative vanish at $q$.
Indeed, a rotation on $S^n$ is uniquely determined by these data,
whose total dimension is $n(n+1)/2$. Starting with a basis of
rotations at the origin and continuing these fields, we can thus
choose the coefficients smoothly. Since the coefficients vanish
at the origin, the correction changes the first derivative in $s$
only by a rotation.

Let $L$ be the resulting symmetric derivative at $q$, and let
$S(r,v,s)$ be the trace-free part of the restriction of the
bilinear form of $L_0$ to $T_qS(E)$. Since
$S(E)$ is totally geodesic for the round metric, we can use the
two-sphere calculation to find $\partial_s S(0,0,0)$. Conformal
fields contribute zero, and $B(p,p)(y)=(p\cdot y)R_p(y)$ with
$p\times U=V$. Thus
\[
 \partial_s S(0,0,0)=-\frac{3|w|}4(p\otimes V+V\otimes p).
\]
Here $|w|$ is $\sqrt2$ for two heights and one for a single height.
Along the sequence under consideration $L_0$ is symmetric and
belongs to $\mathfrak a$, so it must vanish for both signs of $s$.
The difference quotient $(S(r,v,s)-S(r,v,-s))/(2s)$ would then
vanish along the sequence, contradicting the formula we just
obtained. This proves $\mathfrak a=\mathfrak{sl}(n,\R)$ for $s\ne0$.

\subsection{The volume-preserving case}
We now impose the original relations among the parameters.
In either family $s=0$ implies $v=0$. Suppose $s=0$ and $rC\ne0$.
We shall use the trace of a cube to rule out a proper subalgebra.
Choose an orthonormal four-frame $(p,U,V,q)$ maximizing
$C(p,U,V,q)$, with maximum $\nu>0$. Put
\[
 C_U=C(p\wedge U),\quad Y=U\wedge V,\quad D=CY .
\]
We then have $Dp=\nu q$, $Dq=-\nu p$, $C_Vq=\nu U$ and $C_Uq=-\nu V$.
Indeed, if we fix three arguments, the resulting linear functional
vanishes on their span and attains its norm at the fourth vector.
For $C=\Phi$ in \eqref{eq:cayley} and \eqref{eq:phi} the bound on
orthonormal four-frames is one. Equality holds at $(i,j,1,-k)$
in the first quaternionic summand for $n=3,7$ and at
$(\ell,i\ell,j\ell,k\ell)$ for $n=6$.

By \eqref{eq:transport},
\[
 F_U=\lambda(p\wedge U)y+\frac r3(1-p\cdot y)C_U y
                      +r M_U y+O(r^2)
\]
with $M_U$ skew and independent of $y$. Here we have absorbed
the rotation $-C_U y/3$ into $M_Uy$. Extending $U,V$ as in
\eqref{eq:brackets} gives, for another skew matrix $M$,
\begin{align*}
 K(U,V)={}&\kappa Y y+r M y+
 \frac r3\big\{(1-p\cdot y)(2D-2\lambda p\wedge Dp)y\\
 &\hspace{17mm}-(1-\lambda)((y\cdot U)C_V-(y\cdot V)C_U)y\big\}+O(r^2).
\end{align*}
The base derivatives of $C_U,C_V$ give $2D$ upon antisymmetrizing.
The rotation brackets give $-2\lambda p\wedge Dp$ since
$C_VU=-Dp$ and $C_UV=Dp$. Differentiating $1-p\cdot y$ along the
initial lift gives $-(1-\lambda)U\cdot y$.

Since $Yq=0$, the coefficients of the correction at $q$ are $O(r)$.
Thus to first order the correction adds only a skew term to the
round covariant derivative. Differentiating the two variable
coefficients above at $y=q$, we find that the corrected derivative
$L\in\mathfrak l$ satisfies
\[
 L=\kappa Y|_{q^\perp}+O(r),\quad
 \frac12(L+L^*)=\frac{\nu r}9(2p\otimes p-U\otimes U-V\otimes V)+O(r^2).
\]
The leading symmetric term has trace zero. Since $Y^2$ is minus
the projection onto $\operatorname{span}\{U,V\}$, we obtain
\[
           \tr(L_0^3)=\frac{2\kappa^2}3\nu r+O(r^2)
                     =\frac{128}{243}\nu r+O(r^2).
\]
The nonzero linear term contradicts Lemma~\ref{lem:linear} if
$\mathfrak a$ is proper along any sequence $r\to0$, $r\ne0$.

\begin{proof}[Conclusion of the proof of Theorem~\ref{th:derivative}]
For $s\ne0$ we have shown that the trace-free part together with
the element of nonzero trace gives $\mathfrak l=\mathfrak{gl}(n,\R)$.
For $s=0$ and $rC\ne0$ we again obtain the full trace-free part,
but now transport preserves round volume, so
$\mathfrak l=\mathfrak{sl}(n,\R)$. For $s=0$ and $rC=0$ all
transports are rotations. The corrected fields in \eqref{eq:brackets}
give $n(n-1)/2$ independent skew derivatives, so
$\mathfrak l=\mathfrak{so}(n)$. In each case we can now apply
Lemma~\ref{lem:frames} to an oriented round orthonormal frame at $q$
and its image under the prescribed isomorphism at $q'$.
Conversely, every return map is isotopic to the identity by
the product trivialization, and the volume and length restrictions
in the last two cases follow from \eqref{eq:transport}.
\end{proof}

\noindent\textit{Remark.}
The calculation uses only the form of the horizontal lifts.
For arbitrary fixed data of the same form in dimension $n\ge2$,
the two cases at $s=0$ are distinguished by $rC\ne0$ and $rC=0$.
In our examples the restriction of $C$ to the underlying vector
space is nonzero precisely for sphere dimensions at least three.

\begin{corollary}\label{cor:jacobian}
In the $\GL^+(n,\R)$ case of Theorem~\ref{th:derivative},
one can prescribe any positive Jacobian at a fixed point of
a return map. For a suitable return map the derivatives of its
iterates grow exponentially at that point. The holonomy group
preserves no Borel probability measure on the fiber. No choice
of vertical metric with the same horizontal distribution can
make all fibers minimal.
\end{corollary}
\begin{proof}
Take $q'=q$ and $L=a^{1/n}\Id$ with $a>0$. The resulting
map $h$ has Jacobian $a$ at $q$, and $\dd(h^j)_q=a^{j/n}\Id$
gives exponential growth for $a>1$.

If $a<1$, a sufficiently small open ball $B$ about $q$ satisfies
$\overline{h(B)}\subset B$. By transitivity any invariant
probability measure would have full support. Yet the nonempty
open set $B\setminus\overline{h(B)}$ would have measure zero.

Changing the vertical metric alone leaves the transport maps
unchanged. If we could make all the fibers minimal in this way,
the first variation formula would imply that horizontal transport
preserves their volume densities. Normalizing the volume of a
fiber would then give an invariant probability measure.
\end{proof}

\subsection{A general obstruction in odd dimensions}
How much of Theorem~\ref{th:derivative} depends on our choice of
metric? In odd dimensions the derivatives must at least be
unbounded.
\begin{proposition}\label{prop:holonomy}
Let $n\ge3$ be odd. Suppose that a positively curved metric on $S^n\times S^n$
makes one of the projections a Riemannian submersion. Fix a
point $p$ in the base. Then the operator norms of the derivatives
of horizontal transport are unbounded as the loop based at $p$
and the initial point in the fiber vary. No change of the
vertical metric keeping the horizontal distribution and the
base metric fixed can make all fibers totally geodesic.
\end{proposition}
\begin{proof}
Suppose there were a uniform bound for loops based at $p$.
This would give a uniform bound for all paths. Indeed, join
both endpoints to $p$ by minimizing geodesics. By compactness
the derivatives of transport along these geodesics and their
reversals are uniformly bounded. Now compose the return map
with the two inverse transports.

Varying the initial point in the fiber with velocity $V$ gives
a holonomy field whose final value is $\dd h(V)$, where $h$ is
transport along the path. By uniqueness for the linearized lifting
equation every holonomy field arises in this way. Thus the
foliation by fibers would have bounded holonomy. Since the
codimension $n$ is odd, Speran\c ca's theorem \cite[Theorem~1]{Sper}
would give a plane of nonpositive sectional curvature.

Changing the vertical metric leaves the transport maps
unchanged. If all fibers became totally geodesic, these maps
would be isometries for the new fiber metrics by the first
variation formula. Compactness makes the two vertical metrics
uniformly equivalent, contradicting the unboundedness just proved.
\end{proof}

The following argument works also in even dimensions.
Suppose on a closed manifold that the same horizontal distribution
and base metric admit a positively curved metric and a nonnegatively
curved metric with totally geodesic fibers. Then the distribution is fat
\cite[Theorem~D]{Fat}. Thus for each nonzero horizontal vector $U$
the map $W\mapsto\frac12[U,W]^{\mathcal V}$ from the horizontal
to the vertical space must be onto. Here we extend $U,W$
horizontally and project along the horizontal distribution.
Since $U$ lies in the kernel, this is impossible if the dimension
of the fiber is at least that of the base. This applies to both
coordinate projections as well as the submersions of
Theorem~\ref{th:hopf}.

\section{Horizontal transport around a great circle}\label{sec:transport}
What can we accomplish by going around a single great circle?
Consider the metric of Theorem~\ref{th:main} for $n=6$,
$W=\operatorname{Im}\HH$, and its restriction to $S^2\times S^2$.
For the circle $\mathcal C$ of Theorem~\ref{th:least} we can
describe the return map even outside the positive curvature range.

\begin{theorem}[North--south dynamics]\label{th:transport}
Fix $0<\mu\le10^{-3}$. Suppose $|r|+|t|$ is sufficiently small
and $rt\ne0$. For either projection, the return map $h$ along
the round great circle
\[
            p(s)=e_2\cos s+e_3\sin s,\quad 0\le s\le 2\pi,
\]
has precisely two fixed points on the six-sphere fiber, a hyperbolic
source and a hyperbolic sink. Both lie on the fixed two-sphere.
Every other point converges to the sink under forward iteration
and to the source under backward iteration. The same is true for
the restricted projections of $S^2\times S^2$.
\end{theorem}

\begin{proof}
Consider the first projection. When $r=t=0$ the return map is a
rotation of order three. We therefore follow the horizontal lift three
times around $\mathcal C$ and look for a function strictly
monotone under $h^3$ except at the two poles.

Put $\delta=\mu r$, $w=e_3$ and $T=2\pi$. We identify $W$ with
oriented Euclidean three-space and use the usual cross product.
Let $q$ denote the point in the second factor and $y$ its
orthogonal projection onto $W$. If we use
$p\wedge u\mapsto x=p\times u$ to identify $\Lambda^2W$ with $W$,
then $A$ has matrix
\[
 A_0=e_1\otimes(2e_2+e_3)+(2e_2+e_3)\otimes e_1 .
\]
To find the horizontal lift of $\dot p$ we take the metric dual of
$(u,0)$ in \eqref{eq:metric}. By \eqref{eq:base} its first component
gives
\[
 x\perp p,\quad \dot p=((3\Id+\delta A_0)x)\times p .
\]
On $p^\perp\cap W$ this map is invertible at $\delta=0$, hence
also for small $\delta$. Thus $x=e_1/3+O(\delta)$ depends smoothly
and periodically on $s$.

\smallskip
\noindent\emph{The equation on the ball.}
Put $K=2x+\delta A_0 x$ and
$X=p\wedge u$. The term $r(1-\rho)\Phi X$ annihilates $W$ by
\eqref{eq:phi} and associativity in $\HH$. By skew-symmetry its image
is perpendicular to $W$. By the formula for $\cL_w$ the coefficient
of $t/2$ in $\dot q$ is
\[
 Xw-(q\cdot Xw)q-(w\cdot q)Xq+
       \big((w-(w\cdot p)p)\wedge u\big)q .
\]
On $W$ the last skew-symmetric map has axis $-x_3p$, where
$x_j=x\cdot e_j$. When $\delta=0$ we have $X=e_2\wedge e_3/3$
and hence $X_2=X_3=0$. Thus the term quadratic in $t$ is
$O(\delta t^2)$. Projecting onto the ball we obtain
\begin{equation}\label{eq:ball}
 \dot y=K\times y+\frac t2\left(
 x\times w-(y\cdot(x\times w))y-y_3 x\times y-x_3p\times y
 \right)+O(\delta t^2).
\end{equation}
Indeed, the remaining bivectors acting on the second factor are
formed from $X$ and the $e_i$ in $W$, and $\rho=p\cdot y$.
Here and below the error terms are smooth with uniform bounds
on their derivatives on compact parameter intervals.

For $t=0$ the motion on $W$ is by rotations. In particular, when
$r=t=0$ the return map rotates $W$ about $e_1$ through $4\pi/3$
and is the identity on $W^\perp$. By the fixed point argument in
Section~\ref{sec:metric}, horizontal transport along the circle
preserves $S(W)$. On $S(W)$ the two fixed points are nondegenerate
at the origin. They therefore
continue smoothly to fixed points $q_\pm(\delta,t)$ near $\pm e_1$.
Let $n(s)$ be the periodic unit solution of $\dot n=K\times n$
starting at $q_+(\delta,0)$. For $t=0$ the other fixed point
gives the solution starting at $-n(0)$.

\smallskip
\noindent\emph{The change over three circuits.}
The rotational part preserves the height in the direction of
the periodic solution. Let us modify this height by setting
$J(s,y)=(n(s)\cdot y)\exp(-t y_3/4)$. Along a solution of
\eqref{eq:ball} we have
\begin{align}
 e^{t y_3/4}\dot J
 &=\frac t2\left\{n\cdot(x\times w)-y_3 n\cdot(x\times y)
      -x_3 n\cdot(p\times y)
       +\frac{\delta}{2}(n\cdot y)\,y\cdot(A_0 x\times w)\right\}
       +O(\delta t^2). \label{eq:drift}
\end{align}
Since $\dot y_3=-y\cdot(K\times w)+O(\delta t)$, differentiating
the exponential factor cancels the term involving $y\cdot(x\times w)$.
For $\delta=0$ the expression in braces vanishes since $n=e_1$ and
$x=e_1/3$. If we write $J_0(q)=J(0,y)$ on the whole sphere, then
\[
 D_{\delta,t}(q)=\frac{J_0(h^3 q)-J_0(q)}{\delta t}
\]
extends smoothly across both parameter axes. We claim that
\begin{equation}\label{eq:driftlimit}
 D_{0,0}(q)=-\pi\left(1-|y|^2+\frac12(y_2^2+y_3^2)\right).
\end{equation}

To verify this, differentiate the expression in braces in
\eqref{eq:drift} with respect to $\delta$ at zero. Since the
expression vanishes there for every $y$, we need not differentiate
the trajectory. Writing $a=\partial_\delta(n\times x)_3|_0$,
$b=\partial_\delta(n\times x)_2|_0$ and $d=\partial_\delta x_3|_0$,
we obtain
\[
 a(1-y_3^2)-b y_2 y_3-d\,e_1\cdot(p\times y)+y_1^2/3 .
\]
The three coefficients are $T$-periodic. We now see the advantage
of going around three times. At $s,s+T,s+2T$ the unperturbed
coordinates $(y_2,y_3)$ differ by rotations through multiples of
$2\pi/3$. Averaging kills the linear and mixed terms and replaces
$y_3^2$ by $(y_2^2+y_3^2)/2$.
Integrating $\dot n=K\times n$ over one
period gives
\[
 \int_0^T n\times x\,\dd s
 =-\frac{\delta}{2}\int_0^T n\times A_0 x\,\dd s,
 \quad \frac1T\int_0^T a\,\dd s=-\frac13 .
\]
Integrating \eqref{eq:drift} over three periods now gives
\eqref{eq:driftlimit}.

\smallskip
\noindent\emph{Control at the two poles.}
Away from the poles, \eqref{eq:driftlimit} gives the desired sign.
Near the poles we need $q_\pm$ to be critical points of $J_0$
for all small parameters. This holds on both axes. For $t=0$
it follows from the definition of $n$. For $\delta=0$ the two
critical points near $\pm e_1$ are given by $|y|=1$, $y_2=0$
and $y_3=-t y_1^2/4$. They are equilibria of \eqref{eq:ball}
and hence are the continued fixed points on $S(W)$.

It follows that the gradients at $q_\pm$ are smoothly divisible
by $\delta t$. In disjoint coordinate neighborhoods of the poles
we subtract linear functions with the prescribed differentials,
using cutoffs equal to one near the poles. Thus the correction is
of the form $\delta t\,B_{\delta,t}$ with smooth dependence even on
the axes. Since $h_{0,0}^3=\Id$, the correction to the quotient
vanishes at the origin, so we still have \eqref{eq:driftlimit}.
We retain the same notation for the modified functions.

The limiting function has two nondegenerate maxima with value
zero and is negative elsewhere. The modified quotient and its
differential vanish at the two fixed points. Strict concavity in
small charts and compactness
of the complement now give strict negativity elsewhere.

Suppose first that $\delta t>0$. Then $J_0$ decreases strictly
under $h^3$ except at the poles. Its maximum and minimum occur at
$q_+$ and $q_-$, respectively, since it is $C^2$ close to
$q\mapsto q\cdot e_1$. By strict decrease every forward accumulation
point is a pole. Unless we start at the maximum we must therefore
converge to the minimum. Apply the same argument to the inverse
and use continuity of $h$ to obtain the asserted convergence.
For $\delta t<0$ the poles exchange roles.

It remains to check hyperbolicity. At either pole put
$L=\dd(h^3)$. Differentiating twice we get
\[
 L^*(\Hess J_0)L-\Hess J_0=\delta t\,\Hess D_{\delta,t}.
\]
The right-hand side is definite, while the Hessians of $J_0$ at
the two poles have opposite signs. Thus in suitable norms $L$ is a
strict contraction at one pole and its inverse is a strict
contraction at the other. This proves hyperbolicity.

The proof applies on $S(W)$ as well. Now interchange the factors.
\end{proof}

\begin{corollary}\label{cor:proximal}
Under the hypotheses of Theorem~\ref{th:transport} the holonomy
action on each fiber $F$ is extremely proximal. In other words,
given a proper closed subset $K$ of $F$ and a nonempty open
subset $O$ of $F$, there is a return map carrying $K$ into $O$.
The holonomy group contains a free group on two generators.
\end{corollary}
\begin{proof}
Transport along a path conjugates the holonomy groups at its
endpoints, so we can work over $e_2$. Let $a,b$ be the source
and sink of $h$. By Theorem~\ref{th:derivative} there are return
maps $u,v$ with $u^{-1}(a)\notin K$ and $v(b)\in O$. The iterates
of $h$ converge uniformly to $b$ on $u(K)$ since compactness
bounds the time needed to enter a trapping neighborhood of the
sink. Thus $vh^j u(K)\subset O$ for all large $j$.

For the second assertion let $k$ be the return map along
$e_2\cos s+e_1\sin s$. When $r=t=0$ this rotation takes
$\{\pm e_1\}$ to a disjoint pair. Hence for small parameters
the poles of $h$ and $khk^{-1}$ are all distinct. Choose disjoint
neighborhoods of the four poles with nonempty complement. Large
positive and negative powers of each map take the complement
of the repelling neighborhood into the attracting one. Any
nontrivial reduced word in two sufficiently large powers thus
takes a point outside all four neighborhoods into one of them.
These powers generate a free group of rank two. The same circles
work on $S(W)$.
\end{proof}

\section{A limitation with two round bases}\label{sec:round}
The Hopf maps in Theorem~\ref{th:hopf} give us round bases.
Can we take round bases for the projections themselves? In the
two-height family the motion of the common circle precludes this
(Proposition~\ref{prop:base-lengths}). In Proposition~\ref{prop:round}
we try varying only the mixed terms.

\subsection{The two-height family}
To detect whether the metric in \eqref{base} is round we compare
the lengths of its simple closed geodesics.

\begin{proposition}\label{prop:base-lengths}
If $\widetilde g_{r,\varepsilon}$ in \eqref{metric} has positive
sectional curvature for $r>0$, then $[TA_*,A_*]\ne0$ and the
base metric $\widehat b_r$ is nonround, even up to scaling.
\end{proposition}
\begin{proof}
Suppose first that $[TA_*,A_*]=0$, where $A_*=a_1\wedge a_2$.
Then $TA_*$ preserves $E=\operatorname{span}(a_1,a_2)$ and
$E^\perp$. Along $S(E)\times S(E)$ both round unit angular
covectors have angular momentum $A_*$. The momenta of normal covectors
and the first normal derivatives of the angular momenta lie in
$E\wedge E^\perp$. Thus on angular pairs the $T$ term in \eqref{metric}
is constant with vanishing normal derivatives. It vanishes on an
angular and a normal covector. By alternation the same holds for
the four-form term. In \eqref{H} and in $F_{a_1},F_{a_2}$ each wedge
factor vanishes on its angular argument. Thus along the torus the
angular block of the inverse metric is constant, its normal
derivatives vanish and the angular-normal block is zero. The same
holds after inversion, so the torus is totally geodesic and flat.

We may therefore assume that $[TA_*,A_*]\ne0$. On the space of
unit simple rotations the function $f(A)=\ip{TA}A$ is nonconstant,
as
\[
 \dd f_A([Z,A])=2\ip{[A,TA]}Z.
\]
Let $\lambda$ be its maximum or minimum, attained at $A$.
Away from the zero section of the cotangent
bundle of the unit sphere the geodesic Hamiltonian of $\widehat b_r$ is
\[
 \frac12 |x|^2\left(3+r f\left(\frac{p\wedge x}{|x|}\right)\right).
\]
Along the round unit cotangent lift of the great circle determined
by $A$ we have $p\wedge x=A$. At this extremum the
differential of the Hamiltonian along the lift is
$(3+r\lambda)\,\dd(|x|^2/2)$. The flow thus traverses the same
lift at $3+r\lambda$ times the round speed. The projected geodesic
has period $2\pi/(3+r\lambda)$ and $\widehat b_r$-speed
$\sqrt{3+r\lambda}$. The two extrema give simple closed
geodesics of different lengths $2\pi/\sqrt{3+r\lambda}$, which is
impossible on a round sphere.
\end{proof}

\subsection{Mixed variations of the one-height family}
For $n\in\{6,7\}$ we could keep both bases round by retaining only
the mixed part of $\mu r\,Z\cdot AZ$ in \eqref{eq:metric}.
The following local obstruction to positive curvature applies
to any constant self-adjoint mixed term.

\begin{proposition}\label{prop:round}
Replace $\mu r\,Z\cdot AZ$ in \eqref{eq:metric} by
$2\ip{KX}{Y}$, where $K$ is any constant self-adjoint operator
on $\Lambda^2 V$. For $|r|+|t|+\|K\|$ sufficiently small the
resulting metric has a totally geodesic flat torus or a plane
of negative sectional curvature. In particular $K=\mu r A$
cannot give positive sectional curvature.
\end{proposition}
\begin{proof}
Put $E=\operatorname{span}(e_3,e_2)$, $P=e_3\wedge e_2$,
and let $T$ denote the $E\wedge E^\perp$ component of $KP$.
Subtract $P\otimes T+T\otimes P$ from $K$ to obtain $K_0$.
For the metric associated with $K_0$ the torus $S(E)\times S(E)$
is totally geodesic and flat. Indeed, in angle and normal coordinates the
angular block of the inverse metric is constant along the torus,
its normal derivatives vanish and the angular-normal block is
zero. For the term involving $K_0$ this follows from
$K_0 P\perp E\wedge E^\perp$. For the remaining terms we use
alternation and the fact that $e_2,e_3\in E$.

We now calculate the effect of restoring the omitted term.
At $p_1=p_2=e_3$ take the covectors $(e_2,0),(0,e_2)$ and
evaluate the curvature numerator $N$ on their metric duals.
At $T=0$ both $N$ and its first derivative with respect to $T$
vanish for each small $r,t,K_0$. Indeed, the variation has zero
angular entries along the torus, so that \eqref{eq:var} applies.
We claim that at the origin the quadratic term in $T$ is
\begin{equation}\label{eq:neg}
 -2|T e_3|^2-8|T e_2|^2 .
\end{equation}
Independent reflections rule out cross terms between distinct
normal directions. We can therefore work in $E+\R w$ for a unit
normal $w$.
We use the angle and height coordinates of Section~\ref{subsec:jet}
with $\omega(\theta)=e_3\cos\theta+e_2\sin\theta$. Put
\[
 B(\theta)=\ip T{\omega(\theta)\wedge w},\quad
 L(\theta)=\ip T{w\wedge\omega'(\theta)} .
\]
Then $B'=-L$ and $L'=B$. Counting $T,h_1,h_2$ as having degree
one and ordering the coordinates as $(\theta,\varphi,h_1,h_2)$,
we obtain through degree two
\begin{align*}
 g^{11}&=3+3h_1^2,\quad g^{22}=3+3h_2^2,\\
 g^{12}&=2+2\cos(\theta-\varphi)h_1h_2+L(\theta)h_1+L(\varphi)h_2,\\
 g^{14}&=2\sin(\theta-\varphi)h_1+B(\varphi),\quad
 g^{23}=-2\sin(\theta-\varphi)h_2+B(\theta).
\end{align*}
To order zero the normal block has diagonal entries three and
mixed entry $2\cos(\theta-\varphi)$. At the origin, using the
notation of \eqref{eq:grad} and evaluating $B,L$ at zero, we
obtain through degree two
\[
 U^2G=V^2F=6B^2,\quad U(VH)=8B^2-3L^2,\quad
 |\dd H|_g^2=10L^2,\quad |J|_g^2=18L^2.
\]
Here $\dd F=\dd G=0$ and $JH=0$ to the required order.
Substitution gives $-2B^2-8L^2$, as asserted in \eqref{eq:neg}.
By continuity the Hessian with respect to $T$ remains uniformly
negative definite near the origin. Thus whenever $T\ne0$ we
obtain a plane of negative curvature. For $K=\mu r A$ we have
$B(0)=-2\mu r$, $L(0)=-\mu r$ in the $w=e_1$ direction,
and all other normal components vanish. In this case the
numerator is
$-16\mu^2r^2+O_\mu(r^2(|r|+|t|))$.
\end{proof}

We have used both the constancy and the self-adjointness of $K$.
It remains an open question whether $S^n\times S^n$ admits a
metric of positive sectional curvature for which both coordinate
projections are Riemannian submersions onto round spheres.

\appendix
\section{The cubic term for an invariant metric}\label{sec:appendix}

We write P\"uttmann's invariant curvature formula \cite{Puettmann}
in terms of the inverse metric (compare \cite[(4.2)]{HT}).
For commuting rotations the cubic in Lemma~\ref{lem:cubic} agrees
with that of Huizenga and Tapp \cite[Proposition~3.1]{HT}. In their
notation take $\Psi=-H$ and $t=r/2$. Our metric is half of theirs
and each test vector is twice theirs, so our numerator is
$8\kappa(r/2)$. We include the calculation to fix our conventions
and derive the norm estimate used in \eqref{eq:perturb}.

Use an invariant inner product to identify
a compact Lie algebra with its dual. Let $\Lambda$ be a positive
self-adjoint operator and give the group the right-invariant
metric whose value at the identity is $\ip{\Lambda^{-1}U}{V}$.
For right-invariant fields $U=\Lambda\alpha$, $V=\Lambda\beta$
the Koszul formula gives
\begin{equation}\label{eq:koszul}
 2\Lambda^{-1}\nabla_U V=-\Lambda^{-1}[U,V]+[\alpha,V]-[U,\beta],
\end{equation}
since the bracket of right-invariant fields is the negative
of the Lie algebra bracket. The curvature
numerator on $U,V$ is
\begin{align}
 &\frac12\ip{[\alpha,V]+[U,\beta]}{[U,V]}
                  -\frac34\ip{[U,V]}{\Lambda^{-1}[U,V]}\notag\\
 &\quad+\frac14\ip{[\alpha,V]-[U,\beta]}{\Lambda([\alpha,V]-[U,\beta])}
                    -\ip{[\alpha,U]}{\Lambda[\beta,V]} .
 \label{eq:group}
\end{align}
To see this, recall that the inner product of two right-invariant
fields is constant. Thus the two iterated covariant derivatives
contribute the metric pairing of $\nabla_U V$ and $\nabla_V U$
minus that of $\nabla_U U$ and $\nabla_V V$. The remaining term
pairs $\nabla_{[U,V]}V$ with $U$, where $[U,V]$ denotes the Lie
algebra bracket. Substituting \eqref{eq:koszul} now gives
\eqref{eq:group}. Since inversion interchanges left and right
translations, we get the same numerator for the corresponding
left-invariant metric.

\begin{lemma}\label{lem:cubic}
Let $X,Y\in\g$ be commuting unit simple rotations and let
$\Lambda=2\Id+rH$ with $H$ self-adjoint.
The numerator on $\Lambda X,\Lambda Y$ is $r^3\Gamma(H)+O(r^4)$.
With $C_1=[HX,Y]$ and $C_2=[X,HY]$,
\begin{align}
 \Gamma(H)&=-\ip{C_1+C_2}{[HX,HY]}
              +\frac34\ip{H(C_1+C_2)}{C_1+C_2}\notag\\
 &\quad +\frac14\ip{H(C_1-C_2)}{C_1-C_2}
              -\ip{[X,HX]}{H[Y,HY]}.
 \label{eq:gamma}
\end{align}
With the operator norm on each argument, $\Gamma$ is the restriction
to the diagonal of a trilinear form of norm at most eight.
\end{lemma}
\begin{proof}
Since the two rotations commute we have
$[\Lambda X,\Lambda Y]=2r(C_1+C_2)+r^2[HX,HY]$.
By the Jacobi identity and invariance of the inner product,
\[
 \ip{C_1}{C_2}=\ip{HX}{[Y,[X,HY]]}
            =\ip{HX}{[X,[Y,HY]]}=-\ip{[X,HX]}{[Y,HY]} .
\]
The coefficient of $r^2$ in \eqref{eq:group} is
$-2(\ip{C_1}{C_2}+\ip{[X,HX]}{[Y,HY]})$ and hence vanishes.
To compute the cubic term it suffices to use
$\Lambda^{-1}=\Id/2-rH/4+O(r^2)$. This gives \eqref{eq:gamma}.

For the norm estimate we first combine the two middle terms to get
$\ip{HC_1}{C_1}+\ip{HC_2}{C_2}+\ip{HC_1}{C_2}$. We replace the three
occurrences of $H$ in each term by three independent operators. If $P$ is the
support of $X$, then $\ad_X$ vanishes on
$\Lambda^2P\oplus\Lambda^2P^\perp$ and acts isometrically on
$P\wedge P^\perp$. Thus $\|\ad_X\|=1$ and similarly
$\|\ad_Y\|=1$. Each of the three pairings above and the last
term in \eqref{eq:gamma} consequently has norm at most one.
The first term has norm at most four since $|[U,V]|\le 2|U||V|$.
\end{proof}

For Section~\ref{five} we need an identity valid for any pair
$A,B$, commuting or not. With the
notation of \eqref{cubic} put $M=[A,B]$ and $Z_1=T(D+E)-W_0$.
Then
\begin{equation}\label{expand}
 K_{s\Id+tT}(A,B)=s^3|M|^2+3s^2t\ip M{TM}
             +3st^2\ip M{Z_1}+t^3K_T(A,B).
\end{equation}
Indeed, the first two brackets in \eqref{cubic} become $sM+tD$
and $sM+tE$, the next two become $tF_1,tF_2$ and the last becomes
$s^2M+st(D+E)+t^2W_0$. We obtain the formula by collecting terms
and using the Jacobi identity $\ip D E+\ip{F_1}{F_2}=\ip M{W_0}$.

We also have $K_T(A,B+cA)=K_T(A,B)$. To see this, note that the
substitution changes $D,E$ by $cF_1,-cF_1$, respectively, and
$F_2$ by $c(D-E)+c^2 F_1$. The additional terms cancel by
self-adjointness.

\end{document}